\pdfoutput=1
\documentclass[11pt]{amsart}
\usepackage[utf8]{inputenc}
\usepackage[T1]{fontenc}
\usepackage{lmodern}
\usepackage{amsmath,amssymb,amsthm,mathtools}
\usepackage{enumitem}
\usepackage[margin=1.1in]{geometry}
\usepackage{xcolor}
\usepackage{graphicx}
\usepackage{microtype}
\usepackage[sort,nocompress]{cite}
\usepackage[colorlinks=true,linkcolor=blue!50!black,citecolor=blue!50!black,urlcolor=blue!50!black]{hyperref}

\newtheorem{theorem}{Theorem}[section]
\newtheorem{proposition}[theorem]{Proposition}
\newtheorem{lemma}[theorem]{Lemma}
\newtheorem{corollary}[theorem]{Corollary}
\newtheorem*{knowntheorem}{Theorem}
\theoremstyle{remark}
\newtheorem{remark}[theorem]{Remark}

\newcommand{\R}{\mathbb{R}}
\newcommand{\N}{\mathbb{N}}
\newcommand{\Sph}{\mathbb{S}^2}
\newcommand{\Id}{\mathrm{Id}}
\newcommand{\dd}{\mathop{}\!\mathrm{d}}
\DeclareMathOperator{\Div}{div}
\DeclareMathOperator{\diam}{diam}
\DeclareMathOperator{\supp}{supp}
\newcommand{\E}{\mathcal H_0}
\newcommand{\Bc}{\mathcal{B}}
\newcommand{\K}{\mathcal{K}}
\newcommand{\Eint}{\mathsf{I}}
\newcommand{\Ebd}{\mathsf{B}}
\newcommand{\Econst}{\mathsf{C}}
\newcommand{\Emin}{\mathsf{E}}
\newcommand{\CHLS}{C_{\mathrm{HLS}}}
\newcommand{\newpar}{\par\addvspace{\bigskipamount}\noindent}
\makeatletter
\renewcommand{\paragraph}{\@startsection{paragraph}{4}%
 \z@{.5\linespacing\@plus.7\linespacing}{-.5em}{\normalfont\bfseries}}
\makeatother

\numberwithin{equation}{section}

\title[Sharp concentration energies and boundary bubbling]{Sharp concentration energies and boundary bubbling for even solutions of the Keller--Segel model in chemotaxis with homogeneous Neumann boundary data in two dimensions}
\author{Dirk Horstmann}
\address{Universit\"at zu K\"oln, K\"oln, Germany}
\email{dhorst@math.uni-koeln.de}
\thanks{Corresponding author: Dirk Horstmann, Universit\"at zu K\"oln, Weyertal 86--90, 50931 K\"oln, Germany. E-mail: \href{mailto:dhorst@math.uni-koeln.de}{dhorst@math.uni-koeln.de}. ORCID: \href{https://orcid.org/0000-0002-6249-171X}{0000-0002-6249-171X}.}
\hypersetup{pdfauthor={Dirk Horstmann}}
\date{January 3, 2027}
\subjclass[2020]{35J61, 35B44, 49J45, 35K51}
\keywords{Keller--Segel functional, critical mass, nonattainment, concentration compactness, Neumann problem, logarithmic Hardy--Littlewood--Sobolev inequality, boundary concentration}
\hypersetup{pdftitle={Sharp concentration energies and boundary bubbling for even solutions of the Keller--Segel model in chemotaxis with homogeneous Neumann boundary data in two dimensions}}
\begin{document}
\begin{abstract}
In the present paper we determine the sharp free-energy levels for concentration of even densities of mass $8\pi$ on the unit disc in the mean-free Neumann Keller--Segel model. The level for two opposite boundary points, $40\pi\log2-12\pi$, lies below both the energy of the constant density and the level $8\pi\log8+4\pi$ for concentration at the center, and it is approached by an explicit Liouville family. We prove that this level is the infimum of the energy among all even densities of mass $8\pi$ and that it is not attained. The potentials of the Liouville family disprove the positivity conjecture of Horstmann and Lucia and give two nonconstant equilibria at masses just below $8\pi$. Furthermore, we characterize the limits of subcritical near-minimizers. For stationary antipodal concentration we compute the mass deficit and its relation to the peak height, and for the minimizers also the uniform profile. Apart from the evenness, the existence of nonconstant equilibria below $8\pi$ and the mass deficit also follow from recent work of Ahmedou, Bartsch, Hu, Wang and Zhang. As the mass decreases to $8\pi$ from above, a radially symmetric equilibrium concentrates at the center; we show that its energy exceeds the constant-state energy at the same mass by an amount which increases strictly from zero to $4\pi$ along this branch. At mass $8\pi$ all smooth even initial data for the fully parabolic--parabolic mean-free system generate global solutions by a result of a companion paper. For sufficiently low initial energy every limiting measure as $t\to\infty$ consists of two antipodal boundary point masses $4\pi$. For every mass above $8\pi$ a sufficiently low initial energy forces an unbounded density for even initial data. Finally, for the mass $4\pi$ we construct global solutions which concentrate at one prescribed boundary point as $t\to\infty$.
\end{abstract}
\maketitle
\enlargethispage{5pt}
\section{Introduction}
\subsection{The Keller--Segel system on the disc}
The Keller--Segel model describes the aggregation of motile species, as for example of the slime mould Dictyostelium discoideum, caused by positive chemotaxis. For possible blow-up solutions of this model it is well known that two opposite boundary points can accommodate the same critical mass as a single interior point. On the unit disc this leads to the following variational question: If the density is invariant under a half-turn, which configuration can be approached by a sequence whose energy tends to the infimum? (This question is related to a question on the time dependent problem in the survey \cite[p.~132]{Hor03}: Does a solution which is not radially symmetric and has a mass above $8\pi$ blow up at one point in the interior or at two points on the boundary?)
\newpar
Let $B=\{x\in\R^2:|x|<1\}$ (also denoted by $\Omega$), and let $\nu$ be its outward unit normal. We write $u(x,t)\ge0$ for the cell density and $v(x,t)$ for the signal. With the relaxation parameter $\varepsilon\ge0$ and the degradation rate $\varrho\ge0$ the uncentered equations for $\varepsilon+\varrho>0$ are given by
\begin{equation}\label{eq:model}
 u_t=\nabla\cdot(\nabla u-u\nabla v),\qquad
 \varepsilon v_t=\Delta v-\varrho v+u,\qquad
 \partial_\nu u=\partial_\nu v=0 ,
\end{equation}
where the subscript $t$ denotes the derivative with respect to time. If we integrate the first equation and use both Neumann conditions, we see that the mass $\lambda=\int_B u(x,t)\dd x$ is conserved. Integrating the signal equation we get $\varepsilon\bar v'(t)=-\varrho\bar v(t)+\lambda/\pi$ for $\bar v(t)=\pi^{-1}\int_B v(x,t)\dd x$. Now we subtract this equation for the mean value and set $w=v-\bar v$. This gives us the centered equations
\begin{equation}\label{eq:KS}
 u_t=\nabla\cdot(\nabla u-u\nabla w),\qquad
 \varepsilon w_t=\Delta w-\varrho w+u-\lambda/\pi,\qquad \int_Bw=0.
\end{equation}
The boundary conditions are again $\partial_\nu u=\partial_\nu w=0$. For $\varrho=0$ we call \eqref{eq:KS} the mean-free system. In the case $\varepsilon=\varrho=0$ we take \eqref{eq:KS} itself as the model. Here the source $u-\lambda/\pi$ of the elliptic signal equation has the mean value zero, but an integration of the uncentered equation would lead to $\lambda=0$. For $\varepsilon=0$ the centered signal is determined by the density at each time, whereas for $\varepsilon>0$ the signal has its own initial data. 
\newpar
For the pair $(u,w)$ the Keller--Segel free energy is given by \begin{equation}\label{eq:centered-energy}
 \mathcal H_\varrho(u,w)=\int_Bu\log u-\int_Buw
       +\tfrac12\int_B(|\nabla w|^2+\varrho w^2).
\end{equation} A general criterion for the existence of such Lyapunov functionals for chemotaxis systems can be found in \cite{Hor01Lyap}.

\subsection{The variational problem}
\begin{figure}[!t]
\centering
\includegraphics[width=0.95\textwidth]{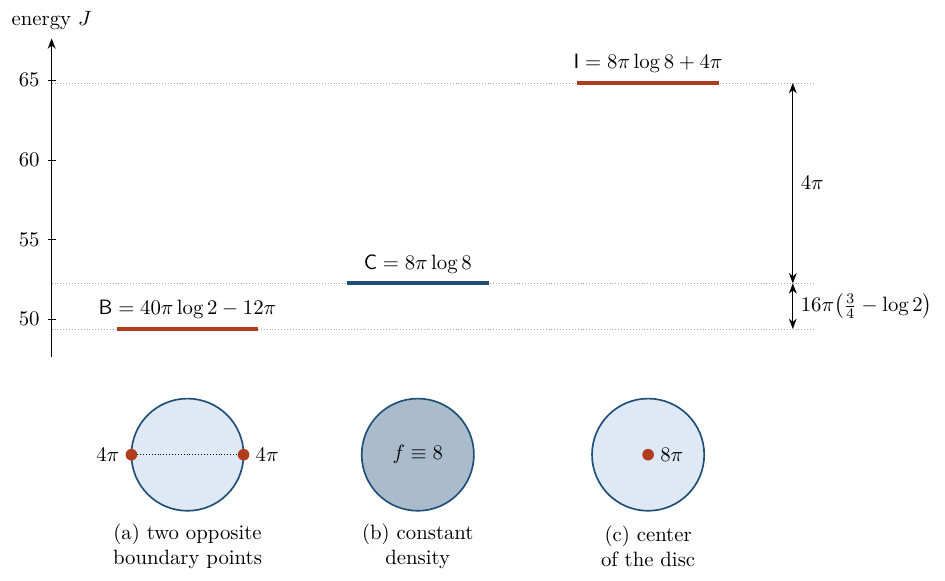}
\caption{The three energy levels \eqref{eq:thresholds} at the mass $8\pi$ with the corresponding configurations. (a) Concentration at two opposite boundary points with the mass $4\pi$ each. (b) The constant density. (c) Concentration of the whole mass $8\pi$ at the center. The boundary level $\Ebd\approx49.4$ is the lowest one. It lies below $\Econst\approx52.3$ and $\Eint\approx64.8$.}
\label{fig:levels}
\end{figure}

At the mass $8\pi$ the energy can stay bounded although the density has peaks of unbounded height. Therefore we have to know how much energy each kind of peak costs, if we want to decide whether or not a minimizing sequence is compact. In these calculations $f$ denotes a trial density, whereas we use the notation $u(t)$ only for a solution of the Keller--Segel model.
\newpar 
All densities are integrated with respect to the two-dimensional Lebesgue measure. For functions on $B$ we denote by $\|h\|_p$ the usual $L^p(B)$ norm. In accordance with standard conventions we set $0\log0=0$ and say that $f$ has finite entropy if $f\log f\in L^1(B)$. Furthermore, $B_r(p)$ denotes the open disc with radius $r$ and center $p$, and, as an abbreviation, we write $B_r=B_r(0)$. With $\mathcal M(\overline B)$ we denote the space of all finite signed Borel measures on $\overline B$. By the Riesz representation theorem this is the dual space of $C(\overline B)$. We identify a density $f$ with the measure $f\dd x$. For $\Gamma\in\mathcal M(\overline B)$ we write $f_k\rightharpoonup\Gamma$ in $\mathcal M(\overline B)$ if $\int_B \phi f_k\dd x\to\int_{\overline B}\phi\dd\Gamma$ holds for every $\phi\in C(\overline B)$, i.e. if the measures $f_k\dd x$ converge to $\Gamma$ in the weak-$*$ sense. As usual we denote by $\delta_p$ the unit point mass at $p$, also for $p\in\partial B$.
\newpar
Let $f$ be a nonnegative density of mass $\lambda$ and finite entropy. By $Nf$ we denote the Neumann potential with mean value zero and source $f-\lambda/\pi$, and for a given density $g$ we will use the notation $\langle g,Nf\rangle=\int_Bg(x)(Nf)(x)\dd x$ whenever this integral exists. Let us now define
\[
J_\lambda(f):=\int_B f\log f-\frac12\langle f,Nf\rangle,
\qquad -\Delta Nf=f-\lambda/\pi,\quad\partial_\nu Nf=0,\quad\int_BNf=0.
\]
Throughout the paper we will abbreviate $J=J_{8\pi}$ and call a function $f$ on $B$ even if $f(-x)=f(x)$.
Furthermore, we denote by $\K$ the set of even nonnegative densities of mass $8\pi$ and
finite entropy. With $\mathsf D_2$ we denote the group which is generated by the reflections across the two coordinate axes. The composition of these two reflections is the half-turn $x\mapsto-x$. As a consequence we see that every function which is invariant under $\mathsf D_2$ is even. For an even potential $V\in H^1(B)$ with $\int_B V=0$ we consider the mean-free variational functional
\[
 I(\lambda,V):=\frac12\int_B|\nabla V|^2-\lambda\log\Big(\frac1\pi\int_Be^V\Big).
\]
This is exactly the functional which Horstmann and Lucia use in \cite[(1.8)]{HL} for the linear sensitivity function, here written down for the disc with $|B|=\pi$ and with the same parameter $\lambda$. (In \cite{HL} it is first defined for all $V\in H^1(B)$ with mean value zero and later on restricted to functions which are invariant under rotations. The even functions are the case $n=2$ there.) Let us point out that $I(\lambda,\cdot)$ depends only on the potential $V$, whereas $J_\lambda$ depends only on the density $f$. Therefore we call $I(\lambda,\cdot)$ the potential functional and $I(\lambda,V)$ the potential energy of $V$. Both functionals are closely related. For the mass $8\pi$ we have
\[
 J(f)\ge8\pi\log8+I(8\pi,Nf)\qquad\text{for every }f\in\K,
\]
where equality holds for the stationary densities (see \eqref{eq:I} below). In \cite[Section~5]{Hor01Nonsym} a potential functional is used to study nonsymmetric Keller--Segel equilibria, too.
\newpar
The critical points of $I(\lambda,\cdot)$ satisfy
\begin{equation}\label{eq:stationary}
-\Delta V=\lambda\Big(\frac{e^V}{\int_Be^V}-\frac1\pi\Big),\qquad\partial_\nu V=0.
\end{equation}
Every solution of this equation gives a stationary pair $(f,V)$ for \eqref{eq:KS} with $\varrho=0$, both for the elliptic and for the parabolic signal equation. To see this we remark that the stationary cell equation can be written as $\nabla\cdot(e^V\nabla(fe^{-V}))=0$. If we test this equation with $fe^{-V}$, we get $\int_B e^V|\nabla(fe^{-V})|^2=0$, since the normal flux vanishes. Thus we have $f=\lambda e^V/\int_B e^V$, and the stationary mean-free signal equation is exactly \eqref{eq:stationary}. Of course $(\lambda/\pi,0)$ is a stationary pair for every mass $\lambda>0$, too.
\newpar
Let us consider an unbounded sequence of stationary densities whose masses tend to $8\pi$. From the elliptic blow-up analysis it is known that a bubble in the interior has the mass $8\pi$ and a bubble at a smooth Neumann boundary the mass $4\pi$ \cite{BM,Li,LS,SS}. Thus a bubble in the interior already contains the whole limiting mass, and since the densities are even it has to be located at the center. If a boundary point carries the mass $4\pi$, then the opposite point carries the same mass, and both points together again contain the whole mass $8\pi$.
\newpar
In the present paper we compare the energies of these two configurations for general concentrating densities.
For this comparison we need the following three energy levels:
\begin{equation}\label{eq:thresholds}
\Eint=8\pi\log8+4\pi,\qquad\Econst=8\pi\log8,\qquad\Ebd=40\pi\log2-12\pi.
\end{equation}
Since $t\mapsto1/t$ is strictly convex on $[1,2]$, we have $\log2=\int_1^2\dd t/t<(1+1/2)/2=3/4$. Thus
$ \Econst-\Ebd=16\pi(3/4-\log2)>0,$ $\Eint-\Econst=4\pi>0.$ As a consequence we derive $\Ebd<\Econst<\Eint$ and $\Eint-\Ebd=16\pi(1-\log2)$.
The constant density $8$ has the energy $\Econst$. The level $\Eint$ belongs to the concentration at the center and the level $\Ebd$ to the concentration at two opposite boundary points (see Figure~\ref{fig:levels}).
\newpar
Our main result is that every density in $\K$ has energy strictly above $\Ebd$, although the infimum
$\Emin_{\mathrm c}:=\inf_{f\in\K}J(f)$ is precisely $\Ebd$. More explicitly, Theorem~\ref{thm:H0} gives
\[
  J(f)-\Ebd\geq\frac{\pi}{16}\int_0^1 F_f(s)^2\dd s,\qquad
  F_f(s)=\frac{1}{8\pi}\int_{B\cap\{|x|^2\le s\}} f(x)\dd x .
\]
The right-hand side is positive since $F_f(s)\to1$ as $s\uparrow1$. Thus a minimizing sequence has to lose all its mass on every smaller concentric disc. We will see that the only possible limiting measures are $4\pi(\delta_p+\delta_{-p})$ with $p\in\partial B$.

\subsection{Relation to previous work}\label{sec:previous}
Free energies for chemotaxis systems have been introduced in \cite{Bi98,GZ,NSY} and are now well-known tools to study the behaviour of the solutions for large times. Equilibria which are invariant under finite rotation groups are studied in \cite{HL}. For the half-turn it is proved in \cite[Theorem~2.3]{HL} that a nonconstant equilibrium requires a mass larger than $64/\pi$, and furthermore it is conjectured in \cite[Section~2]{HL} that $8\pi$ is the sharp threshold and that the potential functional stays positive up to that mass, i.e. that $I(\lambda,V)>0$ holds for all $\lambda\le8\pi$ and all even $V\ne0$ with mean value zero (see \cite[(2.9)]{HL}). For the stationary problem with positive degradation Wang, Wang and Yang \cite[Theorem~1.2]{WWY19} showed that a nonconstant solution on the disc which is invariant under the rotation by $2\pi/n$ requires a mass larger than $64/\pi$ for $n=2$ and larger than $8\pi$ for $n\ge3$.
\newpar
Stationary solutions which concentrate at prescribed numbers of interior and boundary points have been constructed by del Pino and Wei \cite{dPW06} on planar domains with positive degradation and by Ahmedou, Bartsch and Hu \cite{ABH26} on Riemann surfaces with boundary. In these results the mass tends to a multiple of $4\pi$. Away from such masses Ahmedou, Hu and Wang \cite{AHW26} computed the Leray--Schauder degree of the Neumann problem. For the resonant masses (to which $8\pi$ belongs) Ahmedou, Hu, Wang and Zhang \cite{AHWZ26} developed a Morse theory under nondegeneracy assumptions on a reduced functional. For two boundary points of the disc and constant weight these assumptions are not satisfied, since the reduced functional is invariant under rotations. However, their asymptotic relation between mass and concentration scale does not need this nondegeneracy and contains our upcoming Theorem~\ref{thm:bubble} as a special case. In the present paper we give a direct proof of this theorem in the even class, which is based on an exact identity for even equilibria.
\newpar
For the time dependent mean-free parabolic--elliptic problem on the disc Choi and Seo \cite[Theorem~1.1]{CS26} proved that at every mass of at least $4\pi$ an open and dense set of positive initial densities leads to finite-time blow-up or to growth in infinite time. The even densities form a closed subset of this class without interior points. Thus a result for generic data does not decide what happens in the class considered here. Furthermore, the perturbations used there to show the instability of an even equilibrium are odd.
\paragraph{What is new in the present paper.} Let us summarize in which points our results are new according to our knowledge, and let us compare them with the known results.
\begin{enumerate}[label=\textup{(\alph*)}]
\item \emph{Sharp energy levels for concentrating sequences.} If one inserts the Green function of the disc into the formula for the critical values at infinity in \cite[Proposition~1.1]{AHWZ26}, one gets precisely the levels $\Eint$ and $\Ebd$. Our upcoming Theorem~\ref{thm:sharp} shows that these levels are sharp lower bounds for all concentrating sequences of even densities. The densities need not be stationary and need not have a special profile. Thus the concentration at the boundary costs less energy than the concentration at the center, although both need the same mass $8\pi$. For the whole plane Yang \cite{Yang26} recently computed how the free energy behaves along explicit paths which concentrate at several points.
\item \emph{The critical infimum under symmetry.} On closed surfaces Ding, Jost, Li and Wang \cite{DJLW97} gave a sufficient condition for the solvability of the mean field equation at the critical mass $8\pi$, and Yang and Zhu \cite[Theorem~1]{YZ20} extended this to functions which are invariant under a finite group of isometries. For the Neumann problem on surfaces with boundary Li, Liu, Liu and Zhu \cite[Theorem~1.2]{LLLZ26} gave a corresponding condition at the mass $4\pi$, which is not satisfied on the disc with constant weight. For the half-turn on the disc our Theorem~\ref{thm:H0} determines the exact value of the critical infimum and shows by a direct inequality that it is not attained. The results for closed surfaces cannot be applied to the doubled disc, since the doubled metric is only Lipschitz continuous across the unit circle, and this is precisely the place where the boundary bubbles are located. Furthermore, our Theorem~\ref{thm:limit} describes the limits of near-minimizers, which need not solve the equation. They always concentrate at two opposite boundary points, but never at the center. Among the radially symmetric densities of mass $\lambda\le8\pi$ the constant density is the only minimizer \cite[Corollary~4.7]{MLL26}. As a consequence of our Theorem~\ref{thm:HL} we will see that this is no longer true at $\lambda=8\pi$ if one admits all even densities. On the unit sphere $\Sph$ with its standard metric the situation is different. There two opposite bubbles need the mass $16\pi$, and Chang and Yang conjectured that up to this mass the constants still minimize the corresponding potential functional among all functions $V$ with $\int_{\Sph}xe^V=0$. This has been proved by Gui and Moradifam \cite[Theorem~1.2]{GM18}. In particular, it holds for all even functions. The corresponding inequality for densities on $\Sph$ whose center of mass is zero has recently been proved by Ghosh, Karmakar, Sinha and Verma \cite[Theorem~1.1]{GKSV26}. Sharp inequalities of Onofri type on $\Sph$ with weights which behave like $|x-p_i|^{2\alpha_i}$ near finitely many points $p_i$ are due to Mancini \cite{Man15}. At the parameter $8\pi$ he determined the infimum and showed that it is not attained if there is at least one $\alpha_i>0$ \cite[Theorem~1.1]{Man15}. For two opposite points with the same $\alpha$ and for axially symmetric functions he also obtained a sharp inequality at the parameter $8\pi(1+\alpha)$ \cite[Remark~2.1]{Man15}. The potentials of our explicit family solve an equation of this type with $\alpha=1$ (see Section~\ref{sec:liouville}), but here the functions are only even and not axially symmetric.
\item \emph{Equilibria below the critical mass.} We will present explicit even potentials $V$ with $I(8\pi,V)<0$. Thus the functional of Horstmann and Lucia takes negative values, and this disproves the conjecture in \cite{HL}. In view of the result of Wang, Wang and Yang \cite{WWY19} for $n\ge3$ the half-turn is an exceptional symmetry. Furthermore, for every mass slightly below $8\pi$ there are at least two nonconstant even equilibria, one with negative and one with positive potential energy (see Corollary~\ref{cor:three}). The existence of nonconstant equilibria which blow up at two antipodal boundary points while their masses tend to $8\pi$ also follows from \cite[Corollary~1.3]{ABH26}, and by \cite[Proposition~2.3]{AHWZ26} these masses tend to $8\pi$ from below. (We cite the preprint of \cite{ABH26} here. The corresponding Corollary~1.4 of the published version requires that a reduced function is a Morse function. On the disc this is not the case, since the reduced function is invariant under rotations and thus its critical points are not isolated.) However, it is not discussed there whether or not these equilibria are even.
\item \emph{An exact formula for the distance to the boundary level.} By our Theorem~\ref{thm:singOnofri} below the difference $J(f)-\Ebd$ is the sum of a deficit in the logarithmic Hardy--Littlewood--Sobolev (HLS) inequality and an explicit weighted integral of $f$. The deficit vanishes only for the Liouville family and its rotations. Thus one has to compare these two terms to decide whether or not the infimum is attained. This will be done in Section~\ref{sec:nonattainment}.
\item \emph{The energy of the radially symmetric equilibrium above the critical mass.} The equilibrium which concentrates at the center for $\lambda\downarrow8\pi$ is known \cite{ABH25,MW26}. Proposition~\ref{prop:supercriticalcentre} shows that the difference between its energy and the energy of the constant state is strictly decreasing along the whole branch, and it gives the limits of this difference at both ends of the branch.
\item \emph{Consequences for the evolution.} For radially symmetric initial data of mass $8\pi$ and an elliptic signal equation Mao, Liu and Li \cite[Theorem~1.1]{MLL26} proved the convergence to the constant density. For all smooth even initial data of mass $8\pi$ and the parabolic--parabolic system the global existence has been proved in \cite[Corollary~1.6(iii)]{PRM26}. Theorem~\ref{thm:E} below describes the behaviour of these solutions for $t\to\infty$ if the initial energy is low enough. As far as we know, the connection between the critical infimum and the long-time behaviour has not been considered before. For the parabolic--elliptic system the concentration of unbounded global solutions at masses in $4\pi\N$ has been described in \cite{OSS07} and \cite[p.~608 and Theorems~6 and~7]{Suz15b} (see also Section~\ref{sec:dynamics}). For masses in $(4\pi,\infty)\setminus4\pi\N$ Horstmann and Wang \cite{HW01} constructed unbounded solutions from initial energies below the stationary ones (compare \cite[Lemma~13]{OSS07} for the parabolic--elliptic system). In \cite[Theorem~2]{Hor02} the same has been done with radially symmetric initial data for the system without degradation on a disc and for masses in $(8\pi,\infty)\setminus8\pi\N$. For radially symmetric initial data of mass larger than $8\pi$ and the parabolic--parabolic system with degradation Mizoguchi and Winkler showed in \cite{MWb}, according to \cite[Theorem~A]{Mi20}, that such solutions blow up in finite time, and according to \cite[p.~3325]{Mi16} Mizoguchi showed a criterion of this kind also in \cite{MiNP} (for another proof see \cite[Theorem~1.1]{Mi20}). (To our knowledge \cite{MWb} and \cite{MiNP} are unpublished. Therefore we cite their results as they are stated in \cite{Mi16,Mi20}.) Recently Mao, Liu and Li \cite[Proposition~1.1]{MLL26b} improved an estimate by Mizoguchi and Winkler (see (1.6) there) for radially symmetric functions on the disc to a logarithmic inequality between the energy and its dissipation. With the arguments of \cite{Hor02,HW01} we will show in Corollary~\ref{cor:supercritical-parabolic} below for even initial data and for every mass above $8\pi$ (also for the multiples of $4\pi$) that the density becomes unbounded in finite or infinite time if the initial energy is low enough. At the mass $8\pi$ there is a gap between the stationary energies and the boundary level (see Theorem~\ref{thm:gap}), and Theorem~\ref{thm:E} below describes all limiting measures for initial energies in this gap. For the mass $4\pi$ our Theorem~\ref{thm:single} gives solutions of the full parabolic--parabolic system which concentrate at one prescribed boundary point as $t\to\infty$. As far as we know, the existence of such solutions has only been shown for the parabolic--elliptic system so far \cite[Theorem~8.2]{CS26}.
\end{enumerate}
On the other hand, some of our stationary results are contained in more general known results. This concerns the mass deficit in Theorem~\ref{thm:bubble}, the existence of the equilibria in Proposition~\ref{prop:supercriticalcentre} and the compactness of the equilibria of mass $8\pi$ in Proposition~\ref{prop:stationarycompact} of the present paper.
\subsection{Main ideas and outline of the present paper}\label{sec:outline}
\begin{figure}[!t]
\centering
\includegraphics{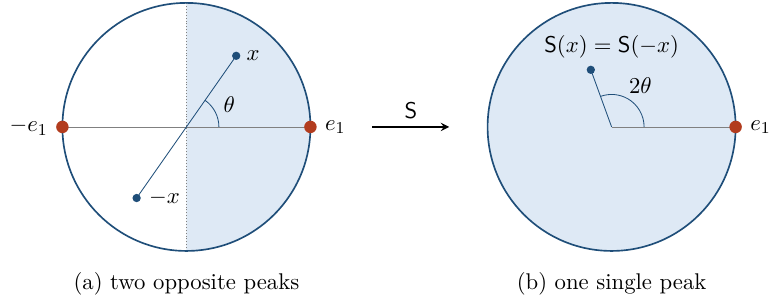}
\caption{The map $\mathsf S$ on the disc. (a) Two peaks at the opposite boundary points $e_1=(1,0)$ and $-e_1$, and two opposite points $x$ and $-x$. (b) The images under $\mathsf S$. Both peaks are mapped to one single peak at $e_1$, and $x$ and $-x$ have the same image. The shaded half-disc in (a) is already mapped onto the whole disc.}
\label{fig:squaremap}
\end{figure}

Before we start with our analysis, we want to explain what will be shown in the present paper and which ideas are behind the proofs. At the same time this gives the outline of the paper.
\newpar
\emph{The basic question.} Let us consider a density on $B$ with a peak of mass $m$ and small width $\mu$ near a point $x_0\in\overline B$. To describe such a peak, let $Q\ge0$ be a fixed bounded profile on $\R^2$ with compact support and $\int_{\R^2}Q=m$. We shrink this profile to the width $\mu$ and multiply it by $\mu^{-2}$, so that the mass does not change, i.e. we set
\[
 f(x):=\frac1{\mu^2}\,Q\Big(\frac{x-x_0}\mu\Big)\qquad(x\in B).
\]
As $\mu\to0$, this density $f$ concentrates at $x_0$. (For $x_0\in\partial B$ we choose the support of $Q$ in the open half-plane $\{z\cdot x_0<0\}$, so that the peak lies in $B$ for small $\mu$.) With the substitution $x=x_0+\mu z$ we see that the entropy of the peak is given by
\[
 \int_Bf\log f=2m\log\frac1\mu+\int_{\R^2}Q\log Q .
\]
Thus it becomes large if the peak gets narrower. On the other hand, the cells in the peak attract each other by the signal which they produce, and this lowers the energy by $\frac12\langle f,Nf\rangle$. If $x_0$ lies in the interior, then near $x_0$ the kernel of the operator $N$ is equal to $\frac1{2\pi}\log\frac1{|x-y|}$ up to a bounded term (see \eqref{eq:N} below). For $y=x_0+\mu z'$ we have $|x-y|=\mu|z-z'|$, and therefore the same substitution leads to
\[
 \frac12\langle f,Nf\rangle=\frac{m^2}{4\pi}\log\frac1\mu+O(1).
\]
If $x_0$ lies on the boundary, then the kernel contains in addition the term $\frac1{2\pi}\log\frac1{|x^*-y|}$ with the reflected point $x^*=x/|x|^2$, since the Neumann condition acts like a mirror. In the peak the distance between $x^*$ and $y$ is of order $\mu$, too. Thus this term gives the same contribution once more, and the energy is lowered by twice the amount. Altogether the energy of the peak is up to bounded terms equal to
\[
 2m\Big(1-\frac m{8\pi}\Big)\log\frac1\mu\quad\text{in the interior},\qquad
 2m\Big(1-\frac m{4\pi}\Big)\log\frac1\mu\quad\text{at the boundary}
\]
(compare Remark~\ref{rem:mass}). We see that the logarithmic terms cancel each other precisely for $m=8\pi$ in the interior resp. for $m=4\pi$ at the boundary. This means that even densities of mass $8\pi$ can concentrate at the center or at two opposite boundary points while their energy stays bounded. Which of these two configurations needs less energy can only be seen from the remaining terms, which stay bounded as $\mu\to0$. In contrast to the logarithmic terms they depend on the profile. For the mass $8\pi$ the most important profile and the corresponding density are given by
\[
 Q(z)=\frac8{(1+|z|^2)^2},\qquad
 f(x)=\frac1{\mu^2}\,Q\Big(\frac{x-x_0}\mu\Big)=\frac{8\mu^2}{(\mu^2+|x-x_0|^2)^2}
\]
(where $Q$ has to be cut off outside of a large disc, see the proof of Lemma~\ref{lem:int}). The function $Q$ is a stationary density of the Keller--Segel system in the whole plane, and in the radially symmetric solutions of Herrero and Vel\'azquez \cite[Theorem~2]{HV96} it describes the shape of the peak near the blow-up time. Furthermore, the logarithmic HLS inequality for the mass $8\pi$ says that
\begin{equation}\label{eq:HLSeight}
 \int_{\R^2}g\log g+\frac1{4\pi}\iint_{\R^2\times\R^2}g(x)\log|x-y|\,g(y)\dd x\dd y\ \ge\ 8\pi(\log8-1)
\end{equation}
holds for every density $g\ge0$ on $\R^2$ with the mass $8\pi$, finite entropy and finite logarithmic moment. Up to translations and dilations $Q$ is the only density with equality (see Section~\ref{sec:aux}). If $g$ is the profile of a peak in the interior, then the left-hand side of \eqref{eq:HLSeight} is exactly the part of the remaining terms which depends on the profile, and the other part comes from the regular part of the Green function. Thus no other profile than $Q$ leads to smaller remaining terms in the interior. At the boundary the part of $Q$ in the half-plane $\{z\cdot x_0<0\}$, which has the mass $4\pi$, plays the same role. Our first aim is to compute the smallest possible values of the remaining terms exactly. After this we use the result to study the minimizers of the energy, the equilibria and the solutions of the time dependent problem.
\newpar
\emph{The two energy levels.} Section~\ref{sec:prelim} collects some properties of the Neumann Green function and of the free energy. Our main tool is the logarithmic HLS inequality in the whole plane, i.e. \eqref{eq:HLSeight} and its version for other masses. To use it on the disc, we extend the densities in Section~\ref{sec:doubling} by the inversion in the unit circle. In this way a boundary peak of mass $4\pi$ becomes a peak of mass $8\pi$ in the plane, i.e. a peak with the critical mass of the plane. In Section~\ref{sec:lower} we cut a concentrating density into the parts near the concentration points and a remaining part of small mass. The inequality gives a lower bound for the energy of each peak, the interaction of two opposite peaks can be computed from the Green function, and the remaining part cannot lower the energy in the limit. This leads to the lower bounds $\Eint$ and $\Ebd$. To see that $\Ebd$ cannot be improved, we need densities whose energies tend to this level. Here we use the map $\mathsf S(x)=(x_1^2-x_2^2,2x_1x_2)$. In polar coordinates it is given by $(r,\theta)\mapsto(r^2,2\theta)$, i.e. it doubles the angles. Therefore it has the same value at $x$ and $-x$ and maps two opposite boundary peaks to one single peak (see Figure~\ref{fig:squaremap}). For a single peak we know the optimal densities. If we go back to the disc with help of $\mathsf S$, we get the explicit Liouville family in Section~\ref{sec:liouville}. Together this proves Theorem~\ref{thm:sharp}.
\newpar
\emph{The critical infimum.} Knowing the cost of a boundary peak leaves a second question. How can we compare this cost with the energy of a density spread over the disc? In Section~\ref{sec:nonattainment} we preserve the angular mean of the density at almost every radius and compare the angular Fourier coefficients of the potentials. A Gibbs comparison on each circle reduces the problem to densities with nonnegative cosine coefficients and vanishing sine coefficients. After doubling the angle we use the variable $t=-\log |x|^2$. After a contraction in this variable, none of the nonconstant angular terms in the integrated logarithmic interaction can increase. The choice of the contraction is the key step in the proof of \eqref{eq:H0quant}.
\newpar
\emph{Minimizers and equilibria.} Since $\Ebd$ is smaller than the energy $\Econst$ of the constant density, the constant density is not a minimizer at the mass $8\pi$. In Section~\ref{sec:HL} we use this for masses slightly below $8\pi$. For these masses a minimizer exists, and it is not constant, since its potential energy $I(\lambda,V)$ is negative, whereas $I(\lambda,0)=0$. The constant solution is a local minimizer, too, and between these two solutions there is a third one of mountain pass type. At the mass $8\pi$ itself the infimum $\Emin_{\mathrm c}$ of the energy is not attained. The idea of Section~\ref{sec:compact} is as follows: A minimizing sequence either has a limit which is a minimizer, or it concentrates at the center or at two opposite boundary points. The first case is not possible by Theorem~\ref{thm:H0}, and the center needs too much energy. Thus every minimizing sequence concentrates at two opposite boundary points (see Theorem~\ref{thm:C}). In Section~\ref{sec:limit} the same idea is applied to near-minimizers whose masses increase to $8\pi$. Section~\ref{sec:H0prime} gives an exact formula for $J(f)-\Ebd$ and all densities for which the deficit in this formula vanishes.
\newpar
\emph{Concentrating equilibria.} Of course an equilibrium has to satisfy an equation, and this gives more information than the energy alone. In Section~\ref{sec:formal} we derive an exact identity for even equilibria. One side of it contains the factor $8\pi-\lambda$, and the other side measures how far the mass is away from the boundary. From this identity we see that even equilibria can only concentrate at two opposite boundary points if their masses are smaller than $8\pi$ and tend to $8\pi$, and that the missing mass is asymptotically proportional to the width of the peaks (see Theorem~\ref{thm:bubble}). In the same section we compute the energy of the radially symmetric equilibrium which concentrates at the center as its mass decreases to $8\pi$. Furthermore, we get the profile of the minimizers on the whole disc and the expansion of the minimal energy as $\lambda\uparrow8\pi$. In Section~\ref{sec:H0} we fix the mass $8\pi$. There the even equilibria with an energy below a given number smaller than $\Eint$ form a compact set, since no concentration is possible. As a consequence, the energies of all even equilibria lie above the level $\Ebd$ with a common positive distance (see Theorem~\ref{thm:gap}).
\newpar
\emph{The time dependent problem.} In Section~\ref{sec:dynamics} we use that the free energy decreases along each solution and that it is never smaller than the energy $J$ of the density. Thus a solution can only concentrate in a certain way if its initial energy is at least equal to the corresponding level. The global existence for even initial data of mass $8\pi$ has been proved in \cite{PRM26} by a comparison of masses: A singular set at a finite time contains strictly less than the whole mass, whereas each even singular set needs at least the mass $8\pi$. Thus we only have to study the behaviour for large times. For the behaviour as $t\to\infty$ we choose times at which the energy dissipation is small. At these times the solution either comes close to an equilibrium or it concentrates. If the initial energy is close enough to $\Ebd$, then by Theorem~\ref{thm:gap} there is no equilibrium with such a low energy, and also the center needs too much energy. Therefore only the concentration at two opposite boundary points remains (see Theorem~\ref{thm:E}). The same idea shows that above the mass $8\pi$ the density becomes unbounded if the initial energy is below the energies of all even equilibria. Furthermore, for the mass $4\pi$ and without any symmetry it leads to solutions which concentrate at one boundary point. In this last case we have to prove the required energy gap separately (see Theorem~\ref{thm:single}).
\newpar
Finally, some open questions are collected in Section~\ref{sec:open}, and in Section~\ref{sec:coefficients} the results are transferred to general coefficients.
\section{Preliminaries}\label{sec:prelim}

\subsection{The Neumann Green function}\label{sec:green}
Let $N(x,y)$ denote the integral kernel of the operator $f\mapsto Nf$, i.e.\ the Neumann Green function of $B$ with mean value zero. If we set $q(x,y)=|x|^2|y|^2-2x\cdot y+1$, then we have (see \cite[(4.3)]{KTW05})
\begin{equation}\label{eq:N}
N(x,y)=\frac1{2\pi}\log\frac1{|x-y|}-\frac1{4\pi}\log q(x,y)+\frac{|x|^2+|y|^2}{4\pi}-\frac{3}{8\pi}.
\end{equation}
For $y\ne0$ let $y^*=y/|y|^2$ denote the inversion of $y$ in the unit circle. Then an easy calculation gives us
\begin{equation}\label{eq:q}
q(x,y)=|y|^2|x-y^*|^2,\qquad q(x,y)=|x-y|^2+(1-|x|^2)(1-|y|^2)\ \ge\ |x-y|^2\quad(x,y\in B),
\end{equation}
where the second identity also holds for $y=0$. Because of $|x-y|^2\le q(x,y)\le|x-y|^2+1\le5$ we get the bounds
\begin{equation}\label{eq:Nbounds}
\frac1{2\pi}\log\frac1{|x-y|}-\frac{\log5}{4\pi}-\frac3{8\pi}\ \le\ N(x,y)\ \le\ \frac1\pi\log\frac1{|x-y|}+\frac1{8\pi}\qquad(x,y\in B,\ x\ne y).
\end{equation}
Now we write $N(x,y)=\frac1{2\pi}\log\frac1{|x-y|}+H(x,y)$. Since $q(x,y)\ge(1-|x||y|)^2$ holds, the regular part $H$ is continuous on $B\times B$. The Robin function $R$ is given by
\begin{equation}\label{eq:robin}
R(x):=H(x,x)=-\frac1{2\pi}\log(1-|x|^2)+\frac{|x|^2}{2\pi}-\frac3{8\pi}\qquad(x\in B).
\end{equation}
In particular, we have $R(0)=-3/(8\pi)$ and $R(x)\to+\infty$ as $|x|\to1$. For $p\in\partial B$ we have $q(x,p)=|x-p|^2$, and thus the coefficient of the logarithm is twice as large at the boundary. Furthermore, $N(p,-p)=\frac1{8\pi}-\frac1\pi\log2$ holds.
\subsection{Free energy}
For zero degradation we also use \eqref{eq:centered-energy} for trial pairs. In this subsection the second argument $V$ is a trial potential with mean value zero, i.e. we consider
\begin{equation}\label{eq:Lyap}
\E(f,V)=\int_B f\log f-\int_BfV+\frac12\int_B|\nabla V|^2,
\qquad\int_BV=0.
\end{equation}
For a nonnegative density $f$ of mass $8\pi$ and finite entropy the reduced energy, which only depends on the density, is given by
\begin{equation}\label{eq:J}
J(f):=\int_B f\log f-\frac12\langle f,Nf\rangle,\qquad \langle f,Nf\rangle:=\iint_{B\times B}f(x)N(x,y)f(y)\dd x\dd y .
\end{equation}
To see that $Nf$ is well defined as a weak solution of the Neumann problem, let $V\in H^1(B)$ have mean value zero and let $\|\nabla V\|_2\le1$. The Moser--Trudinger inequality \cite{NSY} bounds $\int_Be^{|V|}$ by a constant $C_{B,1}$, and thus Jensen's inequality gives
\begin{equation}\label{eq:entropyineq}
 \int_B f|V|\le\int_B f\log\frac{f}{8\pi}+8\pi\log C_{B,1}.
\end{equation}
Therefore we have $Nf\in H^1(B)$ and $\int_B fNf=\|\nabla Nf\|_2^2$. If we apply the same estimate to $f-\min(f,n)$, whose mass and entropy tend to zero, we see that $N\min(f,n)\to Nf$ in $H^1(B)$. Since $N(x,y)$ is bounded from below, the kernel representation in \eqref{eq:J} follows by monotone convergence.
\newpar
Now we fix the density $f$ and ask which potential $V$ gives the smallest value of $\E(f,V)$. For this we test the equation $-\Delta Nf=f-8$ with $V$. Since $V$ has the mean value zero, the constant does not contribute, and we get
\[
 \int_B\nabla Nf\cdot\nabla V=\int_B(f-8)V=\int_BfV .
\]
For $V=Nf$ this is again $\int_B|\nabla Nf|^2=\int_BfNf$. Therefore
\[
 \frac12\int_B|\nabla(V-Nf)|^2=\frac12\int_B|\nabla V|^2-\int_B\nabla V\cdot\nabla Nf+\frac12\|\nabla Nf\|_2^2
 =\frac12\int_B|\nabla V|^2-\int_BfV+\frac12\int_BfNf .
\]
We solve this identity for the first two terms on the right-hand side and add the entropy $\int_Bf\log f$ on both sides. This gives
\begin{equation}\label{eq:EJ}
\E(f,V)=J(f)+\frac12\int_B|\nabla(V-Nf)|^2\ \ge\ J(f).
\end{equation}
Equality holds if and only if $V-Nf$ is constant, and since both functions have the mean value zero, this means $V=Nf$. Thus $Nf$ is the potential with the smallest energy for the given density $f$, and $J(f)$ is this smallest energy.
\newpar
In the next step we compare the density $f$ with the best density for the given potential $Nf$. For $f\in\K$ we put $q_f=8\pi e^{Nf}/\int_Be^{Nf}$. Then the link between the energy $J$ of the density and the potential functional $I(8\pi,\cdot)$ of Horstmann and Lucia \cite[(1.8)]{HL} is given by
\begin{equation}\label{eq:I}
 J(f)=8\pi\log8+I(8\pi,Nf)+\int_Bf\log\frac f{q_f}\ \ge\ 8\pi\log8+I(8\pi,Nf).
\end{equation}
To see this we first take the logarithm of $q_f$. Because of $8\pi=8\cdot\pi$ we have
\[
 \log q_f=\log8+Nf-\log\Big(\frac1\pi\int_Be^{Nf}\Big).
\]
We multiply this equation by $f$ and integrate over $B$. Since $\int_Bf=8\pi$, we get
\[
 \int_Bf\log q_f=8\pi\log8+\int_BfNf-8\pi\log\Big(\frac1\pi\int_Be^{Nf}\Big).
\]
Now we write $\int_Bf\log f=\int_Bf\log\frac f{q_f}+\int_Bf\log q_f$ in \eqref{eq:J}. One half of $\int_BfNf$ is cancelled by the interaction term in $J(f)$, and the other half is equal to $\frac12\int_B|\nabla Nf|^2$. Together with the last term this is exactly $I(8\pi,Nf)$, and the equality in \eqref{eq:I} follows. For the inequality we put $a=f/q_f$. Since $f$ and $q_f$ have the same mass, we have
\[
 \int_Bf\log\frac f{q_f}=\int_Bq_f\,(a\log a-a+1)\ \ge\ 0,
\]
because $a\log a-a+1\ge0$ holds for all $a\ge0$, where equality holds only for $a=1$. Thus this relative entropy vanishes if and only if $f=q_f$. (Compare the corresponding formula for $\E$ in \cite[Remark~5.1]{PRM26}.) In particular, each $f\in\K$ with $J(f)<8\pi\log8$ gives us a potential with $I(8\pi,Nf)<0$.
\newpar
We can also go in the opposite direction. For an even $W\in H^1(B)$ with mean value zero we put $q_W=8\pi e^W/\int_Be^W$. By the Moser--Trudinger inequality this density has finite entropy, so that $q_W\in\K$. If we insert $\log q_W=W+\log8-\log(\frac1\pi\int_Be^W)$ in \eqref{eq:Lyap} and use \eqref{eq:EJ}, we get
\[
 J(q_W)\le\E(q_W,W)=8\pi\log8+I(8\pi,W).
\]
Together with \eqref{eq:I} this shows that
\[
 \inf_{\K}J=8\pi\log8+\inf I(8\pi,\cdot),
\]
where the infimum on the right-hand side is taken over all even functions in $H^1(B)$ with mean value zero. Furthermore, one of the two infima is attained if and only if the other one is attained: If $f$ is a minimizer of $J$, then $Nf$ is a minimizer of $I(8\pi,\cdot)$, and if $W$ is a minimizer of $I(8\pi,\cdot)$, then $q_W$ is a minimizer of $J$. Thus all statements about minimizers of the functional in \cite{HL} at the mass $8\pi$ can be compared with the statements about $J$ in the present paper.
\newpar
Let us mention that for the time dependent problem Horstmann and Lucia use in \cite[(6.1)]{HL} a second functional, namely the Lyapunov functional of Gajewski and Zacharias \cite{GZ}, which depends on the density and on the potential. There the density $U$ is normalized to the mass one. If we put $f=\lambda U$, then this functional is equal to $\E(f,V)-\lambda\log\lambda+(\pi-1)\lambda$. Thus it differs from \eqref{eq:Lyap} only by a constant. The conjecture in \cite[Section~2]{HL}, however, concerns the potential functional $I(\lambda,\cdot)$.
\newpar
For $\varrho=0$ and $\lambda=8\pi$ the stationary pairs from the introduction satisfy $V=Nf$ and $f=q_f$. These are exactly the smooth positive critical points of $J$ under the mass constraint, since for them $1+\log f-Nf$ is constant. Furthermore, $N$ commutes with the half-turn. Thus it is sufficient to consider even variations if $f$ is even. Since $R(0)=-3/(8\pi)$, the level $\Eint$ in \eqref{eq:thresholds} can be
written as $\Eint=8\pi(\log8-1)-32\pi^2R(0)$. Here the first term is the
sharp constant in the logarithmic HLS inequality for the mass $8\pi$ (see
Lemma~\ref{lem:self}(i) below), and the second one comes from the regular
part of the Green function. Furthermore, for the constant density $8$ we
have $N8=0$ and thus $J(8)=8\pi\log8=\Econst$.

\subsection{Auxiliary estimates}\label{sec:aux}
Our main tool is the sharp logarithmic HLS inequality in the whole plane. It has been shown by Beckner \cite[Theorem~2]{Beckner} and by Carlen and Loss \cite{CL} (see \cite[Theorem~1.2]{Carlen24} for the form which we use here):
\begin{knowntheorem}[Beckner; Carlen \& Loss]
Let $h\ge0$ be a density on $\R^2$ with $\int_{\R^2} h=1$, $h\log h\in L^1$ and $\int_{\R^2} h(x)\log(2+|x|)\dd x<\infty$. Then
\begin{equation}\label{eq:HLSone}
 \int_{\R^2}h\log h+2\iint_{\R^2\times\R^2}h(x)\log|x-y|\,h(y)\dd x\dd y\ \ge\ -(1+\log\pi),
\end{equation}
and equality holds if and only if there are $a\in\R^2$ and $s>0$ with
\[
 h(x)=\frac1\pi\,\frac{s^2}{(s^2+|x-a|^2)^2}\qquad(x\in\R^2).
\]
\end{knowntheorem}
This means that the entropy of a density controls its logarithmic interaction, and the constant on the right-hand side cannot be improved.
\newpar
The following two lemmas contain all the estimates for the entropy and the interaction which we will need for our results below. In the concrete applications throughout the paper we will only have to say to which densities we apply them. In the picture of Section~\ref{sec:outline} the first lemma gives a lower bound for the energy of a single peak, and with the second one we can separate a peak from the rest of the density.

\begin{lemma}[Estimates for the self-energy]\label{lem:self}
Let $m>0$ and $\CHLS(m)=m(1+\log\pi-\log m)$.
\begin{enumerate}[label=\textup{(\roman*)}]
\item \textup{(Logarithmic HLS inequality for the mass $m$)} Let $g\ge0$ on $\R^2$ with $\int_{\R^2} g=m$, $g\log g\in L^1$ and $\int_{\R^2} g\log(2+|x|)<\infty$. Then
\begin{equation}\label{eq:HLS}
\int_{\R^2} g\log g+\frac2m\iint_{\R^2\times\R^2} g(x)\log|x-y|\,g(y)\dd x\dd y\ \ge\ -\CHLS(m),
\end{equation}
and equality holds if and only if $g(x)=ms^2/[\pi(s^2+|x-a|^2)^2]$ with some $a\in\R^2$ and $s>0$. For $m=8\pi$ we have $-\CHLS(8\pi)=8\pi(\log8-1)$. If $m\le8\pi$ and $\diam\supp g<1$, then \eqref{eq:HLS} also holds with the factor $1/(4\pi)$ instead of $2/m$.
\item Let $f\ge0$ be a density on $B$ with the mass $m$ and finite entropy, and let us suppose that $N(x,y)\le\frac{\kappa}{2\pi}\log\frac1{|x-y|}+M$ holds on the support of $f$ with some constants $\kappa\ge0$ and $M\in\R$. Then
\begin{equation}\label{eq:self}
 \int_B f\log f-\frac12\langle f,Nf\rangle\ \ge\ \Big(1-\frac{\kappa m}{8\pi}\Big)\int_B f\log f-\frac{\kappa m}{8\pi}\CHLS(m)-\frac M2m^2 .
\end{equation}
One can always take $\kappa=2$ and $M=1/(8\pi)$. If $f$ has its support in $\overline{B_r(x_0)}$ with $r<1-|x_0|$, one can take $\kappa=1$ and the maximum $M$ of $H$ on $\overline{B_r(x_0)}^{\,2}$.
\item If the masses of densities $f_k$ as in \textup{(ii)} tend to zero, then $\liminf\big(\int_B f_k\log f_k-\frac12\langle f_k,Nf_k\rangle\big)\ge0$.
\end{enumerate}
\end{lemma}

\begin{proof}
The three parts build on each other. Part (i) is the logarithmic HLS inequality for an arbitrary mass, part (ii) follows from it if we compare the kernel $N$ with the logarithm, and part (iii) is a consequence of (ii) for small masses. In the following $t_+=\max\{t,0\}$ denotes the positive part of a number $t$.
\newpar
\emph{Part} (i)\emph{, absolute convergence.} First we show that the double integral in \eqref{eq:HLS} converges absolutely, so that both sides of this inequality are well defined. For $|x-y|\ge1$ we have $|x-y|\le|x|+|y|\le(2+|x|)(2+|y|)$ and therefore
\[
 0\le\log|x-y|\le\log(2+|x|)+\log(2+|y|) .
\]
Thus the integral of $g(x)g(y)|\log|x-y||$ over all pairs with $|x-y|\ge1$ is at most $2m\int_{\R^2} g\log(2+|x|)$, which is finite by assumption. For $0<|x-y|<1$ we use Young's inequality
\[
 ab\le a\log a-a+e^b\qquad(a\ge0,\ b\in\R).
\]
(For fixed $b$ the function $a\mapsto a\log a-a-ab$ attains its minimum at $a=e^b$, and this minimum is equal to $-e^b$.) With $a=g(y)$ and $b=\log(1/|x-y|)$ this gives us
\[
 g(y)\log\frac1{|x-y|}\le(g(y)\log g(y))_++\frac1{|x-y|} .
\]
We integrate this inequality over the disc $\{y:|x-y|<1\}$, where $\int_{\{|x-y|<1\}}\dd y/|x-y|=2\pi$. After this we multiply by $g(x)$ and integrate over $x$. Then we see that the integral of $g(x)g(y)|\log|x-y||$ over all pairs with $|x-y|<1$ is at most $m(\int_{\R^2}(g\log g)_++2\pi)$, which is finite, too.
\newpar
\emph{Part} (i)\emph{, the inequality.} Now let us consider $h=g/m$. This is a density with $\int_{\R^2} h=1$ and finite logarithmic moment. Because of
\begin{equation}\label{eq:massscaling}
\begin{aligned}
 \int_{\R^2} h\log h&=\frac1m\int_{\R^2} g\log g-\log m,\\
 \iint_{\R^2\times\R^2} h(x)\log|x-y|\,h(y)\dd x\dd y&=\frac1{m^2}\iint_{\R^2\times\R^2} g(x)\log|x-y|\,g(y)\dd x\dd y
\end{aligned}
\end{equation}
we also have $h\log h\in L^1$, and we can apply \eqref{eq:HLSone} to $h$. If we insert \eqref{eq:massscaling} and multiply the inequality by $m$, we get
\[
 \int_{\R^2} g\log g-m\log m+\frac2m\iint_{\R^2\times\R^2} g(x)\log|x-y|\,g(y)\dd x\dd y\ \ge\ -m(1+\log\pi).
\]
Since $-m(1+\log\pi)+m\log m=-\CHLS(m)$, this is exactly \eqref{eq:HLS}. Equality holds for $g$ if and only if it holds for $h$ in \eqref{eq:HLSone}, i.e. if and only if $g=mh$ with $h(x)=s^2/[\pi(s^2+|x-a|^2)^2]$ for some $a\in\R^2$ and $s>0$. For $m=8\pi$ we have $\CHLS(8\pi)=8\pi(1+\log\pi-\log(8\pi))=8\pi(1-\log8)$.
\newpar
\emph{Part} (i)\emph{, small supports.} Now let $m\le8\pi$, and let the diameter of the support of $g$ be smaller than one. Then we have $\log|x-y|<0$ for all points $x\ne y$ of the support, so that the double integral in \eqref{eq:HLS} is nonpositive. Because of $m\le8\pi$ we have $1/(4\pi)\le2/m$ and therefore
\[
 \frac1{4\pi}\iint_{\R^2\times\R^2} g(x)\log|x-y|\,g(y)\dd x\dd y\ \ge\ \frac2m\iint_{\R^2\times\R^2} g(x)\log|x-y|\,g(y)\dd x\dd y .
\]
Thus the left-hand side of \eqref{eq:HLS} does not become smaller if we replace the factor $2/m$ by $1/(4\pi)$, and the inequality remains true.
\newpar
\emph{Part} (ii)\emph{, the inequality.} We extend $f$ by zero to $\R^2$. Then $f$ has the mass $m$ and finite entropy, and its logarithmic moment is finite, since $f$ vanishes outside of $B$. Therefore we can apply (i) to $f$. If we solve \eqref{eq:HLS} for the double integral, we get
\begin{equation}\label{eq:HLSsolved}
 \iint_{B\times B} f(x)\log\frac1{|x-y|}\,f(y)\dd x\dd y\le\frac m2\Big(\int_Bf\log f+\CHLS(m)\Big).
\end{equation}
As in \eqref{eq:J} we have $\langle f,Nf\rangle=\iint_{B\times B}f(x)N(x,y)f(y)\dd x\dd y$, since the argument given there does not depend on the value of the mass. The pairs with $x=y$ form a set of measure zero, and all other pairs for which $f(x)f(y)$ does not vanish satisfy the assumption on $N$. Because of $\kappa\ge0$ and $\iint_{B\times B} f(x)f(y)\dd x\dd y=m^2$ this assumption and \eqref{eq:HLSsolved} lead to
\[
 \frac12\langle f,Nf\rangle\le\frac\kappa{4\pi}\iint_{B\times B} f(x)\log\frac1{|x-y|}\,f(y)\dd x\dd y+\frac M2m^2\le\frac{\kappa m}{8\pi}\Big(\int_B f\log f+\CHLS(m)\Big)+\frac M2m^2 .
\]
In particular, $\langle f,Nf\rangle$ is finite, since $N$ is bounded from below by \eqref{eq:Nbounds}. If we subtract this inequality from the entropy of $f$ and collect the two terms with $\int_Bf\log f$, we get \eqref{eq:self}.
\newpar
\emph{Part} (ii)\emph{, the two choices of $\kappa$ and $M$.} For $\kappa=2$ and $M=1/(8\pi)$ the assumption on $N$ is exactly the upper bound in \eqref{eq:Nbounds}, which holds for all $x,y\in B$ with $x\ne y$. Now let the support of $f$ be contained in $\overline{B_r(x_0)}$ with $r<1-|x_0|$. For each point $x$ of this closed disc we have $|x|\le|x_0|+r<1$, and thus the disc lies in $B$. Since $H$ is continuous on $B\times B$, it has a maximum $M$ on the compact set $\overline{B_r(x_0)}^{\,2}$. Because of $N(x,y)=\frac1{2\pi}\log\frac1{|x-y|}+H(x,y)$ the assumption on $N$ is satisfied with $\kappa=1$ and this number $M$.
\newpar
\emph{Part} (iii). Let $m_k$ be the mass of $f_k$. For $m_k=0$ the expression in (iii) is equal to zero, so that we only have to consider those $k$ with $m_k>0$. Since $m_k\to0$, we may assume that $m_k<4\pi$. We use \eqref{eq:self} with $\kappa=2$ and $M=1/(8\pi)$, i.e.
\[
 \int_B f_k\log f_k-\frac12\langle f_k,Nf_k\rangle\ \ge\ \Big(1-\frac{m_k}{4\pi}\Big)\int_Bf_k\log f_k-\frac{m_k}{4\pi}\CHLS(m_k)-\frac{m_k^2}{16\pi} .
\]
Now we need a lower bound for the entropy. The function $t\mapsto t\log t$ is convex, and the disc has the area $\pi$. Therefore Jensen's inequality gives
\[
 \int_Bf_k\log f_k\ \ge\ \pi\cdot\frac{m_k}\pi\log\frac{m_k}\pi=m_k\log\frac{m_k}\pi .
\]
Since the factor $1-m_k/(4\pi)$ is positive, we can insert this bound and get
\[
 \int_B f_k\log f_k-\frac12\langle f_k,Nf_k\rangle\ \ge\ \Big(1-\frac{m_k}{4\pi}\Big)m_k\log\frac{m_k}\pi-\frac{m_k}{4\pi}\CHLS(m_k)-\frac{m_k^2}{16\pi} .
\]
As $m_k\to0$ we have $m_k\log m_k\to0$ and thus also $\CHLS(m_k)=m_k(1+\log\pi-\log m_k)\to0$. Therefore all three terms on the right-hand side tend to zero, and the limit inferior of the left-hand side is nonnegative.
\end{proof}

Let us have a look at the factor $1-\kappa m/(8\pi)$ in \eqref{eq:self}. It is positive for $m<8\pi$ if $\kappa=1$, i.e. in the interior, and for $m<4\pi$ if $\kappa=2$, i.e. at the boundary. These are exactly the critical masses from Section~\ref{sec:outline}. Thus an upper bound for the energy also gives an upper bound for the entropy as long as the mass near a point stays below the critical one. In this form we will use (ii) in Section~\ref{sec:compact}.
\newpar
For a set $P$ we denote by $\mathbf 1_P$ its indicator function, i.e. $\mathbf 1_P(x)=1$ for $x\in P$ and $\mathbf 1_P(x)=0$ for $x\notin P$. Thus $f\,\mathbf 1_P$ is the restriction of a density $f$ to $P$, extended by zero.

\begin{lemma}[Cutting a density]\label{lem:cut}
Let $f\in L^1(B)$ be nonnegative, $x_0\in\overline B$, $0<r<1/4$, $0<\delta<r/4$, and let $\eta$ be the mass of $f$ in the annulus $A=\{x\in B:\ r/2-\delta\le|x-x_0|\le r+\delta\}$. Then there is a radius $s\in[r/2,r]$ such that for $f_1=f\,\mathbf 1_{B_s(x_0)}$ and every $0\le f_2\le f-f_1$ we have
\begin{equation}\label{eq:cut}
\langle f_1,Nf_2\rangle\le\Big(\frac1\pi\log\frac1\delta+\frac1{8\pi}\Big)\|f_1\|_1\|f_2\|_1+\Big(\frac2{e\pi r}+\frac1{8\pi}\Big)\eta^2 .
\end{equation}
For two points $x_0$ and $x_0'$ one can choose the same radius $s$ if $\eta^2$ is replaced by the sum of the squares of the masses in both annuli.
\end{lemma}

\begin{proof}
Let us first explain the idea of the proof. The kernel $N(x,y)$ can only be large if $x$ and $y$ are close to each other. Since $f_1$ lives inside and $f_2$ outside of the circle $|z-x_0|=s$, this can only happen for points which lie on different sides of this circle and close to it. For a single radius $s$ the interaction of such points can be very large. However, two points $x$ and $y$ lie on different sides of the circle only for radii in an interval whose length is at most $|x-y|$. This small factor compensates the logarithm in the kernel if we take the mean value over all radii. Therefore we will find a suitable radius in $[r/2,r]$.
\newpar
\emph{The pairs of points.} For $s\in[r/2,r]$ let $f_1$ and $f_2$ be as in the lemma. Since $N(x,y)$ is bounded from below by \eqref{eq:Nbounds}, the double integral
\[
 \langle f_1,Nf_2\rangle=\iint_{B\times B}f_1(x)N(x,y)f_2(y)\dd x\dd y
\]
is well defined, where at first we do not exclude the value $+\infty$. The density $f_1$ vanishes outside of $B_s(x_0)$, and because of $0\le f_2\le f-f_1$ the density $f_2$ vanishes in $B_s(x_0)$. Thus we only have to consider pairs $(x,y)$ with $|x-x_0|<s\le|y-x_0|$, which we split into pairs with a large and pairs with a small distance.
\newpar
\emph{Pairs with $|x-y|\ge\delta$.} For these pairs \eqref{eq:Nbounds} gives us $N(x,y)\le\frac1\pi\log\frac1\delta+\frac1{8\pi}$, where the right-hand side is positive because of $\delta<1$. Therefore they contribute at most this constant times $\iint_{B\times B} f_1(x)f_2(y)\dd x\dd y=\|f_1\|_1\|f_2\|_1$, i.e. at most the first term on the right-hand side of \eqref{eq:cut}.
\newpar
\emph{Pairs with $|x-y|<\delta$.} In this case both points lie close to the circle $|z-x_0|=s$, since by the triangle inequality we have
\[
 \frac r2-\delta\le s-\delta<|x-x_0|<s\le|y-x_0|<s+\delta\le r+\delta
\]
and thus $x,y\in A$. Now let $P_s$ denote the set of all pairs $(x,y)\in B\times B$ with $|x-x_0|<s\le|y-x_0|$ and $|x-y|<\delta$, and let
\[
 T(s)=\iint_{P_s}f(x)\log\frac1{|x-y|}\,f(y)\dd x\dd y .
\]
We have just seen that $P_s\subset A\times A$ holds. Furthermore, we have $0<|x-y|<\delta<1$ for all pairs in $P_s$, so that the logarithm and the upper bound for $N(x,y)$ in \eqref{eq:Nbounds} are positive. Therefore we can use $f_1\le f$ and $f_2\le f$ and see that the pairs with $|x-y|<\delta$ contribute at most
\[
 \iint_{P_s}f(x)\Big(\frac1\pi\log\frac1{|x-y|}+\frac1{8\pi}\Big)f(y)\dd x\dd y
 \le\frac1\pi T(s)+\frac1{8\pi}\iint_{A\times A}f(x)f(y)\dd x\dd y
 =\frac1\pi T(s)+\frac{\eta^2}{8\pi} .
\]
Let us point out that $T(s)$ only depends on $f$ and $s$, but not on $f_2$. For this reason we will get one radius for all densities $f_2$. If we compare our estimates with \eqref{eq:cut}, we see that it only remains to find a radius $s\in[r/2,r]$ with $T(s)\le2\eta^2/(er)$.
\newpar
\emph{Choice of $s$.} We compute the integral of $T(s)$ over $[r/2,r]$. Let us fix two points $x,y\in A$ with $0<|x-y|<\delta$. The pair $(x,y)$ belongs to $P_s$ if and only if $|x-x_0|<s\le|y-x_0|$ holds. For $|x-x_0|\ge|y-x_0|$ there is no such $s$, and otherwise these $s$ form an interval of the length $|y-x_0|-|x-x_0|\le|x-y|$. Since the integrand in $T(s)$ is nonnegative, we can interchange the integrations by Tonelli's theorem. This leads to
\begin{align*}
 \int_{r/2}^rT(s)\dd s&\le\iint_{\{x,y\in A,\ 0<|x-y|<\delta\}}f(x)f(y)\,|x-y|\log\frac1{|x-y|}\dd x\dd y\\
 &\le\frac1e\iint_{A\times A}f(x)f(y)\dd x\dd y=\frac{\eta^2}e ,
\end{align*}
where we have used that on $(0,1)$ the function $d\mapsto d\log(1/d)$ attains its maximum $1/e$ at $d=1/e$. If $T(s)>2\eta^2/(er)$ were true for all $s\in[r/2,r]$, then the integral over this interval of length $r/2$ would be larger than $\eta^2/e$. This is a contradiction, and thus there is a radius $s\in[r/2,r]$ with $T(s)\le2\eta^2/(er)$. For this radius \eqref{eq:cut} holds, and in particular $\langle f_1,Nf_2\rangle$ is finite.
\newpar
\emph{Two points.} For two points $x_0$ and $x_0'$ let $T(s)$ and $T'(s)$ denote the corresponding integrals and $\eta$ and $\eta'$ the masses in the annuli. If we add the two estimates for the integrals, we get $\int_{r/2}^r(T(s)+T'(s))\dd s\le(\eta^2+\eta'^2)/e$. As above there is an $s\in[r/2,r]$ with $T(s)+T'(s)\le2(\eta^2+\eta'^2)/(er)$. Since $T(s)$ and $T'(s)$ are nonnegative, each of them satisfies this bound, too. Thus for this radius \eqref{eq:cut} holds at both points if we replace $\eta^2$ by $\eta^2+\eta'^2$.
\end{proof}

In the applications the numbers $r$ and $\delta$ are fixed. Because of $\delta<r/4$ the annulus $A$ has a positive distance to $x_0$. If the whole mass of a sequence of densities concentrates at $x_0$, then the masses in $A$ and outside of $B_{r/2}(x_0)$ therefore tend to zero, and the right-hand side of \eqref{eq:cut} with $f_2=f-f_1$ tends to zero, too.
\newpar
For even functions the mass in the logarithmic Moser--Trudinger inequality can be raised from $4\pi$ to $8\pi$. Thus the energy of even densities is bounded from below at the mass $8\pi$, and it makes sense to ask whether or not its infimum is attained. Without the evenness there is no such bound (compare Remark~\ref{rem:degenerate}).

\begin{lemma}[A lower bound at the critical mass]\label{lem:lowercrit}
There is a constant $C_B$ such that
\begin{equation}\label{eq:even-potential-lower}
 8\pi\log8+I(8\pi,V)\ge-C_B
\end{equation}
for every even $V\in H^1(B)$ with mean value zero, and
\begin{equation}\label{eq:even-lower}
 J(f)\ge -C_B
\end{equation}
for every even density $f$ of mass $8\pi$ and finite entropy. Furthermore, for each even $V\in H^1(B)$ with mean value zero there are $V_1,V_2\in H^1(B)$ with mean value zero, each of them invariant under the reflections across two orthogonal axes, such that $\frac12(I(8\pi,V_1)+I(8\pi,V_2))=I(8\pi,V)$.
\end{lemma}

\begin{proof}
The inequality \eqref{eq:even-potential-lower} and the construction of $V_1$ and $V_2$ are contained in \cite[Lemma~3.2(b)]{PRM26} and its proof, where the case of even functions is the case $n=2$. (The inequality for $I(8\pi,\cdot)$, which is shown there, does not contain the degradation rate.) Let us only recall the idea. Since $V$ is even, one can find two neighbouring quadrants of the disc on which $e^V$ has the same integral. If one extends the restrictions of $V$ to these two quadrants by reflections to the whole disc and subtracts the mean values, one gets the two functions $V_1$ and $V_2$. They are determined by their values on a quarter of the disc. All interior angles of this quarter disc are equal to $\pi/2$, and therefore the inequality of Chang and Yang \cite[Proposition~2.3]{CY88} for domains with corners bounds $I(8\pi,V_1)$ and $I(8\pi,V_2)$ from below. The lower bound \eqref{eq:even-potential-lower} is also contained in \cite[Proposition~4.9(a)]{HL}, where the reduction to symmetric functions is done by a symmetrization.
\newpar
It remains to show \eqref{eq:even-lower}. Let $f$ be an even density of mass $8\pi$ and finite entropy. Then $Nf$ is an even function in $H^1(B)$ with mean value zero, and \eqref{eq:I} together with \eqref{eq:even-potential-lower} for $V=Nf$ gives \eqref{eq:even-lower}.
\end{proof}

\section{Three identities}\label{sec:doubling}

The first two identities of this section connect the energy on the disc with the logarithmic HLS inequality in the plane. They will give us the exact value of the boundary level. The third one is needed for the equilibria in Section~\ref{sec:formal} and Section~\ref{sec:dynamics}.
\newpar
In this section we extend densities by inversion to the whole plane and then use the map which squares the distance from the origin and doubles the angle. We extend a nonnegative density $f$ from $B$ to $\R^2$ by
\[
\hat f:=f\ \text{on }B,\qquad \hat f(x):=f(x^*)|x|^{-4}\quad(|x|>1).
\]
Here $x^*=x/|x|^2$ is again the inversion of $x$ in the unit circle (see Section~\ref{sec:green}). It maps the exterior of $\overline B$ onto $B\setminus\{0\}$ and leaves the points of the unit circle fixed. In polar coordinates it is given by $(r,\theta)\mapsto(1/r,\theta)$. For $y=x^*$ we therefore have $\dd y=|x|^{-4}\dd x$ and thus $\hat f(x)\dd x=f(y)\dd y$, i.e.
\begin{equation}\label{eq:invsub}
 \int_{\{|x|>1\}}\phi(x)\hat f(x)\dd x=\int_B\phi(y^*)f(y)\dd y
\end{equation}
for every function $\phi$ for which one of these integrals exists. For $\phi=1$ we see that $\hat f$ has the mass $2\int_B f$. For densities $g$ on $\R^2$ we set
\[
\Bc(g):=\int_{\R^2}g\log g+\frac1{4\pi}\iint_{\R^2\times\R^2}g(x)\log|x-y|\,g(y)\dd x\dd y .
\]
\newpar
The idea to treat the Neumann condition by an even reflection is of course not new. T.~Nagai \cite[proof of Theorem~3.2]{Na01} reflected the solution at a straight part of the boundary. For a smooth boundary Nagai, Senba and Suzuki \cite[Section~2]{NSS00} and Senba and Suzuki \cite[Section~3]{SS01a}, \cite[Section~3]{SS01b} first straighten the boundary near a given point with help of a conformal map. In these coordinates the Green function also contains the logarithm of the distance to the reflected point \cite[proof of Lemma~6]{SS01a}. Furthermore, T.~Suzuki \cite[pp.~16--17]{Suz09} extends the limit of the rescaled densities at a boundary blow-up point evenly, which doubles its mass, and identifies the plane together with the point at infinity with the sphere by the stereographic projection. For the hemisphere with a Neumann condition the reflection is mentioned by Chang and Yang \cite[p.~260]{CY88}. On the unit disc the inversion in the unit circle allows us to extend the whole density at once without a change of coordinates.
\newpar
Let us explain why this extension is useful. The logarithmic HLS inequality \eqref{eq:HLS} is an inequality in the whole plane, and its kernel is $\log|x-y|$. The Green function \eqref{eq:N} of the disc, however, contains a second logarithm, namely $\log q(x,y)$. By \eqref{eq:q} we have $q(x,y)=|y|^2|x-y^*|^2$. Thus this second logarithm describes the interaction between the point $x$ and the mirror image $y^*$ of $y$. Therefore we put the mirror image of the density $f$ outside of the disc. Then both logarithms occur in the interaction of $\hat f$ with itself, and we can express the energy on the disc by the functional $\Bc(\hat f)$ in the plane. The additional terms in the following lemma come from the fact that the inversion does not preserve distances. If $f$ has the mass $4\pi$, then $\hat f$ has the mass $8\pi$, and we can apply \eqref{eq:HLS} directly to $\Bc(\hat f)$. For even densities of mass $8\pi$ the extension has the mass $16\pi$. In this case we will first use the second map and Lemma~\ref{lem:square} to get a density of mass $8\pi$.

\begin{lemma}[Doubling identity]\label{lem:doubling}
Let $f\ge0$ on $B$ with mass $m$ and $f\log f\in L^1(B)$. Then all integrals below are finite and
\begin{align}
\int_{\R^2}\hat f\log\hat f&=2\int_B f\log f+4\int_B f(y)\log|y|\dd y,\label{eq:dbl1}\\
\iint_{\R^2\times\R^2}\hat f(x)\log\frac1{|x-y|}\hat f(y)\dd x\dd y&=2\iint_{B\times B}f(a)f(b)\Big[\log\frac1{|a-b|}+\log\frac1{|a-b^*|}\Big]\dd a\dd b\notag\\
&\quad+2m\int_B f(a)\log|a|\dd a .\label{eq:dbl2}
\end{align}
Therefore
\begin{equation}\label{eq:dblJ}
\int_B f\log f-\frac12\langle f,Nf\rangle=\frac12\Bc(\hat f)+\Big(\frac m{2\pi}-2\Big)\int_B f\log|a|-\frac m{4\pi}\int_B f|a|^2+\frac{3m^2}{16\pi},
\end{equation}
and for $m=8\pi$
\begin{equation}\label{eq:dblJ8}
J(f)=\frac12\Bc(\hat f)+2\int_B f(x)\big(\log|x|-|x|^2\big)\dd x+12\pi .
\end{equation}
\end{lemma}

\begin{proof}
To prove the lemma we have to express both parts of the energy, i.e. the entropy $\int_Bf\log f$ and the interaction $\langle f,Nf\rangle$, by the corresponding integrals of $\hat f$. This will be done in four steps. First we show that all integrals are finite, since we want to split them and rearrange their terms. After this we compute the entropy (Step~2) and the logarithmic interaction (Step~3) of $\hat f$, where we only need the substitution \eqref{eq:invsub}, which transforms every integral outside of $B$ into an integral over $B$. In the last step we compare the result with the formula \eqref{eq:N} for the Green function. Throughout the proof we use the abbreviations
\[
 \begin{aligned}
 L_{\mathrm{dir}}&=\iint_{B\times B}f(a)f(b)\log\frac1{|a-b|}\dd a\dd b,\\
 L_{\mathrm{mir}}&=\iint_{B\times B}f(a)f(b)\log\frac1{|a-b^*|}\dd a\dd b,\qquad
 L_{\mathrm{rad}}=\int_Bf(a)\log|a|\dd a ,
 \end{aligned}
\]
where the first integral is the direct interaction of the density with itself and the second one is its interaction with the mirror image.
\newpar
\emph{Step 1: all integrals are finite.} The logarithms in these integrals are not bounded, since $\log|a|$ has a singularity at the origin and $\log|a-b|$ has one for $a=b$. However, both singularities can be controlled by the finite entropy of $f$. To see this we use Young's inequality $\alpha\beta\le\alpha\log\alpha+e^{\beta-1}$ for $\alpha\ge0$ and $\beta\in\R$.
\begin{enumerate}[label=\textup{(\alph*)}]
\item \emph{The integral $L_{\mathrm{rad}}$.} Setting $\alpha=f(y)$ and $\beta=\log(1/|y|)$ we have
\[
 0\le f(y)\log\frac1{|y|}\le f(y)\log f(y)+\frac1{e|y|}\qquad(y\in B),
\]
where the right-hand side is integrable over $B$.
\item \emph{The integral $L_{\mathrm{dir}}$.} Setting $\beta=\log(1/|x-y|)$ we get in the same way
\begin{equation}\label{eq:young}
 \int_{B\cap B_1(x)}f(y)\log\frac1{|x-y|}\dd y\le\int_B|f\log f|+\frac1e\int_{B_1(x)}\frac{\dd y}{|x-y|}=\int_B|f\log f|+\frac{2\pi}e ,
\end{equation}
where the bound on the right-hand side does not depend on $x\in B$. Furthermore, we have $0\le\log|x-y|\le\log2$ for $x,y\in B$ with $|x-y|\ge1$. If we multiply by $f(x)$ and integrate over $x$, we therefore see that $L_{\mathrm{dir}}$ is finite.
\item \emph{The integral $L_{\mathrm{mir}}$.} By \eqref{eq:q} we have $q(a,b)=|b|^2|a-b^*|^2$, i.e.
\begin{equation}\label{eq:mixedlog}
 \log|a-b^*|=\tfrac12\log q(a,b)-\log|b| ,
\end{equation}
where the second term on the right-hand side has already been considered in (a). Because of $|a-b|^2\le q(a,b)\le5$ we have $|\tfrac12\log q(a,b)|\le|\log|a-b||+\log5$, so that the first term can be estimated as in (b).
\end{enumerate}
\newpar
\emph{Step 2: the entropy of $\hat f$.} The part of the entropy inside of $B$ is $\int_Bf\log f$. For the part outside of $B$ we write $x=y^*$ with $y\in B$, where $\hat f(x)=f(y)|x|^{-4}$ and $|x|=1/|y|$ holds. This gives us
\[
 \log\hat f(x)=\log f(y)-4\log|x|=\log f(y)+4\log|y| ,
\]
and by \eqref{eq:invsub} the outer part is equal to $\int_Bf(y)(\log f(y)+4\log|y|)\dd y=\int_Bf\log f+4L_{\mathrm{rad}}$. The sum of both parts is \eqref{eq:dbl1}.
\newpar
\emph{Step 3: the interaction of $\hat f$ with itself.} Since each of the two variables $x$ and $y$ can lie inside or outside of $B$, we split the integral over $\R^2\times\R^2$ into four parts. Whenever a variable lies outside of $B$, we replace it by the mirror image of a point in $B$ and use \eqref{eq:invsub}.
\begin{itemize}
\item \emph{Both variables lie inside of $B$.} With $x=a$ and $y=b$ we see that this part is equal to $L_{\mathrm{dir}}$.
\item \emph{One variable lies inside and the other one outside of $B$.} For $x=a$ and $y=b^*$ with $a,b\in B$ this part is equal to $L_{\mathrm{mir}}$. If $x$ lies outside and $y$ inside of $B$, we have the same value, since the integrand is symmetric in $x$ and $y$. Thus $L_{\mathrm{mir}}$ occurs twice.
\item \emph{Both variables lie outside of $B$.} With $x=a^*$ and $y=b^*$ we have
\[
 |a^*-b^*|^2=\frac1{|a|^2}-\frac{2a\cdot b}{|a|^2|b|^2}+\frac1{|b|^2}=\frac{|a-b|^2}{|a|^2|b|^2}
\]
and therefore
\[
 \log\frac1{|a^*-b^*|}=\log\frac1{|a-b|}+\log|a|+\log|b| .
\]
If we multiply this identity by $f(a)f(b)$ and integrate, then each of the last two terms contributes $mL_{\mathrm{rad}}$, since $f$ has the mass $m$. Therefore this part is equal to $L_{\mathrm{dir}}+2mL_{\mathrm{rad}}$.
\end{itemize}
Adding the four parts we see that
\begin{equation}\label{eq:foursum}
 \iint_{\R^2\times\R^2}\hat f(x)\log\frac1{|x-y|}\hat f(y)\dd x\dd y=2L_{\mathrm{dir}}+2L_{\mathrm{mir}}+2mL_{\mathrm{rad}}
\end{equation}
holds, which is exactly \eqref{eq:dbl2}.
\newpar
\emph{Step 4: the energy on the disc.} Now let us also write the Green function with the two logarithms from above. If we insert \eqref{eq:mixedlog} into \eqref{eq:N}, we have
\[
N(a,b)=\frac1{2\pi}\Big[\log\frac1{|a-b|}+\log\frac1{|a-b^*|}\Big]-\frac1{2\pi}\log|b|+\frac{|a|^2+|b|^2}{4\pi}-\frac3{8\pi}.
\]
Multiplying this by $\frac12f(a)f(b)$ and integrating over $B\times B$ leads to
\[
\frac12\langle f,Nf\rangle=\frac1{4\pi}\big(L_{\mathrm{dir}}+L_{\mathrm{mir}}\big)-\frac m{4\pi}L_{\mathrm{rad}}+\frac m{4\pi}\int_B f|a|^2-\frac{3m^2}{16\pi},
\]
where we have used once more that $f$ has the mass $m$. By \eqref{eq:foursum} we can replace $L_{\mathrm{dir}}+L_{\mathrm{mir}}$ by $\frac12\iint_{\R^2\times\R^2}\hat f(x)\log\frac1{|x-y|}\hat f(y)\dd x\dd y-mL_{\mathrm{rad}}$, which gives us
\[
\frac12\langle f,Nf\rangle=\frac1{8\pi}\iint_{\R^2\times\R^2}\hat f(x)\log\frac1{|x-y|}\hat f(y)\dd x\dd y-\frac m{2\pi}L_{\mathrm{rad}}+\frac m{4\pi}\int_B f|a|^2-\frac{3m^2}{16\pi}.
\]
On the other hand, by \eqref{eq:dbl1} we have $\int_Bf\log f=\frac12\int_{\R^2}\hat f\log\hat f-2L_{\mathrm{rad}}$. If we now subtract these two identities, then the integrals of $\hat f$ add up to
\[
 \frac12\int_{\R^2}\hat f\log\hat f+\frac1{8\pi}\iint_{\R^2\times\R^2}\hat f(x)\log|x-y|\,\hat f(y)\dd x\dd y=\frac12\Bc(\hat f),
\]
whereas the remaining terms are those in \eqref{eq:dblJ}. Finally, for $m=8\pi$ we have $\frac m{2\pi}-2=\frac m{4\pi}=2$ and $\frac{3m^2}{16\pi}=12\pi$, which proves \eqref{eq:dblJ8}.
\end{proof}

For $x=(x_1,x_2)\in\R^2$ let us now consider the map
\begin{equation}\label{eq:squaremap}
 \mathsf S(x)=(x_1^2-x_2^2,\,2x_1x_2).
\end{equation}
In polar coordinates it is given by $(r,\theta)\mapsto(r^2,2\theta)$ (see Figure~\ref{fig:squaremap}). Thus we have $|\mathsf S(x)|=|x|^2$, and every $\zeta\ne0$ has exactly two preimages, which are of the form $x$ and $-x$. As we have explained in Section~\ref{sec:outline}, two opposite boundary peaks become one single peak under this map. The following lemma shows how the energy changes in this step.

\begin{lemma}[Energy identity for the map $\mathsf S$]\label{lem:square}
Let $g\ge0$ be a density on $\R^2$ of mass $16\pi$ with $g(-x)=g(x)$, $g(x^*)|x|^{-4}=g(x)$, $g\log g\in L^1$ and finite logarithmic moment. For $\zeta=\mathsf S(x)\ne0$ put $\xi(\zeta):=g(x)/(4|x|^2)$. Since $g$ is even, this does not depend on the choice of the preimage $x$. Then $\xi$ has the mass $8\pi$, finite entropy and a finite logarithmic moment, it satisfies $\xi(\zeta^*)|\zeta|^{-4}=\xi(\zeta)$, and
\[
\Bc(g)=2\,\Bc(\xi)+32\pi\log2 .
\]
\end{lemma}

\begin{proof}
Before we start with the proof, let us first explain also the idea of this proof. Since $g$ is even, it has the same value at the points $x$ and $-x$, and the map $\mathsf S$ identifies these two points. In this way the mass $16\pi$ of $g$ is halved, and for the mass $8\pi$ the factor $1/(4\pi)$ in the definition of $\Bc$ is exactly the factor $2/m$ in the logarithmic HLS inequality \eqref{eq:HLS}. Therefore we have to find out how the mass, the symmetry under the inversion, the entropy and the interaction change under the map $\mathsf S$. For the first three of them we only need the substitution $\zeta=\mathsf S(x)$, whose Jacobian determinant is the factor $4|x|^2$ in the definition of $\xi$. For the interaction we use in addition that $|x-y|\,|x+y|=|\mathsf S(x)-\mathsf S(y)|$ holds. Thus the interactions of $x$ with the two points $y$ and $-y$ together give the interaction of $\mathsf S(x)$ with $\mathsf S(y)$.
\newpar
\emph{Step 1: substitution.} For the mass, the entropy and the interaction we have to transform integrals which contain $g$ and different functions of $\mathsf S(x)$. To do this only once, let $\phi$ be an arbitrary function on $\R^2$. In the following steps we will insert for $\phi$ the functions which we need there. The Jacobian determinant of $\mathsf S$ is given by
\[
 \det\begin{pmatrix}2x_1&-2x_2\\2x_2&2x_1\end{pmatrix}=4|x|^2 .
\]
Let us consider the right half-plane $\{x_1>0\}$. In polar coordinates it consists of the points with $r>0$ and $-\pi/2<\theta<\pi/2$, and $\mathsf S$ maps the point $(r,\theta)$ to the point $(r^2,2\theta)$, where $r^2$ takes each positive value and $2\theta$ each value in $(-\pi,\pi)$ exactly once. Thus $\mathsf S$ maps this half-plane one-to-one onto $\R^2$ without the half-line $\{\zeta_1\le0,\,\zeta_2=0\}$, which has the measure zero. By the definition of $\xi$ we have $g(x)=4|x|^2\xi(\mathsf S(x))$, and therefore the substitution $\zeta=\mathsf S(x)$ with $\dd \zeta=4|x|^2\dd x$ gives us
\[
 \int_{\{x_1>0\}}\phi(\mathsf S(x))\,g(x)\dd x=\int_{\{x_1>0\}}\phi(\mathsf S(x))\,\xi(\mathsf S(x))\,4|x|^2\dd x=\int_{\R^2}\phi(\zeta)\,\xi(\zeta)\dd \zeta .
\]
Because of $\mathsf S(-x)=\mathsf S(x)$ and $g(-x)=g(x)$ the left half-plane $\{x_1<0\}$ contributes the same integral. If we add both parts, we get
\begin{equation}\label{eq:squaresub}
 \int_{\R^2}\phi(\mathsf S(x))\,g(x)\dd x=2\int_{\R^2}\phi(\zeta)\,\xi(\zeta)\dd \zeta
\end{equation}
for every $\phi$ for which one of these two integrals exists. Setting $\phi=1$ we see that $\xi$ has the mass $8\pi$.
\newpar
\emph{Step 2: symmetry under the inversion.} The components of $\mathsf S$ are homogeneous polynomials of degree two, and thus $\mathsf S(x^*)=\mathsf S(x/|x|^2)=\mathsf S(x)/|x|^4$. On the other hand, we have $|\mathsf S(x)|=|x|^2$ and therefore $\mathsf S(x)^*=\mathsf S(x)/|\mathsf S(x)|^2=\mathsf S(x)/|x|^4$. This shows that $\mathsf S(x^*)=\mathsf S(x)^*$, i.e. it makes no difference whether we first apply the inversion or the map $\mathsf S$. For $\zeta=\mathsf S(x)$ the point $x^*$ is thus a preimage of $\zeta^*$, and this leads to
\[
 \xi(\zeta^*)|\zeta|^{-4}=\frac{g(x^*)}{4|x^*|^2}\,|x|^{-8}=\frac{|x|^4g(x)\,|x|^2}{4}\,|x|^{-8}=\frac{g(x)}{4|x|^2}=\xi(\zeta),
\]
where we have used the symmetry $g(x^*)=|x|^4g(x)$ and $|x^*|=1/|x|$.
\newpar
\emph{Step 3: the entropy.} The factor $4|x|^2$ in $g(x)=4|x|^2\xi(\mathsf S(x))$ leads to the additional term $\log4+2\log|x|$ in the logarithm of $g$. First we show that the part with $\log|x|$ does not contribute, i.e. that $g\log|x|$ is integrable and that its integral over $\R^2$ is equal to zero. The integral over $\{|x|>1\}$ is finite, since $g$ has a finite logarithmic moment. Furthermore, the symmetry of $g$ means that $g$ is the extension of its restriction to $B$ by inversion. Therefore \eqref{eq:invsub} with $\phi(x)=\log|x|$ gives us
\[
 \int_{\{|x|>1\}}g(x)\log|x|\dd x=\int_Bg(y)\log|y^*|\dd y=-\int_Bg(y)\log|y|\dd y .
\]
Since $\log|x|$ is positive outside and negative inside of $B$, this shows that the integral over $B$ is finite, too, and that the contributions of the two sides of the unit circle cancel.
\newpar
Now we see that $\xi$ has the asserted properties. Because of $2+|\mathsf S(x)|=2+|x|^2\le(2+|x|)^2$ the identity \eqref{eq:squaresub} with $\phi(\zeta)=\log(2+|\zeta|)$ gives
\[
 2\int_{\R^2}\xi(\zeta)\log(2+|\zeta|)\dd \zeta=\int_{\R^2}g(x)\log(2+|x|^2)\dd x\le2\int_{\R^2}g(x)\log(2+|x|)\dd x<\infty ,
\]
and thus the logarithmic moment of $\xi$ is finite. For the entropy we take the logarithm of $g(x)=4|x|^2\xi(\mathsf S(x))$ at all points with $g(x)>0$ and multiply it by $g(x)$, i.e.
\[
 g(x)\log g(x)=g(x)\log\xi(\mathsf S(x))+g(x)\log4+2g(x)\log|x| .
\]
The left-hand side and the last two terms on the right-hand side are integrable. Therefore the first term on the right-hand side is integrable, too, and by \eqref{eq:squaresub} with $\phi=|\log\xi|$ this means that $\xi$ has finite entropy. If we integrate this identity and use \eqref{eq:squaresub} with $\phi=\log\xi$, we get
\[
\int_{\R^2} g\log g=2\int_{\R^2}\xi\log\xi+16\pi\log4 ,
\]
since $g$ has the mass $16\pi$ and the term with $\log|x|$ does not contribute.
\newpar
\emph{Step 4: the interaction.} For all $x,y\in\R^2$ we have
\begin{equation}\label{eq:squaredist}
 |x-y|\,|x+y|=|\mathsf S(x)-\mathsf S(y)| .
\end{equation}
To see this we compute the squares of both sides. For the left-hand side we have
\[
 (|x|^2+|y|^2-2x\cdot y)(|x|^2+|y|^2+2x\cdot y)=(|x|^2+|y|^2)^2-4(x\cdot y)^2 .
\]
For $x=0$ or $y=0$ the identity is clear. Otherwise let $\theta$ denote the angle between $x$ and $y$. Since $\mathsf S$ doubles the angles, the angle between $\mathsf S(x)$ and $\mathsf S(y)$ is $2\theta$, and because of $\cos2\theta=2\cos^2\theta-1$ this gives us
\[
 \mathsf S(x)\cdot\mathsf S(y)=|x|^2|y|^2\cos2\theta=2(x\cdot y)^2-|x|^2|y|^2 .
\]
Therefore we have
\[
 |\mathsf S(x)-\mathsf S(y)|^2=|x|^4+|y|^4-2\,\mathsf S(x)\cdot\mathsf S(y)=|x|^4+|y|^4+2|x|^2|y|^2-4(x\cdot y)^2 ,
\]
which is the same expression.
\newpar
Now we use this identity for the interaction. In the proof of Lemma~\ref{lem:self}(i) we have seen that double integrals of this type converge absolutely if the density has finite entropy and a finite logarithmic moment. This holds for $g$ as well as for $\xi$, so that we can split the integrals and use Fubini's theorem. Since $g$ is even, the substitution $y\mapsto-y$ gives
\[
 \iint_{\R^2\times\R^2} g(x)\log|x-y|\,g(y)\dd x\dd y=\iint_{\R^2\times\R^2} g(x)\log|x+y|\,g(y)\dd x\dd y .
\]
Thus the interaction is equal to the mean value of both integrals, and with \eqref{eq:squaredist} we see that
\begin{align*}
 \iint_{\R^2\times\R^2} g(x)\log|x-y|\,g(y)\dd x\dd y
 &=\frac12\iint_{\R^2\times\R^2} g(x)\big(\log|x-y|+\log|x+y|\big)g(y)\dd x\dd y\\
 &=\frac12\iint_{\R^2\times\R^2} g(x)\log|\mathsf S(x)-\mathsf S(y)|\,g(y)\dd x\dd y\\
 &=2\iint_{\R^2\times\R^2}\xi(\zeta)\log|\zeta-\zeta'|\,\xi(\zeta')\dd \zeta\dd \zeta' .
\end{align*}
In the last step we have used \eqref{eq:squaresub} twice, first for the variable $y$ with $\phi(\zeta')=\log|\mathsf S(x)-\zeta'|$ for fixed $x$ and after this for the variable $x$. Each time we get a factor $2$, and together with the factor $\frac12$ this gives the factor $2$ in the last line.
\newpar
\emph{Conclusion.} If we multiply the last identity by $1/(4\pi)$ and add the identity for the entropy from Step~3, we see that $\Bc(g)=2\Bc(\xi)+16\pi\log4$ holds, which proves the lemma because of $16\pi\log4=32\pi\log2$. Let us point out that the additional constant only comes from the factor $4$ in the Jacobian determinant. The factor $|x|^2$ does not contribute because of the symmetry of $g$ under the inversion.
\end{proof}

Let us combine both lemmas for an even density $f$ of mass $8\pi$ with finite entropy. We put
\[
 \omega(x)=\log|x|-|x|^2+1\qquad(0<|x|\le1)
\]
and define $\xi(\mathsf S(x))=\hat f(x)/(4|x|^2)$ for $x\ne0$. The extension $\hat f$ satisfies the assumptions of Lemma~\ref{lem:square}: It is even and invariant under the inversion by its definition, and it has the mass $16\pi$. By Lemma~\ref{lem:doubling} its entropy is finite. For the logarithmic moment we use \eqref{eq:invsub} and $\log(2+1/|y|)\le\log3+\log(1/|y|)$ for $y\in B$, where $\int_Bf\log(1/|y|)$ is finite by the proof of Lemma~\ref{lem:doubling}. Because of $\int_Bf(\log|x|-|x|^2)=\int_Bf\omega-8\pi$ the identity \eqref{eq:dblJ8} and Lemma~\ref{lem:square} give
\[
 J(f)=\tfrac12\Bc(\hat f)+2\int_Bf\omega\dd x-4\pi=\Bc(\xi)+16\pi\log2-4\pi+2\int_Bf\omega\dd x .
\]
Since $\Ebd=8\pi(\log8-1)+16\pi\log2-4\pi$, this can be written as
\begin{equation}\label{eq:Ddecomp}
J(f)-\Ebd=D(f)+2\int_B f\omega\dd x,\qquad D(f):=\Bc(\xi)-8\pi(\log8-1)\ \ge\ 0 ,
\end{equation}
where $D(f)\ge0$ is the logarithmic HLS inequality \eqref{eq:HLS} for $\xi$ and $m=8\pi$.
\newpar
At the end of this section let us consider a vector field which we will use in the proofs of Theorem~\ref{thm:bubble} and Theorem~\ref{thm:single}. There we have to compute integrals of the form $\int_BfY\cdot\nabla Nf$ for stationary densities $f$. For the following field $Y=Y_p$, whose flow consists of conformal maps of the disc onto itself, this can be done explicitly.

\begin{lemma}[A conformal vector field]\label{lem:field}
For $p\in\partial B$ let $Y_p(x)=(1+|x|^2)p-2(p\cdot x)x$ for $x\in\R^2$. Furthermore, let $\mathcal L_p=Y_p(x)\cdot\nabla_x+Y_p(y)\cdot\nabla_y$ for functions of $x$ and $y$.
\begin{enumerate}[label=\textup{(\roman*)}]
\item We have $Y_p(x)\cdot x=(1-|x|^2)(p\cdot x)$ and $\Div Y_p(x)=-4p\cdot x$. In particular, $Y_p$ is tangential to the unit circle.
\item For $x\ne y$ we have $\mathcal L_p\log|x-y|=-p\cdot(x+y)$, and for $q(x,y)\ne0$ we have $\mathcal L_p\log q(x,y)=-2p\cdot(x+y)$.
\item For $x,y\in B$ with $x\ne y$ the Green function satisfies
\begin{equation}\label{eq:fieldN}
 \mathcal L_pN(x,y)=\frac1\pi\,p\cdot(x+y)+\frac1{2\pi}\Big[(1-|x|^2)(p\cdot x)+(1-|y|^2)(p\cdot y)\Big].
\end{equation}
\end{enumerate}
\end{lemma}

\begin{proof}
Let us first explain the idea of the proof. The Green function \eqref{eq:N} consists of the two logarithms $\log|x-y|$ and $\log q(x,y)$ and of the two squares $|x|^2$ and $|y|^2$. Therefore we compute the derivative $\mathcal L_p$ of each of these terms and add the results at the end. For the squares we only need the product $Y_p(x)\cdot x$ from (i). The logarithms couple the variables $x$ and $y$, but we will see that in both cases the derivative is the sum of a function of $x$ and a function of $y$. This is the reason why we have chosen the field $Y_p$.
\newpar
\emph{Part} (i). By the definition of $Y_p$ we have
\[
 Y_p(x)\cdot x=(1+|x|^2)(p\cdot x)-2(p\cdot x)|x|^2=(1-|x|^2)(p\cdot x) .
\]
On the unit circle this product is equal to zero. Since $x$ is the normal vector at the point $x\in\partial B$, the field $Y_p$ is tangential to the unit circle. For the divergence we compute the partial derivatives of the components of $Y_p=(Y_1,Y_2)$. With $x=(x_1,x_2)$ and $p=(p_1,p_2)$ we get
\[
 \frac{\partial Y_i}{\partial x_j}=2\,(p_ix_j-x_ip_j)-2(p\cdot x)\,\delta_{ij}\qquad(i,j=1,2),
\]
where $\delta_{ij}=1$ for $i=j$ and $\delta_{ij}=0$ for $i\ne j$. For $i=j$ the first term is equal to zero, and the sum over $i=j=1,2$ gives $\Div Y_p(x)=-4p\cdot x$. (The formula also shows that the Jacobian matrix of $Y_p$ is the sum of a skew-symmetric matrix and a multiple of the identity matrix. This means that the flow of $Y_p$ consists of conformal maps.)
\newpar
\emph{Part} (ii)\emph{, the first logarithm.} The gradients of $\log|x-y|$ with respect to $x$ and $y$ are given by $(x-y)/|x-y|^2$ and $-(x-y)/|x-y|^2$. Thus we have
\begin{equation}\label{eq:fieldlog}
 \mathcal L_p\log|x-y|=\frac{\big(Y_p(x)-Y_p(y)\big)\cdot(x-y)}{|x-y|^2} .
\end{equation}
To compute the numerator we expand it into the four products $Y_p(x)\cdot x$, $Y_p(y)\cdot y$, $-Y_p(x)\cdot y$ and $-Y_p(y)\cdot x$. The first two are known from (i), and for the other two we use
\[
 Y_p(x)\cdot y=(1+|x|^2)(p\cdot y)-2(p\cdot x)(x\cdot y),\qquad
 Y_p(y)\cdot x=(1+|y|^2)(p\cdot x)-2(p\cdot y)(x\cdot y) .
\]
Now we collect all terms with the factor $p\cdot x$ and all terms with the factor $p\cdot y$. This leads to
\begin{align*}
 \big(Y_p(x)-Y_p(y)\big)\cdot(x-y)
 &=(p\cdot x)\big[(1-|x|^2)-(1+|y|^2)+2x\cdot y\big]\\
 &\qquad+(p\cdot y)\big[(1-|y|^2)-(1+|x|^2)+2x\cdot y\big]\\
 &=-p\cdot(x+y)\,|x-y|^2 ,
\end{align*}
since both brackets are equal to $-|x|^2-|y|^2+2x\cdot y=-|x-y|^2$. If we insert this into \eqref{eq:fieldlog}, we get the first identity in (ii).
\newpar
\emph{Part} (ii)\emph{, the second logarithm.} For $q(x,y)=1+|x|^2|y|^2-2x\cdot y$ we have $\nabla_xq=2|y|^2x-2y$ and $\nabla_yq=2|x|^2y-2x$. With the products from above this gives us
\begin{align*}
 Y_p(x)\cdot\nabla_xq&=2|y|^2(1-|x|^2)(p\cdot x)-2(1+|x|^2)(p\cdot y)+4(p\cdot x)(x\cdot y),\\
 Y_p(y)\cdot\nabla_yq&=2|x|^2(1-|y|^2)(p\cdot y)-2(1+|y|^2)(p\cdot x)+4(p\cdot y)(x\cdot y).
\end{align*}
We add both lines and collect the terms with the factor $p\cdot x$ again. Their sum is
\[
 (p\cdot x)\big[2|y|^2-2|x|^2|y|^2-2-2|y|^2+4x\cdot y\big]=-2(p\cdot x)\,q(x,y),
\]
where the two terms with $2|y|^2$ cancel. Since the sum of both lines is symmetric in $x$ and $y$, the terms with the factor $p\cdot y$ add up to $-2(p\cdot y)\,q(x,y)$. Therefore we have $\mathcal L_pq=-2p\cdot(x+y)\,q$, and because of $\mathcal L_p\log q=(\mathcal L_pq)/q$ this is the second identity in (ii).
\newpar
\emph{Part} (iii). For $x,y\in B$ with $x\ne y$ we have $q(x,y)\ge|x-y|^2>0$ by \eqref{eq:q}, so that we can use both identities from (ii). Furthermore, (i) gives us
\[
 \mathcal L_p|x|^2=2Y_p(x)\cdot x=2(1-|x|^2)(p\cdot x),\qquad
 \mathcal L_p|y|^2=2(1-|y|^2)(p\cdot y).
\]
If we apply $\mathcal L_p$ to \eqref{eq:N}, then the constant does not contribute, and we get
\[
 \mathcal L_pN(x,y)=\frac1{2\pi}\,p\cdot(x+y)+\frac1{4\pi}\,2p\cdot(x+y)
 +\frac{2(1-|x|^2)(p\cdot x)+2(1-|y|^2)(p\cdot y)}{4\pi} .
\]
The first two terms come from the two logarithms. They are equal and add up to $\frac1\pi\,p\cdot(x+y)$, which proves \eqref{eq:fieldN}.
\end{proof}

Let us also explain how we will use this lemma. Let $f$ be a density of mass $\lambda$ for which all integrals exist. Since the Green function is symmetric, we can interchange the names of the variables $x$ and $y$ and take the mean value, which leads to
\begin{align*}
 \int_BfY_p\cdot\nabla Nf&=\frac12\iint_{B\times B}f(x)f(y)\,\mathcal L_pN(x,y)\dd x\dd y\\
 &=\frac\lambda\pi\int_B(p\cdot x)f(x)\dd x+\frac\lambda{2\pi}\int_B(1-|x|^2)(p\cdot x)f(x)\dd x .
\end{align*}
Thus the double integral with the singular kernel is reduced to two simple integrals of $f$. The weight in the second one vanishes on the unit circle, and therefore for a peak near the point $p$ this integral measures how far its mass is away from the boundary.

\section{Energy bounds for concentrating sequences}\label{sec:lower}

In this section we show how much energy is needed at least for a concentration. The first lemma concerns one peak in the interior and leads to the level $\Eint$, and the second one concerns two opposite boundary peaks and leads to the level $\Ebd$. We do not assume that the peaks have a special profile. Both proofs have the same structure: We cut out the peaks with help of Lemma~\ref{lem:cut}, estimate the energy of each peak by Lemma~\ref{lem:self} (at the boundary we apply Lemma~\ref{lem:doubling} before) and compute the remaining interactions.
\begin{lemma}[Interior concentration]\label{lem:int}
Let $f_k\ge0$ on $B$ with $\int_B f_k=8\pi$, $f_k\log f_k\in L^1$ and $f_k\rightharpoonup8\pi\delta_{x_0}$ in $\mathcal M(\overline B)$, $x_0\in B$. Then
\[
\liminf_{k\to\infty}J(f_k)\ \ge\ 8\pi(\log8-1)-32\pi^2R(x_0).
\]
The bound is sharp.
\end{lemma}

\begin{proof}
\emph{Step 1: cutting the densities.} We choose $r<\min\{(1-|x_0|)/4,1/4\}$ and $\delta<r/4$ and apply Lemma~\ref{lem:cut} to $f_k$. Let $s_k\in[r/2,r]$ be the radius given by this lemma and $\eta_k$ the mass of $f_k$ in the annulus. For each $k$ we put $f_1=f_k\mathbf 1_{B_{s_k}(x_0)}$, $f_2=f_k-f_1$ and $m_i=\int_B f_i$ (here we omit the index $k$). The closed annulus and the set $\overline B\setminus B_{r/2}(x_0)$ are compact and do not contain the point $x_0$. Since $f_k\rightharpoonup8\pi\delta_{x_0}$, the masses of $f_k$ in both sets tend to zero. Therefore we have $\eta_k\to0$, $m_2\to0$ and $m_1=8\pi-m_2\to8\pi$, where $m_1\le8\pi$. Because of the symmetry of $N$ the two mixed terms in $\langle f_k,Nf_k\rangle$ are equal, and thus
\[
J(f_k)=\Big[\int_B f_1\log f_1-\tfrac12\langle f_1,Nf_1\rangle\Big]+\Big[\int_B f_2\log f_2-\tfrac12\langle f_2,Nf_2\rangle\Big]-\langle f_1,Nf_2\rangle .
\]
We consider the three parts separately.
\newpar
\emph{Step 2: the self-energy of the peak.} On $B_{s_k}(x_0)^2$ we split $N$ into its logarithmic part and its regular part $H$, i.e. we write
\[
 \begin{aligned}
 \int_B f_1\log f_1-\tfrac12\langle f_1,Nf_1\rangle&=\Big[\int_B f_1\log f_1+\frac1{4\pi}\iint_{B\times B} f_1(x)\log|x-y|\,f_1(y)\dd x\dd y\Big]\\
 &\quad-\frac12\iint_{B\times B} f_1(x)H(x,y)f_1(y)\dd x\dd y .
 \end{aligned}
\]
The support of $f_1$ has a diameter of at most $2r<1$, and $m_1\le8\pi$. Thus by the last assertion in Lemma~\ref{lem:self}(i) the expression in brackets is at least $-\CHLS(m_1)$, and this tends to $-\CHLS(8\pi)=8\pi(\log8-1)$. For the last term we use that $H$ is uniformly continuous on the compact set $\overline{B_r(x_0)}^{\,2}\subset B\times B$. Let $\tau>0$, and let $h<r/2$ be so small that $|H(x,y)-H(x_0,x_0)|\le\tau$ for all $x,y\in B_h(x_0)$. The mass of $f_1$ in $B_h(x_0)$ tends to $8\pi$ and the remaining mass tends to zero. Since $H$ is bounded on $\overline{B_r(x_0)}^{\,2}$, we see that the limit superior of the difference between $\iint_{B\times B} f_1Hf_1$ and $(8\pi)^2H(x_0,x_0)$ is at most $(8\pi)^2\tau$ in absolute value. Letting $\tau\downarrow0$ we get
\[
 -\frac12\iint_{B\times B} f_1(x)H(x,y)f_1(y)\dd x\dd y\longrightarrow-32\pi^2H(x_0,x_0)=-32\pi^2R(x_0) .
\]
\newpar
\emph{Step 3: the remaining terms.} Since $m_2\to0$, the limit inferior of the second bracket in the formula for $J(f_k)$ is nonnegative by Lemma~\ref{lem:self}(iii). Because of $f_2=f_k-f_1$ we can use \eqref{eq:cut} for the interaction of both parts, and since $r$ and $\delta$ are fixed we get
\[
 \langle f_1,Nf_2\rangle\le C(m_1m_2+\eta_k^2)\longrightarrow0
\]
with a constant $C$ which only depends on $r$ and $\delta$. If we add the results of both steps, we get the lower bound.
\newpar
\emph{Step 4: the bound is sharp.} Let $Q(z)=8/(1+|z|^2)^2$ be the profile from Section~\ref{sec:outline}. This density gives equality in \eqref{eq:HLS} for the mass $8\pi$. We choose a smooth cutoff function $0\le\psi\le1$ which has its support in a fixed disc around $x_0$ in the interior and is equal to one near $x_0$. For small $\ell>0$ we use
\[
 f_\ell(x)=c_\ell\,\psi(x)\,\ell^{-2}Q\Big(\frac{x-x_0}\ell\Big),
\]
where $c_\ell$ is chosen such that the mass is equal to $8\pi$. The mass of $\ell^{-2}Q((\cdot-x_0)/\ell)$ outside of every neighbourhood of $x_0$ tends to zero as $\ell\to0$. Therefore we have $c_\ell\to1$ and $f_\ell\rightharpoonup8\pi\delta_{x_0}$. As in Step~2 the regular part $H$ contributes $-32\pi^2R(x_0)$ in the limit, so that we only have to consider the entropy and the logarithmic interaction, i.e. the functional $\Bc(f_\ell)$ from Section~\ref{sec:doubling}. If a density $g$ of mass $8\pi$ is replaced by $\ell^{-2}g(\cdot/\ell)$, then the entropy changes by $16\pi\log(1/\ell)$ and the double integral by $(8\pi)^2\log\ell$. Because of $\frac{(8\pi)^2}{4\pi}=16\pi$ the sum $\Bc(g)$ does not change. Thus we have $\Bc(f_\ell)=\Bc(g_\ell)$ with the rescaled densities $g_\ell(z)=c_\ell\psi(x_0+\ell z)Q(z)$, which converge pointwise to $Q$ and satisfy $g_\ell\le2Q$ for small $\ell$. For the entropy we use $|s\log s|\le C(s^{3/4}+s^{5/4})$ for $s\ge0$. The functions $Q^{3/4}$ and $Q^{5/4}$ are integrable, since $Q^{3/4}$ decays like $|z|^{-3}$. For the interaction the function $4Q(z)|\log|z-z'||Q(z')$ is integrable by the proof of Lemma~\ref{lem:self}(i). Therefore we can use dominated convergence for both terms, and we see that $\Bc(g_\ell)\to\Bc(Q)=-\CHLS(8\pi)=8\pi(\log8-1)$. Altogether $J(f_\ell)$ tends to the lower bound.
\end{proof}

For $x_0=0$ this bound is the level $\Eint$, and for even densities the center is the only possible interior point. Let us now turn to the second configuration.

\begin{lemma}[Antipodal boundary concentration]\label{lem:bd}
Let $f_k\ge0$ on $B$ with $\int_B f_k=8\pi$, $f_k\log f_k\in L^1$ and $f_k\rightharpoonup4\pi(\delta_p+\delta_{-p})$ with $p\in\partial B$. Furthermore, let us assume that for some $r_0>0$ and all $s\le r_0$ the masses of $f_k$ in $B\cap B_s(p)$ and in $B\cap B_s(-p)$ are at most $4\pi$. Then
\[
\liminf_{k\to\infty}J(f_k)\ \ge\ \Ebd=40\pi\log2-12\pi .
\]
If the $f_k$ are even, then this mass condition is always satisfied.
\end{lemma}

\begin{proof}
\emph{Step 1: cutting the densities.} We choose $r<\min\{r_0,1/4\}$ and $\delta<r/4$ and take the common radius $s_k\in[r/2,r]$ from Lemma~\ref{lem:cut} for the two points $p$ and $-p$. We write $f_k=f_1+f_2+f_3$ with $f_1=f_k\mathbf 1_{B_{s_k}(p)}$ and $f_2=f_k\mathbf 1_{B_{s_k}(-p)}$, and let $m_i=\int_B f_i$. By assumption we have $m_1,m_2\le4\pi$. The annuli around $p$ and $-p$ and the set $\overline B\setminus(B_{r/2}(p)\cup B_{r/2}(-p))$ are compact and do not contain $\pm p$. Therefore the masses in these sets tend to zero, i.e. $m_3$ and the masses of the annuli tend to zero, whereas $m_1$ and $m_2$ tend to $4\pi$. Furthermore, we have $f_1\rightharpoonup4\pi\delta_p$ and $f_2\rightharpoonup4\pi\delta_{-p}$. Since $N$ is symmetric, the energy is equal to
\begin{equation}\label{eq:threeparts}
 J(f_k)=\sum_{i=1}^3\Big[\int_B f_i\log f_i-\tfrac12\langle f_i,Nf_i\rangle\Big]-\langle f_1,Nf_2\rangle-\langle f_1,Nf_3\rangle-\langle f_2,Nf_3\rangle .
\end{equation}
\newpar
\emph{Step 2: the self-energy of $f_1$ and $f_2$.} We apply \eqref{eq:dblJ} to $f_1$, extended by zero on the rest of $B$:
\[
\int_B f_1\log f_1-\tfrac12\langle f_1,Nf_1\rangle=\tfrac12\Bc(\hat f_1)+\Big(\frac{m_1}{2\pi}-2\Big)\int_B f_1\log|a|-\frac{m_1}{4\pi}\int_B f_1|a|^2+\frac{3m_1^2}{16\pi}.
\]
To use the logarithmic HLS inequality with the factor $1/(4\pi)$ we have to estimate the diameter of the support of $\hat f_1$. Let $a\in B\cap B_s(p)$ with $s=s_k$. Because of $|p|=1$ we have
\[
 |a^*-p|^2=\frac1{|a|^2}-\frac{2a\cdot p}{|a|^2}+1=\frac{|a-p|^2}{|a|^2},
\]
and $|a|\ge1-s$. Thus the inverted point $a^*$ lies in $B_{s/(1-s)}(p)$, and of course the point $a$ lies in this disc, too. Therefore the support of $\hat f_1$ has a diameter of at most $2s/(1-s)$, which is smaller than one because of $s<1/4$. Since the mass of $\hat f_1$ is $2m_1\le8\pi$, Lemma~\ref{lem:self}(i) gives $\Bc(\hat f_1)\ge-\CHLS(2m_1)$, and the right-hand side tends to $-\CHLS(8\pi)$. The functions $\log|a|$ and $|a|^2$ are continuous near $p$ and have the values $0$ and $1$ at this point. Thus $f_1\rightharpoonup4\pi\delta_p$ gives $\int_B f_1\log|a|\to0$ and $\int_B f_1|a|^2\to4\pi$. If we insert this together with $m_1\to4\pi$, we get
\[
 \liminf_{k\to\infty}\Big[\int_B f_1\log f_1-\tfrac12\langle f_1,Nf_1\rangle\Big]
 \ge -\tfrac12 \CHLS(8\pi)-4\pi+3\pi
 =4\pi(\log8-1)-\pi ,
\]
and the same estimate holds for $f_2$, since we can rotate the disc.
\newpar
\emph{Step 3: the remaining terms.} At the point $(p,-p)$ we have $|p-(-p)|=2$ and $q(p,-p)=4$. Therefore the kernel $N$ is continuous in a neighbourhood of this point in $\overline B\times\overline B$. Since $f_1$ and $f_2$ concentrate at $p$ and $-p$ with the masses $4\pi$, we see that
\[
 -\langle f_1,Nf_2\rangle\longrightarrow-16\pi^2N(p,-p)=-16\pi^2\Big(\frac1{8\pi}-\frac1\pi\log2\Big)=-2\pi+16\pi\log2 .
\]
(For the part of the masses which is not close to $\pm p$ we use that $N$ is bounded on $B_r(p)\times B_r(-p)$.) By Lemma~\ref{lem:self}(iii) the limit inferior of the self-energy of $f_3$ is nonnegative. Because of $0\le f_3\le f_k-f_1$ and $0\le f_3\le f_k-f_2$ we can apply \eqref{eq:cut} to the last two terms in \eqref{eq:threeparts}. This shows that the limit superior of $\langle f_1,Nf_3\rangle$ and of $\langle f_2,Nf_3\rangle$ is at most zero, since $m_3$ and the masses of the annuli tend to zero.
\newpar
\emph{Conclusion.} If we add these estimates, we get
\[
 \liminf_{k\to\infty}J(f_k)\ge2\big(4\pi(\log8-1)-\pi\big)-2\pi+16\pi\log2=40\pi\log2-12\pi .
\]
For even $f_k$ and $s\le r_0<1$ the sets $B\cap B_s(p)$ and $B\cap B_s(-p)$ are disjoint, and $f_k$ has the same mass in both of them. Since the total mass is $8\pi$, each of these masses is at most $4\pi$.
\end{proof}

\begin{remark}[The mass condition]\label{rem:mass}
The hypothesis on the local masses cannot be dropped. Since both logarithms in \eqref{eq:N} contribute near the boundary, a peak of mass $m$ and width $\mu$ next to a boundary point has the energy $(2m-\frac{m^2}{2\pi})\log\frac1\mu+O(1)$, uniformly for $m$ near $4\pi$ (compare the computation in Section~\ref{sec:outline}). For $\eta_k\downarrow0$ we put the mass $4\pi+\eta_k$ at $p$ with the width $e^{-1/\eta_k^2}$ and the mass $4\pi-\eta_k$ at $-p$ with the width $e^{-1/\sqrt{\eta_k}}$. Since $2m-\frac{m^2}{2\pi}=\mp2\eta_k-\frac{\eta_k^2}{2\pi}$ for $m=4\pi\pm\eta_k$, the energy of the first peak is $-2/\eta_k+O(1)$, whereas the energy of the second one stays bounded. The interaction of the two peaks is bounded, too, since $N$ is continuous near $(p,-p)$. Thus the total energy tends to $-\infty$.
\end{remark}

\begin{remark}[The role of symmetry]\label{rem:degenerate}
If $x_0$ approaches the boundary, then $R(x_0)\to+\infty$, and thus the sharp lower bound $8\pi(\log8-1)-32\pi^2R(x_0)$ tends to $-\infty$. For even densities, however, the whole mass can concentrate at a single interior point only if this point is the center. If the whole mass concentrates at two boundary points with equal masses, then these points have to be antipodal. These two configurations lead to the two different levels in \eqref{eq:thresholds}.
\end{remark}

\section{An explicit Liouville family}\label{sec:liouville}

\begin{figure}[!t]
\centering
\includegraphics[width=\textwidth]{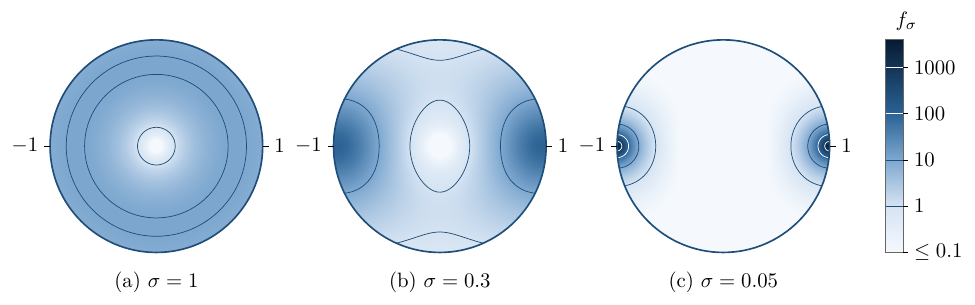}
\caption{The Liouville densities $f_\sigma$ from \eqref{eq:rho} on a logarithmic scale. The curves are the level lines for the values $1$, $10$, $100$ and $1000$. Each of these densities has the mass $8\pi$. (a) For $\sigma=1$ the density is radially symmetric, namely $f_1(x)=32|x|^2/(1+|x|^4)^2$. (b), (c) For decreasing $\sigma$ the mass concentrates at the two boundary points $\pm e_1$, where $f_\sigma(\pm e_1)=8/\sigma^2$. A numerical evaluation of Lemma~\ref{lem:liouville}(iii) gives the energies $J(f_\sigma)\approx53.6$, $53.8$ and $51.2$ for (a), (b) and (c), whereas $\Econst\approx52.3$ and $\Ebd\approx49.4$.}
\label{fig:liouville}
\end{figure}

In this section we construct an explicit family of densities which approaches the boundary level. The idea is to go through the two steps of Section~\ref{sec:doubling} in the opposite direction. We start with densities $\xi$ for which equality holds in the logarithmic HLS inequality, since for them the deficit $D(f)$ in \eqref{eq:Ddecomp} is equal to zero. After this we use the map $\mathsf S$ to get densities on the disc. For $b\in\R^2$ and $s>0$ let
\begin{equation}\label{eq:xibs}
 \xi_{b,s}(\zeta):=\frac{8s^2}{\big(s^2+|\zeta-b|^2\big)^2}\qquad(\zeta\in\R^2).
\end{equation}
By Lemma~\ref{lem:self}(i) these are exactly the densities of mass $8\pi$ for which we have equality in \eqref{eq:HLS}. Now let $e_1=(1,0)$, and for $\sigma>0$ let $a=(1-\sigma^2)/(1+\sigma^2)$ and $s=2\sigma/(1+\sigma^2)$. Then we have $a^2+s^2=1$, and as we will see below this condition is responsible for the invariance under the inversion. We define
\begin{equation}\label{eq:rho-square}
 \xi_\sigma(x):=4|x|^2\,\xi_{ae_1,s}(\mathsf S(x))\quad(x\in\R^2),\qquad f_\sigma:=\xi_\sigma|_B .
\end{equation}
On $\partial B$ we define $f_\sigma$ by its continuous boundary values. Since $|\mathsf S(x)|=|x|^2$ and since the first component of $\mathsf S(x)$ is $x_1^2-x_2^2$, we have $s^2+|\mathsf S(x)-ae_1|^2=1+|x|^4-2a(x_1^2-x_2^2)$. This gives us the two explicit formulas
\begin{equation}\label{eq:rho}
\xi_\sigma(x)=\frac{32\,s^2|x|^2}{\big(1+|x|^4-2a(x_1^2-x_2^2)\big)^2}=\frac{128\,\sigma^2|x|^2}{\big(\sigma^2|\mathsf S(x)+e_1|^2+|\mathsf S(x)-e_1|^2\big)^2} ,
\end{equation}
where for the second one we have used that
\begin{equation}\label{eq:asigma}
 (1+\sigma^2)\big(s^2+|\zeta-ae_1|^2\big)=\sigma^2|\zeta+e_1|^2+|\zeta-e_1|^2\qquad(\zeta\in\R^2).
\end{equation}
Let us remark that $V_\sigma=\log(\xi_\sigma/|x|^2)$ is a solution of the singular Liouville equation $-\Delta V=|x|^2e^V$ in $\R^2$. To see this one only has to use that $U=\log\xi_{ae_1,s}$ satisfies $-\Delta U=e^U$ and that $\Delta(U\circ\mathsf S)=4|x|^2(\Delta U)\circ\mathsf S$ holds. All solutions of this equation with finite mass have been classified by Prajapat and Tarantello \cite{PT01}. In the present paper we use the special solutions $V_\sigma$, which are adapted to the inversion in the unit circle, to construct trial densities on the disc. Figure~\ref{fig:liouville} shows three densities of this family.

The following lemma shows that these densities have all the properties which we need. They are even, they have the mass $8\pi$, and their energies tend to $\Ebd$. Thus the lower bound in Lemma~\ref{lem:bd} cannot be improved. Let us recall that $\omega(x)=\log|x|-|x|^2+1$ is the function from \eqref{eq:Ddecomp}.

\begin{lemma}\label{lem:liouville}
\begin{enumerate}[label=\textup{(\roman*)}]
\item $\xi_\sigma$ is smooth and nonnegative on $\R^2$, vanishes only at $0$, and $\int_{\R^2}\xi_\sigma=16\pi$.
\item $\xi_\sigma$ is invariant under the reflections across the two coordinate axes, and thus it is even. Furthermore, we have $\xi_\sigma(x^*)|x|^{-4}=\xi_\sigma(x)$. This gives $\hat f_\sigma=\xi_\sigma$ and $\int_B f_\sigma=8\pi$.
\item $D(f_\sigma)=0$, and thus $J(f_\sigma)=\Ebd+2\int_Bf_\sigma\omega\dd x$.
\item As $\sigma\to0$, $f_\sigma\rightharpoonup4\pi(\delta_{e_1}+\delta_{-e_1})$ and $J(f_\sigma)\to\Ebd$.
\end{enumerate}
\end{lemma}

\begin{proof}
\emph{Part} (i). Because of $-1<a<1$ and $|x_1^2-x_2^2|\le|x|^2$ we have
\[
 1+|x|^4-2a(x_1^2-x_2^2)\ \ge\ 1+|x|^4-2|a||x|^2=(1-|x|^2)^2+2(1-|a|)|x|^2 .
\]
The right-hand side is positive for all $x\in\R^2$, since the first square only vanishes for $|x|=1$, where the second term is positive. Thus the denominators in \eqref{eq:rho} are positive, and $\xi_\sigma$ is smooth and nonnegative and vanishes only at the origin. As in Step~1 of the proof of Lemma~\ref{lem:square} the map $\mathsf S$ covers the plane twice, and its Jacobian determinant is $4|x|^2$. Therefore \eqref{eq:rho-square} gives
\[
 \int_{\R^2}\xi_\sigma=\int_{\R^2}4|x|^2\,\xi_{ae_1,s}(\mathsf S(x))\dd x=2\int_{\R^2}\xi_{ae_1,s}=16\pi .
\]
\newpar
\emph{Part} (ii). The first formula in \eqref{eq:rho} only contains $|x|^2$, $x_1^2$ and $x_2^2$. Thus $\xi_\sigma$ is invariant under both reflections. Now we replace $x$ by $x^*=x/|x|^2$ in this formula. Because of $|x^*|=1/|x|$ and $(x_1^*)^2-(x_2^*)^2=(x_1^2-x_2^2)/|x|^4$ the expression in brackets in the denominator becomes
\[
 1+\frac1{|x|^4}-2a\,\frac{x_1^2-x_2^2}{|x|^4}=\frac{1+|x|^4-2a(x_1^2-x_2^2)}{|x|^4} ,
\]
and $|x|^2$ in the numerator is replaced by $|x|^{-2}$. Since the bracket is squared, we get $\xi_\sigma(x^*)=|x|^{-4}|x|^8\,\xi_\sigma(x)=|x|^4\xi_\sigma(x)$, which is the inversion identity in (ii). (Here we have used that the term $1$ and the term $|x|^4$ have the same coefficient, and this is exactly the condition $a^2+s^2=1$.) Therefore $\xi_\sigma$ is the extension of its restriction $f_\sigma$ by inversion, i.e. $\hat f_\sigma=\xi_\sigma$. By \eqref{eq:invsub} with $\phi=1$ the masses inside and outside of $B$ are equal, and thus $\int_Bf_\sigma=8\pi$.
\newpar
\emph{Part} (iii). The density $f_\sigma$ is even and bounded, so that it has finite entropy and we can use \eqref{eq:Ddecomp}. The density $\xi$ in this formula is defined by $\xi(\mathsf S(x))=\hat f_\sigma(x)/(4|x|^2)=\xi_\sigma(x)/(4|x|^2)$, and by \eqref{eq:rho-square} this is $\xi_{ae_1,s}(\mathsf S(x))$. For $\xi=\xi_{ae_1,s}$ we have equality in \eqref{eq:HLS}. Thus we have $D(f_\sigma)=0$, and \eqref{eq:Ddecomp} gives the formula for $J(f_\sigma)$.
\newpar
\emph{Part} (iv). We omit the first term in the denominator of the second formula in \eqref{eq:rho} and get
\begin{equation}\label{eq:rho-away}
 \xi_\sigma(x)\le\frac{128\,\sigma^2|x|^2}{|\mathsf S(x)-e_1|^4} ,
\end{equation}
where $\mathsf S(x)=e_1$ is only true for $x=\pm e_1$. Therefore $\xi_\sigma$ tends uniformly to zero on compact sets which do not contain $\pm e_1$. This means that the whole mass $8\pi$ of $f_\sigma$ concentrates at these two points, and since $f_\sigma$ is even each of them gets the mass $4\pi$. This is the weak limit in (iv). It remains to show that $\int_Bf_\sigma\omega\to0$. For $|x|\le1/2$ the estimate \eqref{eq:rho-away} gives $f_\sigma(x)\le C\sigma^2|x|^2$, and $|x|^2\,\omega(x)$ is bounded. Thus the integral over this disc tends to zero. For $1/2\le|x|\le1$ the function $\omega$ is continuous and has the values $\omega(\pm e_1)=0$, so that by the weak convergence the integral over this set tends to $4\pi\omega(e_1)+4\pi\omega(-e_1)=0$. Together with (iii) this gives $J(f_\sigma)\to\Ebd$.
\end{proof}

Of course the question arises from which side the energies tend to the boundary level. In Theorem~\ref{thm:H0} below we will see that none of them can be smaller than $\Ebd$. The next proposition shows that for small $\sigma$ the energy lies above $\Ebd$ by an amount which is asymptotically proportional to the width $\sigma$ of the peaks.

\begin{proposition}[Energy of the antipodal Liouville pair]\label{prop:pairenergy}
The scale $(8/f_\sigma(\pm e_1))^{1/2}$, which one gets from the values of the density at the two boundary points, is equal to $\sigma$, and $\sigma^2\xi_\sigma(\pm e_1+\sigma z)\to8(1+|z|^2)^{-2}$ locally uniformly in $z\in\R^2$ as $\sigma\to0$. The energy satisfies
\begin{equation}\label{eq:pairexact}
J(f_\sigma)-\Ebd=2\int_{\{y_1<0\}}\varphi(y)\,\frac{8\sigma^2}{(\sigma^2+|y|^2)^2}\dd y,\qquad \varphi(y)=\log\frac{|e_1+y|}{|e_1-y|}-2\Big(\frac{|e_1+y|}{|e_1-y|}-1\Big),
\end{equation}
where $y=(y_1,y_2)\in\R^2$, and as $\sigma\to0$
\begin{equation}\label{eq:pairexp}
J(f_\sigma)-\Ebd=16\pi\sigma-32\pi\,\sigma^2\log\frac1\sigma+O(\sigma^2).
\end{equation}
\end{proposition}

\begin{proof}
\emph{Step 1: the scale and the profile.} For $x=\pm e_1$ we have $\mathsf S(x)=e_1$, and the second formula in \eqref{eq:rho} gives $f_\sigma(\pm e_1)=128\sigma^2/(4\sigma^2)^2=8/\sigma^2$. This proves the assertion on the scale. The components of $\mathsf S$ are quadratic polynomials, and one can easily see that
\[
 \mathsf S(\pm e_1+y)=e_1\pm2y+\mathsf S(y)\qquad(y\in\R^2).
\]
For $x=\pm e_1+\sigma z$ this gives $|\mathsf S(x)-e_1|^2=4\sigma^2|z|^2+O(\sigma^3)$, $|\mathsf S(x)+e_1|^2=4+O(\sigma)$ and $|x|^2=1+O(\sigma)$, locally uniformly in $z$. If we insert this into the second formula in \eqref{eq:rho}, we get
\[
 \sigma^2\xi_\sigma(\pm e_1+\sigma z)=\frac{128\,\sigma^4(1+O(\sigma))}{\big(4\sigma^2+4\sigma^2|z|^2+O(\sigma^3)\big)^2}\longrightarrow\frac8{(1+|z|^2)^2} .
\]
\newpar
\emph{Step 2: the energy as an integral over the disc.} For the energy we use Lemma~\ref{lem:liouville}(iii), i.e. we have to compute $2\int_Bf_\sigma\omega$. First we substitute $\zeta=\mathsf S(x)$ for $x\in B$. The map $\mathsf S$ maps $B$ onto itself, and because of $|\zeta|=|x|^2$ we have $2\omega(x)=\log|\zeta|-2(|\zeta|-1)$. Since $f_\sigma(x)=4|x|^2\xi_{ae_1,s}(\mathsf S(x))$ and every $\zeta\ne0$ has two preimages, we see as in \eqref{eq:squaresub} that
\[
 J(f_\sigma)-\Ebd=2\int_B\xi_{ae_1,s}(\zeta)\big(\log|\zeta|-2(|\zeta|-1)\big)\dd\zeta .
\]
\newpar
\emph{Step 3: the half-plane.} Now we transform the disc into a half-plane with help of the map
\[
 \zeta\mapsto y=e_1-\frac{2(\zeta+e_1)}{|\zeta+e_1|^2} .
\]
Up to translations, a reflection and a constant factor this is an inversion. Therefore it is one-to-one, and we have $\dd y=4|\zeta+e_1|^{-4}\dd\zeta$. Let us write $d=|\zeta+e_1|^2=|\zeta|^2+2\zeta_1+1$. Then we have $|\zeta-e_1|^2=d-4\zeta_1$, and an easy calculation gives us
\begin{align*}
 y_1&=1-\frac{2(\zeta_1+1)}d=\frac{|\zeta|^2-1}d, &
 |y|^2&=1-\frac{4(\zeta_1+1)}d+\frac4d=\frac{|\zeta-e_1|^2}d,\\
 |e_1-y|^2&=\frac4d, &
 |e_1+y|^2&=4-\frac{8(\zeta_1+1)}d+\frac4d=\frac{4|\zeta|^2}d .
\end{align*}
In particular, we have
\[
 |y|=\frac{|\zeta-e_1|}{|\zeta+e_1|},\qquad |\zeta|=\frac{|e_1+y|}{|e_1-y|},
\]
and the formula for $y_1$ shows that $B$ is mapped onto the half-plane $\{y_1<0\}$. Because of $s=2\sigma/(1+\sigma^2)$ we have $8s^2(1+\sigma^2)^2=32\sigma^2$. With help of \eqref{eq:asigma} this leads to
\[
 \xi_{ae_1,s}(\zeta)\dd\zeta=\frac{32\sigma^2\dd\zeta}{\big(\sigma^2|\zeta+e_1|^2+|\zeta-e_1|^2\big)^2}=\frac{32\sigma^2}{(\sigma^2+|y|^2)^2}\,\frac{\dd\zeta}{|\zeta+e_1|^4}=\frac{8\sigma^2}{(\sigma^2+|y|^2)^2}\dd y ,
\]
and because of $\log|\zeta|-2(|\zeta|-1)=\varphi(y)$ this proves \eqref{eq:pairexact}.
\newpar
\emph{Step 4: the function $\varphi$ near $y=0$.} We have $|e_1\pm y|^2=1\pm2y_1+|y|^2$. The function $\log(|e_1+y|/|e_1-y|)$ is odd in $y$, and therefore its Taylor expansion at $y=0$ has no quadratic term. This gives
\[
 \log\frac{|e_1+y|}{|e_1-y|}=2y_1+O(|y|^3),\qquad
 \frac{|e_1+y|}{|e_1-y|}=e^{2y_1+O(|y|^3)}=1+2y_1+2y_1^2+O(|y|^3),
\]
and thus $\varphi(y)=-2y_1-4y_1^2+O(|y|^3)$. Now we insert this expansion into \eqref{eq:pairexact} and compute the contribution of each term.
\newpar
\emph{Step 5: the expansion of the energy.} In polar coordinates $y=(r\cos\theta,r\sin\theta)$ the half-plane is given by $\pi/2<\theta<3\pi/2$. The linear term contributes
\[
 2\int_{\pi/2}^{3\pi/2}(-2\cos\theta)\dd\theta\int_0^\infty\frac{8\sigma^2r^2\dd r}{(\sigma^2+r^2)^2}
 =64\sigma\int_0^\infty\frac{t^2\dd t}{(1+t^2)^2}=16\pi\sigma ,
\]
where we have substituted $r=\sigma t$ and used that the last integral is equal to $\pi/4$. The quadratic term, restricted to $|y|<1$, contributes
\[
2\int_{\pi/2}^{3\pi/2}(-4\cos^2\theta)\dd\theta\int_0^1\frac{8\sigma^2r^3\dd r}{(\sigma^2+r^2)^2}=-32\pi\sigma^2\int_0^1\frac{r^3}{(\sigma^2+r^2)^2}\dd r
=-32\pi\sigma^2\log\frac1\sigma+O(\sigma^2),
\]
since the last integral is equal to $\frac12\log\frac{1+\sigma^2}{\sigma^2}-\frac1{2(1+\sigma^2)}$. It remains to estimate the function $\varphi_3(y)=\varphi(y)+2y_1+4y_1^2\mathbf 1_{\{|y|<1\}}$. It is $O(|y|^3)$ near zero, has an integrable logarithmic singularity at $-e_1$ and grows at most linearly at infinity, since $|e_1+y|/|e_1-y|$ is bounded for $y_1<0$. Thus $|\varphi_3|/|y|^4$ is integrable on the half-plane $\{y_1<0\}$. Because of $8\sigma^2/(\sigma^2+|y|^2)^2\le8\sigma^2/|y|^4$ the contribution of $\varphi_3$ is $O(\sigma^2)$, and \eqref{eq:pairexp} is proved.
\end{proof}

\subsection{Sharp concentration energies}
Now we can answer the first question from Section~\ref{sec:outline}, namely how much energy each of the two configurations needs.

\begin{theorem}[Sharp concentration energies]\label{thm:sharp}
Let $J$ be the reduced free energy \eqref{eq:J} and let $f_k\ge0$ with $\int_B f_k=8\pi$ and $f_k\log f_k\in L^1(B)$.
\begin{enumerate}[label=\textup{(\roman*)}]
\item If $f_k\rightharpoonup8\pi\delta_{x_0}$ with $x_0\in B$, then $\liminf J(f_k)\ge 8\pi(\log8-1)-32\pi^2R(x_0)$, where $R$ is the Robin function \eqref{eq:robin}. For $x_0=0$ the bound is $\Eint$. The bound is sharp.
\item If $f_k\rightharpoonup4\pi(\delta_p+\delta_{-p})$ with $p\in\partial B$, and there is $r_0>0$ such that $\int_{B\cap B_{r_0}(\pm p)}f_k\le4\pi$ for every $k$ (for even $f_k$ this is always true if $r_0<1$), then $\liminf J(f_k)\ge\Ebd$. The bound is sharp, and it is attained in the limit by an explicit family of even Liouville densities.
\end{enumerate}
\end{theorem}

\begin{proof}
(i) The lower bound and its sharpness have been shown in Lemma~\ref{lem:int}. For $x_0=0$ we have $R(0)=-3/(8\pi)$, and the bound is equal to $8\pi(\log8-1)+12\pi=8\pi\log8+4\pi=\Eint$.
\newpar
(ii) If the masses of $f_k$ in $B\cap B_{r_0}(\pm p)$ are at most $4\pi$, then this is also true for all smaller radii. Thus the assumptions of Lemma~\ref{lem:bd} are satisfied, and this lemma gives the lower bound. For even $f_k$ and $r_0<1$ the two sets are disjoint and contain the same mass, so that the assumption is always satisfied. To see that the bound is sharp, we write $p=\mathsf R e_1$ with a rotation $\mathsf R$ and consider the densities $f_\sigma(\mathsf R^{-1}x)$ for $\sigma\to0$. They are even and have the mass $8\pi$. By Lemma~\ref{lem:liouville}(iv) they converge to $4\pi(\delta_p+\delta_{-p})$, and since the energy $J$ is invariant under rotations their energies tend to $\Ebd$.
\end{proof}

Because of $\Ebd<\Econst<\Eint$ we can distinguish the two configurations by their energies, although both need the same mass. Most of the results in the following sections are based on this observation.

\subsection{Positive degradation and the concentration levels}
In Section~\ref{sec:dynamics} we also want to admit a positive degradation rate. Therefore we show that both levels only change by explicit terms, which are small for small $\varrho$, so that the picture remains the same.
\newpar
For $\varrho\ge0$ let $N_\varrho$ denote the inverse of $-\Delta+\varrho$ with Neumann boundary conditions and mean value zero, i.e. for $\int_B f=\lambda$ we have $(-\Delta+\varrho)N_\varrho f=f-\lambda/\pi$. Thus the reduced energy for the centered signal is given by
\[
 J_{\varrho,\lambda}(f)=\int_B f\log f-\frac12\int_B fN_{\varrho} f .
\]
For $\varrho=0$ we have $N_0=N$ and $J_{0,\lambda}=J_\lambda$. For $\varrho>0$ the elliptic signal of \eqref{eq:model} is $N_\varrho f+\lambda/(\pi\varrho)$, and the reduced energy for the uncentered signal is $J_{\varrho,\lambda}(f)-\lambda^2/(2\pi\varrho)$.

\begin{proposition}[Concentration levels with degradation]\label{prop:screened}
For $x\in\overline B$ let $N_x(z)=N(z,x)\in L^2(B)$. Here we consider $N$ as the operator on $L^2(B)$ which is given by its Green kernel and which maps constants to zero. Let $\Id$ be the identity on this space and let $\langle a,b\rangle_{L^2(B)}=\int_B ab$. We define the continuous kernel
\[
 C_\varrho(x,y)=\varrho\big\langle N_x,(\Id+\varrho N)^{-1}N_y\big\rangle_{L^2(B)}.
\]
In each of the two cases of Theorem~\ref{thm:sharp} let $\Gamma$ be the limiting measure. Then the sharp lower bound for $\liminf J_{\varrho,8\pi}(f_k)$ is the sum of the bound for zero degradation and $\tfrac12\iint_{\overline B\times\overline B} C_\varrho\dd\Gamma\dd\Gamma$. For the center resp. for two antipodal boundary points these levels are given by
\begin{align*}
 \Eint(\varrho)&=\Eint+32\pi^2 C_\varrho(0,0),\\
 \Ebd(\varrho)&=\Ebd+8\pi^2\big[C_\varrho(p,p)+C_\varrho(-p,-p)+2C_\varrho(p,-p)\big].
\end{align*}
The formulas hold for every $\varrho\ge0$, and the boundary level does not depend on $p\in\partial B$. For sufficiently small $\varrho\ge0$ we have $\Ebd(\varrho)<\Eint(\varrho)$.
\end{proposition}

\begin{proof}
\emph{Step 1: the kernel $C_\varrho$.} On $L^2(B)$ the operator $N$ is self-adjoint and nonnegative, so $(\Id+\varrho N)^{-1}$ is a contraction. By \eqref{eq:N} and \eqref{eq:q} the functions $N_x$ are bounded by $C(1+\log_+(1/|z-x|))$ with $\log_+t=\max\{\log t,0\}$. Thus their norms in $L^4(B)$ are bounded by a constant which does not depend on $x\in\overline B$. If $x_j\to x$ in $\overline B$, then $N_{x_j}(z)\to N_x(z)$ for all $z\ne x$. Together with the bound in $L^4(B)$ this gives $N_{x_j}\to N_x$ in $L^2(B)$, i.e. the map $x\mapsto N_x$ is continuous from $\overline B$ into $L^2(B)$. Therefore $C_\varrho$ is continuous on $\overline B\times\overline B$, and by the Cauchy--Schwarz inequality we have $|C_\varrho|\le\varrho K_N$ with $K_N=\sup_x\|N_x\|_2^2$.
\newpar
\emph{Step 2: the difference of the energies.} On functions with mean value zero we have $N_\varrho=(-\Delta+\varrho)^{-1}=N(\Id+\varrho N)^{-1}$ and therefore
\[
 N-N_\varrho=N(\Id+\varrho N)^{-1}\big[(\Id+\varrho N)-\Id\big]=\varrho N(\Id+\varrho N)^{-1}N .
\]
Let $f$ be a bounded density of mass $8\pi$. Since $N$ and $N_\varrho$ do not change if we subtract the mean value of $f$, and since $Nf=\int_Bf(y)N_y\dd y$, this identity gives
\[
 \int_BfNf-\int_BfN_\varrho f=\varrho\big\langle Nf,(\Id+\varrho N)^{-1}Nf\big\rangle_{L^2(B)}=\iint_{B\times B}C_\varrho(x,y)f(x)f(y)\dd x\dd y .
\]
Thus we have
\begin{equation}\label{eq:screeneddiff}
 J_{\varrho,8\pi}(f)=J(f)+\frac12\iint_{B\times B} C_\varrho(x,y)f(x)f(y)\dd x\dd y .
\end{equation}
For a density $f$ of finite entropy we apply the identity for the quadratic forms to $\min(f,n)$ and let $n\to\infty$. Since $C_\varrho$ is bounded, the right-hand side converges. The kernel of $N_\varrho$ is $N(x,y)-C_\varrho(x,y)$, and thus it is bounded from below as well as $N(x,y)$. Therefore the quadratic forms on the left-hand side converge by monotone convergence as in Section~\ref{sec:prelim}, and \eqref{eq:screeneddiff} holds for $f$, too.
\newpar
\emph{Step 3: the levels.} Let $f_k$ be a sequence as in Theorem~\ref{thm:sharp} with the limiting measure $\Gamma$. Since $C_\varrho$ is continuous on the compact set $\overline B\times\overline B$, the correction in \eqref{eq:screeneddiff} converges to $\frac12\iint_{\overline B\times\overline B} C_\varrho\dd\Gamma\dd\Gamma$. This limit is the same for all sequences with the limiting measure $\Gamma$. Thus the lower bounds and their sharpness follow from Theorem~\ref{thm:sharp}. For $\Gamma=8\pi\delta_0$ the correction equals $\frac12(8\pi)^2C_\varrho(0,0)=32\pi^2C_\varrho(0,0)$, and for the boundary pair it is $\frac12(4\pi)^2=8\pi^2$ times the sum of $C_\varrho$ over the four ordered pairs of points, where $C_\varrho(p,-p)=C_\varrho(-p,p)$. Since $N$ commutes with rotations, we have $C_\varrho(\mathsf Rx,\mathsf Ry)=C_\varrho(x,y)$ for each rotation $\mathsf R$, and the boundary level does not depend on $p$.
\newpar
\emph{Step 4: small degradation.} By Step~1 we have $\Eint(\varrho)\ge\Eint-32\pi^2\varrho K_N$ and $\Ebd(\varrho)\le\Ebd+32\pi^2\varrho K_N$. Because of $\Eint-\Ebd=16\pi(1-\log2)>0$ this gives $\Ebd(\varrho)<\Eint(\varrho)$ as long as $64\pi^2\varrho K_N<16\pi(1-\log2)$.
\end{proof}

In the following sections on stationary solutions we only consider the mean-free problem.

\subsection{The critical infimum is not attained}\label{sec:nonattainment}
Theorem~\ref{thm:sharp} gives a lower
bound for the energies of concentrating sequences. What can we say about
the energy of a single even density? By \eqref{eq:Ddecomp} we have to compare
the logarithmic HLS deficit with a weighted integral of the density.
The difficulty is that the weight $\omega$ changes sign and tends to
$-\infty$ at the center. We will see that the deficit compensates for the
negative part of the integral and that we can even estimate the difference
from below in terms of the masses of concentric discs.

\begin{theorem}[The infimum in the even class]\label{thm:H0}
For $f\in\K$ let
\[
 F_f(s)=\frac1{8\pi}\int_{\{x\in B:\,|x|^2\le s\}}f(x)\dd x
 \qquad(0\le s\le1).
\]
Then
\begin{equation}\label{eq:H0quant}
 J(f)-\Ebd\ \ge\ \frac{\pi}{16}\int_0^1 F_f(s)^2\dd s\ >\ 0 .
\end{equation}
In particular, we have
\[
 \Emin_{\mathrm c}=\inf_{f\in\K}J(f)=\Ebd
 \quad\text{and the infimum is not attained on }\K .
\]
\end{theorem}

We do not claim that the constant $\pi/16$ in \eqref{eq:H0quant} is optimal.
Since $F_f$ is nondecreasing, the estimate gives, for $0<b<1$,
\[
 \frac1{8\pi}\int_{B_b} f\dd x
 \le 4\left(\frac{J(f)-\Ebd}{\pi(1-b^2)}\right)^{1/2}.
\]
Thus for every minimizing sequence the mass in each smaller concentric disc tends to zero. In Theorem~\ref{thm:C} we will identify the possible limits on the boundary.
\newpar
Let us explain the idea of the proof. We first keep the mass in every
concentric disc fixed and compare the given density with densities whose
angular Fourier coefficients have suitable signs. We then write the
logarithmic HLS inequality in polar coordinates, using the logarithm of the
radius as a new variable. A contraction in this variable leaves the angles
unchanged. Because of the signs of the Fourier coefficients we can estimate
the change of the interaction in terms of $F_f$ alone. The following lemma
will help us to choose the contraction.

\begin{lemma}\label{lem:H0onedim}
Let $m\ge0$ on $[0,\infty)$ with $\int_0^\infty m(t)\dd t=1$ and
$\int_0^\infty t m(t)\dd t<\infty$, and put $M(t)=\int_t^\infty m(v)\dd v$.
There are a constant $c>0$ and a continuous function $w$ on $[0,\infty)$
with $c\le w\le1$ such that
\begin{equation}\label{eq:H0onedim}
 \int_0^\infty\!\big[(2e^{-t}-1)M+M(2-M)(1-w)+m\log w\big]\dd t
 \ \ge\ \frac1{128}\int_0^\infty e^{-t}M^2\dd t .
\end{equation}
\end{lemma}

\begin{proof}
\emph{The choice of $w$.}
The first term on the left-hand side is negative for $t>\log2$ whenever
$M(t)>0$. Decreasing $w$ increases the second term, but at the same time
the last term becomes more negative. To take account of both terms we
choose $w(t)=\chi(t,M(t))$ and set
\[
 L(t,y)=-\int_0^y\log\chi(t,z)\dd z\qquad(0\le y\le1).
\]
Since $M'=-m$ almost everywhere, the chain rule gives
\begin{equation}\label{eq:H0chain}
 \frac{\dd}{\dd t}L(t,M(t))=L_t(t,M(t))+m(t)\log w(t).
\end{equation}
Thus, if $L(t,M(t))$ vanishes at both ends of the interval, it suffices to show
\begin{equation}\label{eq:H0rem}
 R(t,y):=(2e^{-t}-1)y+y(2-y)(1-\chi(t,y))-L_t(t,y)
 \ \ge\ \frac{e^{-t}}{128}\,y^2 .
\end{equation}
We choose $(2-y)\chi(t,y)$ affine in $y$. With the choice below
$R(t,y)/y$ will be concave in $y$, so that we only have to consider the
two endpoints.
\newpar
\emph{The auxiliary functions.}
For $u=e^{-t}$, $t_0=\log(5/4)$, $u_0=e^{-t_0}=4/5$ and
$v_0=\log2-\tfrac{99}{100}t_0$ let
\[
 A(t)=
 \begin{cases}
  2 & 0\le t\le t_0,\\
  1+u+\tfrac5{16}u^2 & t>t_0,
 \end{cases}
 \qquad
 v(t)=
 \begin{cases}
  \log2-\tfrac{99}{100}t & 0\le t\le t_0,\\
  v_0\,u/u_0 & t>t_0 .
 \end{cases}
\]
Both functions are continuous at $t_0$. Furthermore, let
\[
 \Phi(b)=\frac{-b\log b}{1-b}
        =\int_0^1\frac{b}{z+(1-z)b}\dd z\qquad(0<b\le1/2),
 \qquad \Phi(0)=0 .
\]
For $0<z<1$ the integrand is strictly increasing and concave in $b$.
Therefore $\Phi$ maps $[0,1/2]$ bijectively onto $[0,\log2]$ and its
inverse is convex. We set
\begin{equation}\label{eq:H0speed}
 \gamma(t)=\Phi^{-1}(v(t)),\qquad
 \chi(t,y)=A(t)\frac{1-y+\gamma(t)y}{2-y}.
\end{equation}
Then $\gamma$ decreases from $1/2$ to zero. Since $2\gamma\le1$, we have
$0<\chi(t,y)\le\chi(t,0)=A(t)/2\le1$. In particular $w$ is continuous
and positive. As $t\to\infty$, we have $M(t)\to0$ and $A(t)\to1$, and
therefore $w(t)\to1/2$. This gives the positive lower bound for $w$.
Since $\chi(0,y)=1$ for every $y$, we have $L(0,M(0))=0$. At the
other end we use $A\ge1$ to get
\[
 0\le L(t,M(t))\le\int_0^{M(t)}\log\frac{2-z}{1-z}\dd z
 \longrightarrow0\qquad(t\to\infty).
\]
\newpar
\emph{Reduction to the endpoints.}
Let $t\ne t_0$ and put $\alpha=-A'(t)/A(t)$. By \eqref{eq:H0speed} we get
for $0<y\le1$
\[
 \frac{L_t(t,y)}y=\alpha-\gamma'(t)
 \int_0^1\frac{yz}{1-(1-\gamma(t))yz}\dd z .
\]
As $\gamma'\le0$, the right-hand side is convex in $y$. It tends to
$\alpha$ as $y\downarrow0$. At $y=1$ we use
\[
 \int_0^1\frac{z}{1-(1-b)z}\dd z
   =\frac{-\log b-1+b}{(1-b)^2}=\Phi'(b)
\]
with $b=\gamma(t)$. This explains the choice of $\Phi$, since we now
have $L_t(t,1)=\alpha-\Phi'(\gamma)\gamma'=\alpha-v'$.
For fixed $t$ the function
\[
 G(y)=\frac{R(t,y)}y=1+2u-A+(A-1-A\gamma)y-\frac{L_t(t,y)}y
\]
thus extends to a concave function on $[0,1]$. We will prove
\begin{equation}\label{eq:H0ends}
 G(0)=1+2u-A-\alpha\ge0,\qquad
 G(1)=2u-A\gamma-\alpha+v'\ge\frac{u}{128}.
\end{equation}
Indeed, \eqref{eq:H0rem} then follows from
$R(t,y)\ge y[(1-y)G(0)+yG(1)]$.
\newpar
\emph{Verification of \eqref{eq:H0ends}.}
For $\gamma_0=\gamma(t_0)$ we use the bounds
\[
 t_0<\frac{24}{100},\qquad
 v_0=\log(8/5)+\tfrac1{100}\log(5/4)
 <\frac{473}{1000}<\Phi(13/50),\qquad \gamma_0<\frac{13}{50}.
\]
To check the strict inequalities it suffices to use, for $x>1$ and
$z=(x-1)/(x+1)$,
\[
 0<\log x-2\sum_{k=0}^6\frac{z^{2k+1}}{2k+1}
 \le\frac{2z^{15}}{15(1-z^2)}
\]
with $x=5/4,8/5,50/13$, since $\Phi(13/50)=(13/37)\log(50/13)$.
The estimate follows by integrating the geometric series for $2/(1-z^2)$.
\newpar
For $0\le t<t_0$ we have $G(0)=2u-1>0$. On this interval $v$ is
affine in $t$, and the convexity of $\Phi^{-1}$ gives
\[
 \gamma(t)\le\frac12-\left(\frac12-\gamma_0\right)\frac{t}{t_0}
 \le\frac12-t .
\]
Together with $u=e^{-t}\ge1-t$ this gives
$G(1)=2u-2\gamma-99/100\ge1/100>u/128$.
\newpar
For $t>t_0$ let $b=5/16$ and $x=u/u_0$. Then $0<x<1$ and
\[
 A G(0)=A(1+2u-A)-u(1+2bu)
       =u^2(1-3b-b^2u^2)\ge0,
\]
because $b^2u_0^2=1-3b$. In particular $\alpha\le1+2u-A$.
Since $v'=-v$, we get $G(1)\ge A-1-v-A\gamma$. Now
$\gamma=\Phi^{-1}(xv_0)\le x\gamma_0$ by convexity, and
$A=1+4x/5+x^2/5\le1+x$. Thus
\[
 G(1)\ge x\left(\frac45+\frac{x}{5}-\frac{473}{1000}
                    -\frac{13}{50}(1+x)\right)
       \ge\frac7{1000}x=\frac7{800}u>\frac{u}{128}.
\]
This proves \eqref{eq:H0ends}. On each finite interval the function
$L(t,M(t))$ is absolutely continuous, since $M$ is absolutely continuous
and $L$ is continuous and piecewise continuously differentiable there.
We now add \eqref{eq:H0chain} to \eqref{eq:H0rem} with $y=M(t)$ and
integrate. The endpoint terms vanish in the limit. All integrals in
\eqref{eq:H0onedim} converge since $\int_0^\infty M(t)\dd t
=\int_0^\infty t m(t)\dd t<\infty$ and $\log w$ is bounded.
\end{proof}

\begin{proof}[Proof of Theorem~\ref{thm:H0}]
\emph{Step 1. Keeping the masses of the concentric discs fixed.}
We first consider bounded $f\in\K$. For a function $U$ on $B$ we use the
notation $U(r,\theta)=U(r\cos\theta,r\sin\theta)$ and write
\[
 \langle U\rangle_\theta(r)=\frac1{2\pi}\int_0^{2\pi} U(r,\theta)\dd\theta .
\]
Let $V=Nf$. By evenness its angular Fourier series contains only even
frequencies. Let $V_j$ denote the partial sum up to the frequency $2j$ and
define $W_j$ by
\begin{align*}
 V_j(r,\theta)&=a_0(r)+\sum_{n=1}^j
  \big(a_n(r)\cos(2n\theta)+b_n(r)\sin(2n\theta)\big),\\
 W_j(r,\theta)&=a_0(r)+\sum_{n=1}^j c_n(r)\cos(2n\theta),
 \qquad c_n(r)=\big(a_n(r)^2+b_n(r)^2\big)^{1/2}.
\end{align*}
By Parseval's identity we have $V_j\to V$ in $H^1(B)$. For the gradient
one applies this identity to $\partial_r V$ and $\partial_\theta V$ with
the weights $r$ resp. $1/r$. The coefficients are locally
absolutely continuous for $r>0$ and $|c_n'|^2\le|a_n'|^2+|b_n'|^2$ almost
everywhere. Orthogonality therefore gives
\[
 \int_B W_j=0,\qquad
 \int_B|\nabla W_j|^2\le\int_B|\nabla V_j|^2 .
\]
Here $V$ is bounded by \eqref{eq:Nbounds}, so that $V_j$ and $W_j$ are
bounded for each fixed $j$. Thus the computation in polar coordinates
also gives the weak derivatives on the whole disc. Indeed the boundary
integrals on $\partial B_\varepsilon$ in the integration by parts formula
tend to zero as $\varepsilon\downarrow0$.
\newpar
For almost every $r$ we claim that
\[
 \langle e^{V_j}\rangle_\theta\le \langle e^{W_j}\rangle_\theta .
\]
To see this we write the $n$-th term of $V_j-a_0$ as
$c_n\cos(2n\theta-\beta_n)$ with a suitable angle $\beta_n$. In the power
series of $e^{V_j-a_0}$ each product of cosines can be written as a sum of
cosines with nonnegative coefficients by repeated use of
$2\cos u\cos v=\cos(u+v)+\cos(u-v)$. Only the terms of frequency zero
contribute to the angular mean. Each of these terms takes its largest value if
we set all $\beta_n$ equal to zero. Multiplying by $e^{a_0}$ gives the
claim. The same calculation shows that all cosine coefficients of
$e^{W_j}$ are nonnegative and all sine coefficients vanish. The integrations
of the power series are justified by uniform convergence in $\theta$.
\newpar
Now put $b(r)=\langle f\rangle_\theta(r)$ and
\[
 g_j(r,\theta)=b(r)\frac{e^{W_j(r,\theta)}}{\langle e^{W_j}\rangle_\theta(r)} .
\]
Then $g_j$ is bounded, belongs to $\K$ and satisfies $F_{g_j}=F_f$.
On each circle with $b(r)>0$ we apply Gibbs' inequality to the probability
densities $f/b$ and $e^{V_j}/\langle e^{V_j}\rangle_\theta$ with respect to
$\dd\theta/(2\pi)$. Thus
\begin{align*}
 \langle f\log f-fV_j\rangle_\theta
 &\ge b\log b-b\log\langle e^{V_j}\rangle_\theta\\
 &\ge b\log b-b\log\langle e^{W_j}\rangle_\theta
  =\langle g_j\log g_j-g_j W_j\rangle_\theta .
\end{align*}
If $b(r)=0$, all terms are zero. Integration with respect to $2\pi r\dd r$
and the estimate for the gradients give, by \eqref{eq:EJ},
\begin{equation}\label{eq:H0reduction}
 J(g_j)\le\E(g_j,W_j)\le\E(f,V_j)\longrightarrow J(f).
\end{equation}
Thus it suffices to prove \eqref{eq:H0quant} for bounded densities
$g\in\K$ whose angular cosine coefficients are nonnegative and whose sine
coefficients vanish for almost every radius. We do not need to pass to
a limit in the densities $g_j$.
\newpar
\emph{Step 2. The logarithmic HLS deficit on the cylinder.}
Let $g$ be such a density and let $\xi$ be the density of mass $8\pi$
in \eqref{eq:Ddecomp} corresponding to $g$, i.e.
$\xi(\mathsf S(x))=\hat g(x)/(4|x|^2)$. We write
$\zeta=e^{-s}(\cos\phi,\sin\phi)$, where $s\in\R$ and $\phi$ is taken
modulo $2\pi$. On the cylinder we use the measure
$\dd\mu=\dd s\dd\phi/(2\pi)$. Denote by $P$ the probability density
given by $P\dd\mu=\xi(\zeta)\dd\zeta/(8\pi)$. Since
$\dd\zeta=e^{-2s}\dd s\dd\phi$, we get
\begin{equation}\label{eq:H0cylinder}
 P(s,\phi)=\frac{e^{-2s}}4\,\xi(\zeta)
           =\frac{e^{-|s|}}{16}\,g(e^{-|s|/2},\phi/2).
\end{equation}
For $s\ge0$ the second equality follows from the fact that $\mathsf S$
squares the radius and doubles the angle. Both preimages give the same
value of $g$. For $s<0$ it follows by inversion, which changes $s$ into
$-s$ and leaves $\phi$ unchanged (see Lemma~\ref{lem:square}).
In particular, if $(s,\phi)$ has density $P$, then $t=|s|$ has density
$m$ and tail $M$ given by
\[
 m(t)=2\int_0^{2\pi}P(t,\phi)\frac{\dd\phi}{2\pi}
     =\frac{e^{-t}}8\langle g\rangle_\theta(e^{-t/2}),
 \qquad M(t)=\int_t^\infty m(v)\dd v=F_g(e^{-t}).
\]
Here $m(t)\le C e^{-t}$ by the boundedness of $g$.
\newpar
For a probability density $Q$ on the cylinder let $\mathbb E_Q$ denote
the expectation with respect to two independent points $(s,\phi)$ and
$(s',\phi')$ with this density, i.e. for a function $h$ of these two points
we set
\[
 \mathbb E_Q h=\iint h(s,\phi,s',\phi')\,Q(s,\phi)\,Q(s',\phi')
                 \dd\mu(s,\phi)\dd\mu(s',\phi')
\]
whenever this integral exists. Furthermore, we put
\[
 K(v,\beta)=\log\big(2(\cosh v-\cos\beta)\big)
\]
and
\[
 \mathcal D(Q)=\int Q\log Q\dd\mu+1-\log2
                  +\mathbb E_Q K(s-s',\phi-\phi') .
\]
If $\int Q|\log Q|\dd\mu$ and $\int |s|Q\dd\mu$ are finite, then the
planar density $\rho(\zeta)=e^{2s}Q(s,\phi)/(2\pi)$ has finite entropy
and finite logarithmic moment. Since
\[
 2\log|\zeta-\zeta'|=-(s+s')+K(s-s',\phi-\phi'),
\]
the terms involving $s+s'$ cancel with the contribution of $2s$ in
$\log\rho$. Thus \eqref{eq:HLSone} gives
\begin{align*}
 \mathcal D(Q)
 &=\int_{\R^2}\rho\log\rho+
   2\iint_{\R^2\times\R^2}\rho(\zeta)\log|\zeta-\zeta'|\,
                    \rho(\zeta')\dd\zeta\dd\zeta'+1+\log\pi\ge0 .
\end{align*}
For $Q=P$ we have $\rho=\xi/(8\pi)$, so that
$\mathcal D(P)=D(g)/(8\pi)$ by \eqref{eq:massscaling} and \eqref{eq:Ddecomp}.
Furthermore, for $t=-\log|x|^2$ we have
$2\omega(x)=2(1-e^{-t})-t$. The latter function vanishes at $t=0$ and
has derivative $2e^{-t}-1$. Therefore \eqref{eq:Ddecomp} gives
\begin{equation}\label{eq:H0identity}
 \begin{aligned}
 \frac{J(g)-\Ebd}{8\pi}
 &=\mathcal D(P)+\int_0^\infty \big(2(1-e^{-t})-t\big)m(t)\dd t\\
 &=\mathcal D(P)+\int_0^\infty (2e^{-t}-1)M(t)\dd t .
 \end{aligned}
\end{equation}
The integration by parts is justified by the exponential decay of $M$.
\newpar
\emph{Step 3. A contraction of the cylinder.}
We take $w$ from Lemma~\ref{lem:H0onedim} for the density $m$ in Step~2.
Let $T(t)=\int_0^t w(v)\dd v$ for $t\ge0$ and extend $T$ to an odd
function on $\R$. We have
\[
 c|s-s'|\le|T(s)-T(s')|\le|s-s'| .
\]
We move the point $(s,\phi)$ to $(T(s),\phi)$ and denote the resulting
probability density by $P_T$. Since $P_T(T(s),\phi)w(|s|)=P(s,\phi)$,
we get
\[
 \int P\log P\dd\mu-\int P_T\log P_T\dd\mu
        =\int_0^\infty m(t)\log w(t)\dd t .
\]
Both densities have finite entropy and finite first moment in the axial
variable by \eqref{eq:H0cylinder}, the boundedness of $\log w$ and
$|T(s)|\le |s|$.
\newpar
To compare the two interactions we use, for $v\ne0$, the expansion
\begin{equation}\label{eq:H0kernel}
 K(v,\beta)=|v|-2\sum_{n=1}^\infty\frac{e^{-n|v|}}n\cos(n\beta).
\end{equation}
Indeed, for $0\le a<1$ the cosine addition formula gives
\[
 \sum_{n=1}^{\infty}a^{n-1}\cos(n\beta)
       =\frac{\cos\beta-a}{1-2a\cos\beta+a^2}.
\]
Multiplying by $-2$ and integrating from $0$ to $e^{-|v|}$ gives
\eqref{eq:H0kernel}. For $v=s-s'$ as well as for $v=T(s)-T(s')$ the
absolute sum in \eqref{eq:H0kernel} without the factor two is at most
$-\log(1-e^{-c|s-s'|})$. This is integrable against the two marginal
densities $m(|s|)/2$ and $m(|s'|)/2$, since these are bounded probability
densities and the singularity at $s=s'$ is logarithmic. Thus we may
integrate term by term.
\newpar
For almost every $s$ and every $n\ge1$ we have, by Step~1 and
\eqref{eq:H0cylinder},
\[
 C_n(s)=\int_0^{2\pi}P(s,\phi)\cos(n\phi)\frac{\dd\phi}{2\pi}\ge0,
 \qquad
 \int_0^{2\pi}P(s,\phi)\sin(n\phi)\frac{\dd\phi}{2\pi}=0 .
\]
In fact the angle $\phi=2\theta$ in \eqref{eq:H0cylinder} changes the
frequency $2n$ into $n$. Therefore integration of
$\cos(n(\phi-\phi'))$ against $P(s,\phi)P(s',\phi')\dd\phi\dd\phi'/(2\pi)^2$
gives $C_n(s)C_n(s')\ge0$. Since $|T(s)-T(s')|\le|s-s'|$, every term
with $n\ge1$ in \eqref{eq:H0kernel}, including its minus sign, can only
decrease after the angular integration.
\newpar
It remains to consider the term $|v|$. For $t=|s|$ and $t'=|s'|$ the
two signs of each coordinate have equal probabilities. Thus the average
of $|s-s'|$ over the signs is $(|t-t'|+t+t')/2=\max(t,t')$. The
corresponding average for $|T(s)-T(s')|$ is $T(\max(t,t'))$ since $T$
is increasing. The random variable $Z=\max(t,t')$ has tail
$1-(1-M)^2=2M-M^2$ by independence. Thus we have
\[
 \mathbb E_P[Z-T(Z)]=\mathbb E_P\int_0^Z(1-w(v))\dd v
      =\int_0^\infty (2M-M^2)(1-w)\dd t .
\]
Combining this identity with the entropy calculation and the comparison
of the other Fourier terms, we get
\[
 \mathcal D(P)\ge\mathcal D(P_T)
       +\int_0^\infty\big[m\log w+M(2-M)(1-w)\big]\dd t .
\]
Now we use $\mathcal D(P_T)\ge0$ in this inequality and insert it into
\eqref{eq:H0identity}. Then Lemma~\ref{lem:H0onedim} gives
\[
 \frac{J(g)-\Ebd}{8\pi}
 \ge\frac1{128}\int_0^\infty e^{-t}M(t)^2\dd t
 =\frac1{128}\int_0^1 F_g(s)^2\dd s .
\]
Since $8\pi/128=\pi/16$, this is the desired bound for $g$.
By \eqref{eq:H0reduction} and $F_{g_j}=F_f$ it holds for every bounded
$f\in\K$.
\newpar
\emph{Step 4. Densities of finite entropy and the value of the infimum.}
For $f\in\K$ let $h_n=\min(f,n)$, $\kappa_n=8\pi/\int_Bh_n$ and $f_n=\kappa_n h_n$.
Then $f_n\in\K$, $\kappa_n\to1$ and
\[
 \|F_{f_n}-F_f\|_{L^\infty(0,1)}\le\frac1{8\pi}\|f_n-f\|_1\longrightarrow0 .
\]
The entropies converge since
$\int_B f_n\log f_n=\kappa_n\int_B h_n\log h_n+8\pi\log \kappa_n$ and
$|h_n\log h_n|\le |f\log f|$ for $n\ge1$. By \eqref{eq:Nbounds} the
kernel $N$ is bounded from below. Applying monotone convergence to
$(N(x,y)+C)h_n(x)h_n(y)$ with $N+C\ge0$ and using $\kappa_n\to1$ we get
$\langle f_n,Nf_n\rangle\to\langle f,Nf\rangle$. These integrals are
finite by Lemma~\ref{lem:self}(ii). Passing to the limit proves the
lower bound in \eqref{eq:H0quant}. Since $F_f(s)\to1$ as $s\uparrow1$,
the integral on its right-hand side is positive.
Finally $f_\sigma\in\K$ and $J(f_\sigma)\to\Ebd$ by
Lemma~\ref{lem:liouville}(ii) and (iv). Thus $\Emin_{\mathrm c}=\Ebd$,
and \eqref{eq:H0quant} excludes equality for any $f\in\K$.
\end{proof}

\section{Negative energies and coexistence of equilibria}\label{sec:HL}

By Theorem~\ref{thm:sharp} and $\Ebd<\Econst$ there are even densities with a smaller energy than the constant density. In this section we use this for the potential functional $I(\lambda,\cdot)$ of Horstmann and Lucia and for the equilibria with masses slightly below $8\pi$. As before $\K$ denotes the set of all even nonnegative densities of mass $8\pi$ with finite entropy. Let us recall that Theorem~\ref{thm:sharp} is a statement about densities, whereas the functional in \cite[(1.8)]{HL} depends on the potential. The connection is given by \eqref{eq:I}: The constant solution has $I(\lambda,0)=0$, and a density $f\in\K$ with a smaller energy than the constant density has a potential with $I(8\pi,Nf)<0$.
\begin{theorem}[Negative energies for even potentials]\label{thm:HL}
Let us consider the potential functional $I(\lambda,\cdot)$ on the even functions in $H^1(B)$ with mean value zero.
\begin{enumerate}[label=\textup{(\roman*)}]
\item $\displaystyle\inf I(8\pi,\cdot)=\Ebd-\Econst=-\pi(12-16\log2)<0$, and the infimum is not attained. This is also the infimum over the smooth functions which are invariant under $\mathsf D_2$.
\item There is $\lambda_0<8\pi$ such that for every $\lambda\in(\lambda_0,8\pi)$ the steady-state problem $-\Delta V=\lambda\big(e^V/\int_B e^V-1/\pi\big)$, $\partial_\nu V=0$, has a nontrivial solution which is invariant under $x\mapsto-x$.
\end{enumerate}
Thus the threshold for nontrivial solutions cannot be improved to $8\pi$ as it has been conjectured in \cite[Section~2]{HL}, and also the proposed extension of \cite[(2.9)]{HL} to $\lambda\le8\pi$ is not possible for $n=2$.
\end{theorem}

\begin{proof}
(i) Let $W\in H^1(B)$ be even with mean value zero and let $q_W=8\pi e^W/\int_Be^W$. As we have seen after \eqref{eq:I}, this density belongs to $\K$, and together with Theorem~\ref{thm:H0} we get
\[
 \Ebd<J(q_W)\le\E(q_W,W)=\Econst+I(8\pi,W) .
\]
Thus $I(8\pi,W)>\Ebd-\Econst$ holds for all these functions. On the other hand, by \eqref{eq:I} we have $I(8\pi,Nf)\le J(f)-\Econst$ for every $f\in\K$. If we take $f=f_\sigma$, then Lemma~\ref{lem:liouville}(iv) gives
\[
 \limsup_{\sigma\to0}I(8\pi,Nf_\sigma)\le\Ebd-\Econst=(40\pi\log2-12\pi)-24\pi\log2=-\pi(12-16\log2)<0 .
\]
The density $f_\sigma$ is smooth up to the boundary, and by elliptic regularity the same is true for $Nf_\sigma$. Furthermore, let $\mathsf r$ be one of the two reflections. Since $f_\sigma$ is invariant under $\mathsf r$, the function $(Nf_\sigma)\circ\mathsf r$ solves the same Neumann problem as $Nf_\sigma$ and has the mean value zero, too. By the uniqueness of this solution both functions are equal. Thus $Nf_\sigma$ is invariant under $\mathsf D_2$, and in particular it is even. This proves (i).
\newpar
(ii) \emph{Step 1: coercivity.} By (i) there is a smooth even function $V$ with mean value zero and $I(8\pi,V)<0$. Since $I(\lambda,V)$ depends continuously on $\lambda$, there is $\lambda_0<8\pi$ with $I(\lambda,V)<0$ for all $\lambda\in(\lambda_0,8\pi)$. Let us fix such a $\lambda$. For even $W\in H^1(B)$ with mean value zero the definition of the functional and \eqref{eq:even-potential-lower} give
\begin{equation}\label{eq:coercive-potential}
 I(\lambda,W)=\frac\lambda{8\pi}I(8\pi,W)+\frac12\Big(1-\frac\lambda{8\pi}\Big)\|\nabla W\|_2^2
 \ge \frac12\Big(1-\frac\lambda{8\pi}\Big)\|\nabla W\|_2^2-C ,
\end{equation}
where $C=C_B+8\pi\log8$. Because of $\lambda<8\pi$ the coefficient of the gradient is positive.
\newpar
\emph{Step 2: existence of a minimizer.} Let $(W_k)$ be a minimizing sequence for $I(\lambda,\cdot)$ among the even functions in $H^1(B)$ with mean value zero. By \eqref{eq:coercive-potential} the norms $\|\nabla W_k\|_2$ are bounded, and by Poincar\'e's inequality $(W_k)$ is bounded in $H^1(B)$. Therefore a subsequence converges weakly in $H^1(B)$, strongly in $L^2(B)$ and almost everywhere to a function $W$, which is also even and has the mean value zero. The Moser--Trudinger inequality \cite{Moser71,CY88} bounds $e^{W_k}$ in $L^2(B)$. Together with the convergence almost everywhere this gives $\int_Be^{W_k}\to\int_Be^W$. Since the Dirichlet integral is weakly lower semicontinuous, we get $I(\lambda,W)\le\liminf I(\lambda,W_k)$, i.e. $W$ is a minimizer. Because of $I(\lambda,W)\le I(\lambda,V)<0=I(\lambda,0)$ it is not constant.
\newpar
\emph{Step 3: the equation.} Since $W$ is a minimizer among the even functions, the derivative of $I(\lambda,\cdot)$ at $W$ vanishes in the direction of every even function $\phi\in H^1(B)$ with mean value zero, i.e.
\[
 \int_B\nabla W\cdot\nabla\phi-\lambda\,\frac{\int_Be^W\phi}{\int_Be^W}=0 .
\]
If $\phi$ is odd, then both integrals are equal to zero, since $W$ and $e^W$ are even. As each function is the sum of an even and an odd function, the equation holds for all $\phi\in H^1(B)$ with mean value zero, and $W$ is a weak solution of the Neumann problem \eqref{eq:stationary}. By the Moser--Trudinger inequality $e^W$ belongs to $L^p(B)$ for every finite $p$. Thus we have $W\in W^{2,p}(B)$, and therefore $W$ and $e^W$ are H\"older continuous on $\overline B$. By the Schauder estimates $W$ is smooth up to the boundary.
\newpar
\emph{The last assertions.} By \cite[Theorem~2.3]{HL} every nontrivial solution which is invariant under $x\mapsto-x$ has a mass larger than $64/\pi$, and it is conjectured there that this bound can be replaced by $8\pi$. By (ii) this is not possible. The inequality \cite[(2.9)]{HL} is formulated for the same functional $I$ as here. It says for $n=2$ that $I(\lambda,V)>0$ holds for all $\lambda<64/\pi$ and all even $V\ne0$ with mean value zero, and it is proposed there that this remains true for all $\lambda\le8\pi$. However, by (i) and Step~1 the functional takes negative values for $\lambda=8\pi$ and also for all masses slightly below $8\pi$.
\end{proof}

\begin{figure}[!t]
\centering
\includegraphics[width=\textwidth]{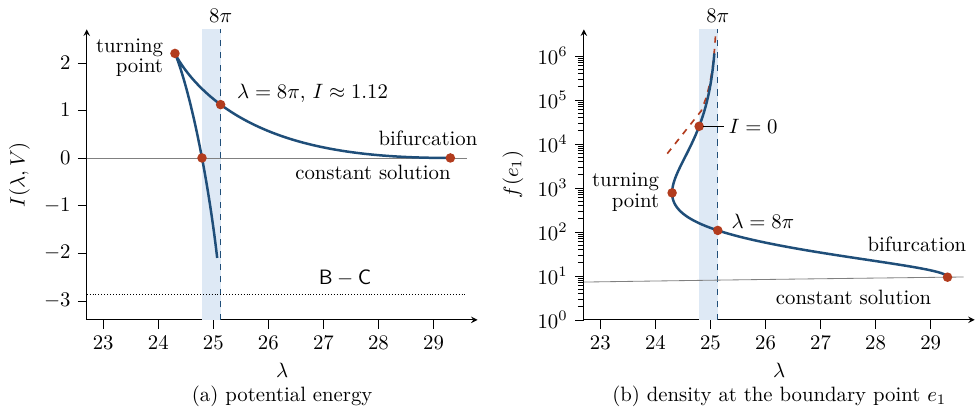}
\caption{The branch of nonconstant even equilibria described above, computed numerically. (a) The potential energy $I(\lambda,V)$. The dotted line is the infimum $\Ebd-\Econst$ of $I(8\pi,\cdot)$ from Theorem~\ref{thm:HL}(i). (b) The density $f=\lambda e^V/\int_Be^V$ at the boundary point $e_1=(1,0)$. The dashed curve is the leading term $\lambda=8\pi-8\pi\mu$ from Theorem~\ref{thm:bubble} with $\mu=(8/f(e_1))^{1/2}$. In the shaded region the two parts of the branch have energies of different sign (compare Corollary~\ref{cor:three}).}
\label{fig:branch}
\end{figure}

Let us now consider the infimum of all masses for which there is a nonconstant even solution, i.e.
\[
\lambda_{\mathrm{nt}}:=\inf\{\lambda>0:\text{\eqref{eq:stationary} has a nonconstant even solution}\}.
\]
The lower bound $64/\pi$ from \cite[Theorem~2.3]{HL} and the existence result which we have just proved give $64/\pi\le\lambda_{\mathrm{nt}}<8\pi$. The exact value is not known (as far as we know).
\newpar
\emph{A numerical observation.} The following computation is not used in any proof, and we do not give rigorous error bounds for it. Let us consider the solutions which are symmetric with respect to both coordinate axes. We followed the branch which leaves the constant solution at $\lambda=\pi\Lambda\approx29.306$, where $\Lambda\approx9.3284$ denotes the first positive Neumann eigenvalue in this symmetry class, with help of a continuation method and high-order finite elements (see Figure~\ref{fig:branch}). The script (in Python with NumPy and SciPy) is available from the author on request. Along this branch the mass decreases and passes $8\pi\approx25.133$, where $I(8\pi,V)\approx1.120$. The branch turns at $\lambda\approx24.303$. This value agrees to six decimal places on three different meshes. After the turning point the mass increases again and the solutions concentrate at two opposite boundary points. The energy $I(\lambda,V)$ becomes negative at $\lambda\approx24.794$. The computation ends at $\lambda\approx25.070$, where the density at these two points is larger than $10^6$. For this last solution the quotient of $8\pi-\lambda$ and the leading term $8\pi\mu$ in Theorem~\ref{thm:bubble} is about $0.94$, and it increases along this part of the branch. Thus the computation indicates that $\lambda_{\mathrm{nt}}$ is not larger than $24.304$. Furthermore, the only solution of mass $8\pi$ found on this branch has a larger energy than the constant solution. This fits to the nonattainment of the critical infimum in Theorem~\ref{thm:H0}. However, the computation does not exclude other solutions of mass $8\pi$.

\subsection{The third equilibrium}
For $0<\lambda\le8\pi$ the constant state is a strict local minimum of $I(\lambda,\cdot)$ among the even functions with mean value zero. Every path from it to a potential with negative energy has to cross a sphere on which the energy is positive. Therefore we can apply the famous Mountain Pass Theorem, and the bound for subcritical masses gives the required compactness. In this way the inequality $\Ebd<\Econst$ leads to a second nonconstant equilibrium.

\begin{corollary}[Three equilibria below the critical mass]\label{cor:three}
There is $\lambda_*<8\pi$ such that for each $\lambda\in(\lambda_*,8\pi)$ equation \eqref{eq:stationary} has at least three different smooth solutions with mean value zero which are invariant under the reflections across both coordinate axes. They can be chosen such that
\[
V_0=0,\qquad I(\lambda,V_-)<0,\qquad I(\lambda,V_+)>0.
\]
The constant solution is a strict local minimizer among all even functions with mean value zero. The subscripts of $V_-$ and $V_+$ refer to the signs of their energies. The potential $V_-$ minimizes $I$ among the functions which are invariant under both reflections, and $V_+$ is a mountain pass solution in this class.
\end{corollary}

\begin{proof}
Let $\mathcal X$ be the space of all $V\in H^1(B)$ with mean value zero which are invariant under both reflections, with the norm $\|V\|_{\mathcal X}=\|\nabla V\|_2$. By Theorem~\ref{thm:HL}(i) there is a smooth $W\in \mathcal X$ with $I(8\pi,W)<0$. By continuity there is $\lambda_*<8\pi$ with $I(\lambda,W)<0$ for $\lambda\in(\lambda_*,8\pi)$. Let us fix such a $\lambda$. First we show that zero is a strict local minimizer, then we prove the compactness which is needed for the Mountain Pass Theorem, and at the end we get the two nonconstant solutions.
\newpar
\emph{Step 1: the first eigenvalue for even functions.} By separation of variables the Neumann eigenfunctions of the disc are products of a function of $r$ and of $\cos n\theta$ or $\sin n\theta$, and such a function is even if and only if $n$ is even. We show that the first positive Neumann eigenvalue $\Lambda$ for even functions belongs to the angular mode $n=2$. It is the square of the first positive zero of $\mathrm J_2'$, where $\mathrm J_2$ denotes the Bessel function of the first kind of order two, and $\Lambda\approx9.3284$. The first positive eigenvalue for radial functions ($n=0$) is the square of the first positive zero of $\mathrm J_1$, i.e. about $14.68$. The eigenvalues for the modes $n\ge4$ are larger than $\Lambda$, since the radial Rayleigh quotient
\[
 \frac{\int_0^1(ry'^2+n^2y^2/r)\dd r}{\int_0^1ry^2\dd r}
\]
increases with $n$. In the following we only need that $\Lambda>8$. To see this without numerical values, let $y(r)=\mathrm J_2(\sqrt\Lambda\,r)$. This function is positive and strictly increasing on $(0,1)$, since $\sqrt\Lambda$ is the first positive zero of $\mathrm J_2'$, and it satisfies
\[
 (ry')'+\Big(\Lambda r-\frac4r\Big)y=0,\qquad y'(1)=0 .
\]
We multiply this equation by $r^2$ and integrate from zero to one. Integrating by parts twice we get
\[
 \int_0^1r^2(ry')'\dd r=-2\int_0^1r^2y'\dd r=-2y(1)+4\int_0^1ry\dd r .
\]
The last integral cancels with the term which comes from $-4y/r$, and therefore
\[
 \Lambda\int_0^1r^3y(r)\dd r=2y(1).
\]
Because of $y(r)<y(1)$ for $r<1$ the integral is smaller than $y(1)/4$, and thus $\Lambda>8$.
\newpar
\emph{Step 2: a local minimum at zero.} Let $V\in H^1(B)$ be even with mean value zero and $\|\nabla V\|_2\le1$. We use $|e^t-1-t-t^2/2|\le|t|^3e^{|t|}$. By H\"older's inequality, the Sobolev inequality and the Moser--Trudinger inequality we have $\int_B|V|^3e^{|V|}\le\|V\|_6^3\,\|e^{|V|}\|_2\le C\|\nabla V\|_2^3$. Since $\int_BV=0$, this gives
\[
 \frac1\pi\int_Be^V=1+\frac1{2\pi}\int_BV^2+O(\|\nabla V\|_2^3) .
\]
Now we take the logarithm, where the quadratic terms in $\log(1+t)=t+O(t^2)$ are of order $\|\nabla V\|_2^4$. Furthermore, we have $\|V\|_2^2\le\Lambda^{-1}\|\nabla V\|_2^2$ by the definition of $\Lambda$. Therefore
\[
I(\lambda,V)=\frac12\|\nabla V\|_2^2-\frac\lambda{2\pi}\|V\|_2^2
+O(\|\nabla V\|_2^3)\ge\frac12\Big(1-\frac\lambda{\pi\Lambda}\Big)\|\nabla V\|_2^2-C\|\nabla V\|_2^3 .
\]
Since $\lambda/(\pi\Lambda)\le8/\Lambda<1$ holds for all $\lambda\le8\pi$, the right-hand side is positive if $\|\nabla V\|_2$ is positive and small. Because of $I(\lambda,0)=0$ this shows that zero is a strict local minimizer among all even functions. Furthermore, there are $0<r<\|W\|_{\mathcal X}$ and $a>0$ with $I(\lambda,V)\ge a$ for all $V\in \mathcal X$ with $\|V\|_{\mathcal X}=r$.
\newpar
\emph{Step 3: compactness.} By the Moser--Trudinger inequality the functional is of class $C^1$ on $\mathcal X$, and its derivative is given by
\[
 I'(\lambda,V)\phi=\int_B\nabla V\cdot\nabla\phi-\lambda\,\frac{\int_Be^V\phi}{\int_Be^V}\qquad(\phi\in \mathcal X).
\]
Let $(V_k)$ be a sequence in $\mathcal X$ with bounded energy and $I'(\lambda,V_k)\to0$. By \eqref{eq:coercive-potential} it is bounded in $H^1(B)$, so a subsequence converges weakly to some $V\in \mathcal X$ and strongly in $L^2(B)$. The Moser--Trudinger inequality bounds $e^{V_k}$ in $L^2(B)$, and by Jensen's inequality we have $\int_Be^{V_k}\ge\pi$. Now we test $I'(\lambda,V_k)$ with the bounded sequence $V_k-V$. Then the second term tends to zero, since $V_k\to V$ in $L^2(B)$, and we get $\int_B\nabla V_k\cdot\nabla(V_k-V)\to0$. By the weak convergence we also have $\int_B\nabla V\cdot\nabla(V_k-V)\to0$. If we subtract both relations, we see that $\|\nabla(V_k-V)\|_2\to0$, i.e. $V_k\to V$ strongly in $\mathcal X$. This shows that the Palais--Smale condition is satisfied.
\newpar
\emph{Step 4: the two nonconstant solutions.} As in Step~2 of the proof of Theorem~\ref{thm:HL}(ii) the functional has a global minimizer $V_-\in \mathcal X$, since $\mathcal X$ is closed under weak convergence, and we have $I(\lambda,V_-)\le I(\lambda,W)<0$. By Step~2 every path in $\mathcal X$ from $0$ to $W$ has to cross the sphere $\|V\|_{\mathcal X}=r$, on which the energy is at least $a$, whereas the energy at both endpoints is at most zero. Thus the Mountain Pass Theorem \cite{AR73} gives a critical point $V_+\in \mathcal X$ with $I(\lambda,V_+)\ge a>0$. The three functions $0$, $V_-$ and $V_+$ are different, since their energies are different.
\newpar
It remains to show that $V_-$ and $V_+$ solve \eqref{eq:stationary}. Let $V$ be one of these functions and let $\phi\in H^1(B)$ have the mean value zero. The mean value $\bar\phi$ of the four functions $\phi\circ\mathsf r$, $\mathsf r\in\mathsf D_2$, belongs to $\mathcal X$. Since $V$ is invariant under $\mathsf D_2$, the derivative of $I(\lambda,\cdot)$ at $V$ has the same value for $\phi$ and for $\bar\phi$, and for $\bar\phi$ it is equal to zero. Thus $V$ is a critical point among all functions with mean value zero, i.e. a weak solution of \eqref{eq:stationary}, and as in the proof of Theorem~\ref{thm:HL} it is smooth up to the boundary.
\end{proof}

\section{The compactness alternative}\label{sec:compact}

Now we come to the critical mass itself. Let us first explain the difference to the previous section. In the proof of Theorem~\ref{thm:HL}(ii) we have found a minimizer for masses slightly below $8\pi$ (and in Theorem~\ref{thm:limit} we will see that there is a minimizer for each mass $0<\lambda<8\pi$). The reason was that for $\lambda<8\pi$ the energy controls the gradient of the potential by \eqref{eq:coercive-potential}. Thus every minimizing sequence is bounded in $H^1(B)$, and a subsequence converges weakly to a minimizer. For $\lambda=8\pi$, however, the coefficient of the gradient in \eqref{eq:coercive-potential} is equal to zero. The energy is still bounded from below, but the gradients in a minimizing sequence can tend to infinity.
\newpar
By Theorem~\ref{thm:HL}(i) the infimum of $I(8\pi,\cdot)$ is not attained. Thus the gradients have to tend to infinity along every minimizing sequence, since otherwise we would get a minimizer as in Step~2 of the proof of Theorem~\ref{thm:HL}(ii). The only possible reason for this is a concentration of the corresponding densities, and we already know how much energy this needs.
\newpar
Let us recall that $\Emin_{\mathrm c}=\inf_{f\in\K}J(f)$ denotes the infimum of the energy for the fixed mass $8\pi$. By Theorem~\ref{thm:H0} we have $\Emin_{\mathrm c}=\Ebd$. For $g\in\K$ and $\Theta>0$ the density $\Theta g$ has the mass $8\pi\Theta$, and its energy is given by
\begin{equation}\label{eq:scaling}
J_{8\pi\Theta}(\Theta g)=\Theta(1-\Theta)\int_B g\log g+\Theta^2J(g)+8\pi\Theta\log\Theta .
\end{equation}
By Jensen's inequality we have $\int_Bg\log g\ge8\pi\log8$ for each $g\in\K$. The following lemma is used below at the critical mass as well as for masses increasing to it. It shows that for even densities with bounded energies the two configurations from Section~\ref{sec:lower} are the only ways to lose compactness.

\begin{lemma}[Compactness]\label{lem:compact}
Let $g_k\in\K$ with $\sup_kJ(g_k)<\infty$. Then for a subsequence exactly one of the following cases occurs.
\begin{enumerate}[label=\textup{(\roman*)}]
\item The integrals $\int_B(g_k\log g_k)_+$ are bounded, $g_k\rightharpoonup g$ weakly in $L^1(B)$ with some $g\in\K$, $\langle g_k,Ng_k\rangle\to\langle g,Ng\rangle$ and $J(g)\le\liminf J(g_k)$.
\item $g_k\rightharpoonup8\pi\delta_0$, and $\liminf J(g_k)\ge\Eint$.
\item $g_k\rightharpoonup4\pi(\delta_p+\delta_{-p})$ for some $p\in\partial B$, and $\liminf J(g_k)\ge\Ebd$.
\end{enumerate}
If the integrals $\int_B(g_k\log g_k)_+$ are bounded, then \textup{(i)} holds for a subsequence.
\end{lemma}

\begin{proof}
Let us first explain the structure of the proof. A subsequence of $(g_k)$ converges weakly to a measure $\Gamma$. If the whole mass of $\Gamma$ lies at the center or at two opposite boundary points, we have (ii) or (iii). Otherwise each point of $\overline B$ carries less than its critical mass. In this case we show that the bound for the energy excludes all points of positive mass (Step~1), that the entropies are bounded (Step~2), and that this implies (i) (Step~3).
\newpar
\emph{The three cases.} Since the masses are fixed, we can choose a subsequence with $g_k\rightharpoonup\Gamma$ in $\mathcal M(\overline B)$. The measure $\Gamma$ is even and has the mass $8\pi$. If $\Gamma(\{0\})=8\pi$, then $\Gamma=8\pi\delta_0$, and (ii) holds by Lemma~\ref{lem:int}. If $\Gamma(\{p\})\ge4\pi$ for some $p\in\partial B$, then we also have $\Gamma(\{-p\})\ge4\pi$, since $\Gamma$ is even. Because of the total mass $8\pi$ this means that $\Gamma=4\pi(\delta_p+\delta_{-p})$, and (iii) holds by Lemma~\ref{lem:bd}. Let us put $m_*=8\pi$ for points of $B$ and $m_*=4\pi$ for points of $\partial B$. In the remaining cases we have $\Gamma(\{x_0\})<m_*$ for all $x_0\in\overline B$, since for $x_0\in B\setminus\{0\}$ the point $-x_0$ has the same mass, so that $\Gamma(\{x_0\})\le4\pi$. In these cases we will show that (i) holds. The limits in (i), (ii) and (iii) are different, since a density in $L^1(B)$ has no point masses. Thus exactly one of the three cases occurs for the chosen subsequence.
\newpar
\emph{Step 1: there are no points of positive mass.} First we need a lower bound for the energy of the density which remains after the cutting. Let $g\ge0$ be even with the mass $8\pi\Theta$, $0<\Theta\le1$. If we apply \eqref{eq:scaling} to $g/\Theta\in\K$, then Jensen's inequality and \eqref{eq:even-lower} give
\begin{equation}\label{eq:remainder}
 J_{8\pi\Theta}(g)\ge8\pi\Theta(1-\Theta)\log8-\Theta^2C_B+8\pi\Theta\log\Theta\ge-C
\end{equation}
uniformly in $\Theta$. Let us suppose that $a=\Gamma(\{x_0\})>0$, and let $a<b<m_*$. Since the masses $\Gamma(\overline{B_r(x_0)})$ tend to $a$ as $r\downarrow0$, we can choose $r<1/4$ so small that $\int_{B\cap B_r(x_0)}g_k\le b$ holds for all large $k$. Furthermore, let $r<(1-|x_0|)/2$ if $x_0\in B$, and let the closed discs with radius $r$ around $\pm x_0$ be disjoint if $x_0\ne0$. With Lemma~\ref{lem:cut} and $\delta=r/8$ we cut $g_k$ at a radius $s_k\in[r/2,r]$ around $x_0$, and we set $g_{1,k}=g_k\mathbf 1_{B_{s_k}(x_0)}$.
\newpar
Let us first consider the case $x_0\ne0$. Since $g_k$ is even, we can use the same radius at $-x_0$, and we set $g_{2,k}=g_k\mathbf 1_{B_{s_k}(-x_0)}$ and $g_{3,k}=g_k-g_{1,k}-g_{2,k}$. Then we have
\[
 J(g_k)=\sum_{i=1}^3J_{m_i}(g_{i,k})-\langle g_{1,k},Ng_{2,k}\rangle-\langle g_{1,k},Ng_{3,k}\rangle-\langle g_{2,k},Ng_{3,k}\rangle ,
\]
where $m_i$ is the mass of $g_{i,k}$. These terms are estimated as follows:
\begin{enumerate}[label=\textup{(\alph*)}]
\item \emph{The self-energy of $g_{1,k}$ and $g_{2,k}$.} We apply Lemma~\ref{lem:self}(ii) with $\kappa=1$ for $x_0\in B$ and with $\kappa=2$ for $x_0\in\partial B$. In both cases we have $\kappa m_1/(8\pi)=m_1/m_*\le b/m_*<1$. The negative part of $s\log s$ is at most $1/e$, so that the integral of $g_{1,k}\log g_{1,k}$ differs from the integral of its positive part at most by $\pi/e$. Therefore we get
\[
 J_{m_1}(g_{1,k})\ge\Big(1-\frac b{m_*}\Big)\int_B(g_{1,k}\log g_{1,k})_+-C .
\]
By evenness the self-energy of $g_{2,k}$ has the same value, and in particular it is bounded from below.
\item \emph{The energy of $g_{3,k}$.} This density is even, and its energy is bounded from below by \eqref{eq:remainder}. (If $g_{3,k}=0$, its energy is equal to zero.)
\item \emph{The interactions.} Since $r$ and $\delta$ are fixed and all masses are at most $8\pi$, the interactions of $g_{3,k}$ with $g_{1,k}$ and $g_{2,k}$ are bounded from above by \eqref{eq:cut}. The supports of $g_{1,k}$ and $g_{2,k}$ have a positive distance which does not depend on $k$. Thus $N$ is bounded on the product of these sets, and the interaction of the two densities is bounded, too.
\end{enumerate}
For $x_0=0$ there is only one peak. We write $g_k=g_{1,k}+g_{3,k}$, where both densities are even, and use (a) with $\kappa=1$ and $m_*=8\pi$, (b) and (c) in the same way. In both cases we get
\begin{equation}\label{eq:atom-entropy}
 J(g_k)\ge\Big(1-\frac b{m_*}\Big)\int_B(g_{1,k}\log g_{1,k})_+-C .
\end{equation}
Since $J(g_k)$ is bounded from above, the integrals on the right-hand side are bounded. On the other hand, let $0<h<r/2$. Then for all large $k$ the density $g_k$ has at least the mass $a/2$ in the set $P_h=B\cap B_h(x_0)$, where it is equal to $g_{1,k}$. The area of $P_h$ is at most $\pi h^2$. Thus by Jensen's inequality for the convex function $s\mapsto(s\log s)_+$, which is increasing, we have
\[
 \int_B(g_{1,k}\log g_{1,k})_+\ \ge\ \int_{P_h}(g_k\log g_k)_+\ \ge\ \frac a2\log\frac a{2\pi h^2}
\]
if $h$ is so small that the logarithm is positive. The right-hand side tends to infinity as $h\downarrow0$, which is a contradiction. Therefore $\Gamma$ has no points of positive mass.
\newpar
\emph{Step 2: a bound for the entropy.} First we show that $\sup_x\Gamma(\overline{B_{4r}(x)})\to0$ as $r\downarrow0$. Otherwise there would be $c>0$, $r_n\downarrow0$ and points $x_n\in\overline B$ with $\Gamma(\overline{B_{4r_n}(x_n)})\ge c$. For a subsequence we have $x_n\to x$, and then each disc around $x$ has at least the mass $c$. This gives $\Gamma(\{x\})\ge c$, which contradicts Step~1.
\newpar
Let $0<r<1/8$. We consider the discs of radius $r$ whose centers are the points of the lattice $r\mathbb Z^2$. They cover the plane, and each point lies in at most $c_0=25$ of the discs with the same centers and the radius $2r$. Let $P_j$ be the finitely many nonempty intersections of these larger discs with $B$. If $|x-y|<r$, then both points lie in one of the sets $P_j$, since $x$ lies in one of the discs of radius $r$. Now let $f$ be a nonnegative density of mass $8\pi$ and finite entropy, let $b_j=\int_{P_j}f$, and let us assume that $b=\max_jb_j<1$. We want to estimate the interaction of all pairs with $|x-y|<r$. By \eqref{eq:Nbounds} we have $|N(x,y)|\le\frac1\pi\log\frac1{|x-y|}+C$ for $|x-y|<1$, and because of $\diam P_j\le4r<1$ this holds for all points $x\ne y$ in $P_j$. If we apply \eqref{eq:HLSsolved} to the restriction of $f$ to $P_j$, we therefore get
\[
 \iint_{P_j\times P_j} f(x)|N(x,y)|f(y)\dd x\dd y
 \le C b_j\int_{P_j}(f\log f)_++C b_j^2(1+|\log b_j|),
\]
where the last term also contains $\CHLS(b_j)=b_j(1+\log\pi-\log b_j)$. Now we sum over $j$. In the first term we have $b_j\le b$, and each point is counted at most $c_0$ times. In the second term we use that $s(1+|\log s|)$ is increasing on $(0,1)$ and that $\sum_jb_j\le8\pi c_0$. This leads to
\begin{equation}\label{eq:neardiag}
 \iint_{|x-y|<r}f(x)|N(x,y)|f(y)\dd x\dd y
 \le C b\int_B(f\log f)_++C b(1+|\log b|),
\end{equation}
where $C$ does not depend on $r$. For $|x-y|\ge r$ the kernel is bounded by a constant $C_r$ which depends on $r$.
\newpar
Let $0<\eta<1$ be given. We choose $r$ so small that $\sup_x\Gamma(\overline{B_{4r}(x)})<\eta$. Each of the finitely many sets $\overline{P_j}$ is contained in a disc $\overline{B_{4r}(x)}$ with $x\in\overline B$, and thus the limit superior of $\int_{P_j}g_k$ is at most $\Gamma(\overline{P_j})<\eta$. Therefore we have $b\le\eta$ for $f=g_k$ and all large $k$, and \eqref{eq:neardiag} gives
\[
 J(g_k)\ge \int_Bg_k\log g_k-\frac12\iint_{B\times B}g_k(x)|N(x,y)|g_k(y)\dd x\dd y\ge(1-C\eta)\int_B(g_k\log g_k)_+-C_{r,\eta} .
\]
If we choose $\eta$ with $C\eta<1/2$, then the upper bound for $J(g_k)$ shows that the integrals $\int_B(g_k\log g_k)_+$ are bounded.
\newpar
\emph{Step 3: bounded entropy implies (i).} Now let $\int_B(g_k\log g_k)_+\le L$ for all $k$. For $K>1$ the integral of $g_k$ over the set $\{g_k>K\}$ is at most $L/\log K$. Thus the densities $g_k$ are uniformly integrable, and by the Dunford--Pettis theorem a subsequence converges weakly in $L^1(B)$ to an even nonnegative density $g$ of mass $8\pi$. By convexity the entropy is weakly lower semicontinuous, i.e. $\int_Bg\log g\le\liminf\int_Bg_k\log g_k$, and in particular $g\in\K$.
\newpar
It remains to show that the interactions converge. Because of the uniform integrability the masses of $g$ and of all $g_k$ in discs of radius $2r$ are at most $b(r)$ with $b(r)\to0$ as $r\downarrow0$. Therefore \eqref{eq:neardiag} shows that the interaction within the distance $r$ is at most $Cb(r)(L+1)+Cb(r)(1+|\log b(r)|)$ for all these densities, and this tends to zero as $r\downarrow0$. We choose a smooth function $0\le\chi_r\le1$ of $|x-y|$ which vanishes for $|x-y|\le r/2$ and is equal to one for $|x-y|\ge r$. Since $q(x,y)$ only vanishes for $x=y\in\partial B$, the kernel $\chi_rN$ is continuous on $\overline B\times\overline B$. The measures $g_k(x)g_k(y)\dd x\dd y$ converge weakly to $g(x)g(y)\dd x\dd y$, and thus the interaction with the kernel $\chi_rN$ converges for fixed $r$. Letting $r\downarrow0$ we get $\langle g_k,Ng_k\rangle\to\langle g,Ng\rangle$, and together with the lower semicontinuity of the entropy this gives $J(g)\le\liminf J(g_k)$. In this step we have only used that the integrals $\int_B(g_k\log g_k)_+$ are bounded. Thus the last assertion of the lemma is proved, too.
\end{proof}

If we compare the three cases with Theorem~\ref{thm:H0} and the inequality $\Ebd<\Eint$, we get the following result on the minimizing sequences.

\begin{theorem}[Minimizing sequences at the critical mass]\label{thm:C}
Let $g_k\in\K$ and $J(g_k)\to\Ebd$. Then $\int_B g_k\log g_k\to\infty$ and, after passage to a subsequence,
\[
 g_k\dd x\rightharpoonup4\pi(\delta_p+\delta_{-p})\qquad\text{for some }p\in\partial B .
\]
Every weak limit has this form, and every such measure occurs as the limit of a minimizing sequence.
\end{theorem}
\begin{proof}
Apply Lemma~\ref{lem:compact} to an arbitrary subsequence. In case~(i) we would have $J(g)\le\Ebd$ for a density $g\in\K$, contrary to Theorem~\ref{thm:H0}. Case~(ii) is excluded by $\Eint>\Ebd$. This leaves precisely case~(iii). If the entropies did not tend to infinity, a subsequence would have bounded entropies. Since $z\log z\ge-1/e$, the last assertion of Lemma~\ref{lem:compact} would then give case~(i) along a further subsequence. Conversely, rotating the family $f_\sigma$ of Lemma~\ref{lem:liouville} gives the required sequence for any $p\in\partial B$.
\end{proof}

If $(W_k)$ is a minimizing sequence for $I(8\pi,\cdot)$, then the Gibbs densities $q_{W_k}=8\pi e^{W_k}/\int_B e^{W_k}$ satisfy $\Ebd<J(q_{W_k})\le\Econst+I(8\pi,W_k)\to\Ebd$. The theorem therefore describes their limiting measures as well.
\newpar
In Proposition~4.9(c) of \cite{HL} it is stated that for $n=2$ the potential functional $I(\lambda,\cdot)$ has a minimizer also for $\lambda=8\pi$. As we have seen after \eqref{eq:I}, this would mean that $J$ has a minimizer on $\K$, too, and this contradicts Theorem~\ref{thm:H0}. Thus the endpoint has to be excluded there, i.e. the condition $\lambda\le8\pi$ has to be replaced by $\lambda<8\pi$. This is in accordance with the introduction of \cite{HL}, where the existence is stated for each $\lambda<8\pi$, and for $\lambda=8\pi$ only in the case $n\ge3$ (see \cite[(2.8)]{HL} and the remarks after it). For masses below $8\pi$ the coercivity estimates which are used there give the required compactness. At the mass $8\pi$, however, the coefficient of the gradient in these estimates vanishes (compare \eqref{eq:coercive-potential}).
\newpar
The other assertions of \cite[Proposition~4.9]{HL} remain true. For $n\ge3$ the function $V=0$ is the unique minimizer also for $\lambda=8\pi$: If we let $\lambda\uparrow8\pi$ in the inequality $I(\lambda,V)\ge0$, we get $I(8\pi,V)\ge0=I(8\pi,0)$, and the uniqueness follows from \cite[Theorem~2.3]{HL}, which includes the mass $8\pi$ in this case. For $n=2$ the uniqueness is only stated for $\lambda\le64/\pi$, and we have $64/\pi<8\pi$.
\newpar
Furthermore, Proposition~4.7(c) of \cite{WWY19} contains the corresponding statement for positive degradation. In this case the coefficient of the gradient vanishes at the mass $8\pi$, too, and therefore an additional argument is needed. Since this concerns a different functional, Theorem~\ref{thm:H0} does not decide whether or not a minimizer exists there.

\section{The limit \texorpdfstring{$\lambda\uparrow8\pi$}{lambda tends to 8 pi}}\label{sec:limit}

For $0<\lambda\le8\pi$ let $\Emin(\lambda)$ be the infimum of $J_\lambda$ over
even nonnegative densities of mass $\lambda$ and finite entropy.
Thus we have $\Emin(8\pi)=\Emin_{\mathrm c}=\Ebd$. Below the critical mass there is always a minimizer, and one could try to get a minimizer at the mass $8\pi$ as a limit for $\lambda\uparrow8\pi$. The following theorem shows that this is not possible, since the densities concentrate at two opposite boundary points.

\begin{theorem}[Limits of near-minimizers as $\lambda\uparrow8\pi$]\label{thm:limit}
For $0<\lambda<8\pi$ the infimum $\Emin(\lambda)$ is attained, its minimizers are even steady states, and $\Emin(\lambda)\to \Emin_{\mathrm c}=\Ebd$ as $\lambda\uparrow8\pi$. Let $\lambda_k\uparrow8\pi$ and let $f_k$ be even densities of mass $\lambda_k$ with $J_{\lambda_k}(f_k)-\Emin(\lambda_k)\to0$. Then for a subsequence we have
\[
 f_k\rightharpoonup4\pi(\delta_p+\delta_{-p})\qquad\text{for some }p\in\partial B.
\]
Every weak limit is such an antipodal pair, where the diameter may depend on the subsequence.
\end{theorem}

\begin{proof}
\emph{Existence for $\lambda<8\pi$.} Let us write $\lambda=8\pi\Theta$ with $\Theta<1$. Each even density of mass $\lambda$ and finite entropy has the form $\Theta g$ with $g\in\K$. By \eqref{eq:scaling} and $J\ge \Emin_{\mathrm c}$ we have
\[
J_\lambda(\Theta g)\ \ge\ \Theta(1-\Theta)\int_B g\log g +\Theta^2\Emin_{\mathrm c}+\lambda\log\Theta\qquad(g\in\K).
\]
Because of $\Theta(1-\Theta)>0$ this shows that $\Emin(\lambda)$ is finite and that for a minimizing sequence $\Theta g_k$ the integrals $\int_B(g_k\log g_k)_+$ are bounded. Since $\langle g_k,Ng_k\rangle=\|\nabla Ng_k\|_2^2\ge0$, the energies $J(g_k)$ are bounded from above, too. Therefore we can use the last assertion of Lemma~\ref{lem:compact}, and we get a subsequence with $g_k\rightharpoonup g\in\K$ and convergence of the interactions. Since the entropy is weakly lower semicontinuous, we have $J_\lambda(\Theta g)\le\liminf J_\lambda(\Theta g_k)=\Emin(\lambda)$, i.e. $\Theta g$ is a minimizer.
\newpar
\emph{Each minimizer is a steady state.} Let $f$ be any minimizer of mass $\lambda$ and put $V=Nf$. This is an even function in $H^1(B)$, and by the Moser--Trudinger inequality we have $e^{V}\in L^p(B)$ for every finite $p$. We compare $f$ with the Gibbs density
\[
 q=\frac{\lambda e^{V}}{\int_B e^{V}} .
\]
It is even and has the mass $\lambda$. Since $\log q-V$ is constant and $qV$ is integrable, it also has finite entropy. For the comparison we use the energy $\E(\cdot,V)$ with the fixed potential $V$. The term with the gradient of $V$ is the same in both energies, so that it cancels in their difference. Since $f$ and $q$ have the same mass and $\log q-V$ is constant, we have
\[
 \int_Bq(\log q-V)=\int_Bf(\log q-V)
\]
and therefore
\[
 \E(f,V)-\E(q,V)=\int_Bf(\log f-V)-\int_Bq(\log q-V)=\int_B f\log\frac{f}{q}\ \ge\ 0
\]
by Gibbs' inequality, where equality holds if and only if $f=q$. Together with \eqref{eq:EJ}, which holds in the same way for the mass $\lambda$, this gives
\begin{equation}\label{eq:gibbs}
 \Emin(\lambda)\le J_\lambda(q)\le\E(q,V)\le\E(f,V)=J_\lambda(f)=\Emin(\lambda).
\end{equation}
Therefore we have equality everywhere, and thus $f=q$. This means that $f=\lambda e^{V}/\int_Be^{V}$ is positive, and since $V=Nf$ the potential $V$ solves \eqref{eq:stationary}. As in the proof of Theorem~\ref{thm:HL} it is smooth on $\overline B$, and the same is true for $f$.
\newpar
\emph{Limit of the infima.} As in the first part of the proof we write $\lambda=8\pi\Theta$ with $\Theta<1$, so that $\lambda\uparrow8\pi$ means $\Theta\uparrow1$. Since each even density of mass $\lambda$ and finite entropy has the form $\Theta g$ with $g\in\K$, we can take the infimum over $g\in\K$ in \eqref{eq:scaling}. Here we use $J(g)\ge\Emin_{\mathrm c}$ and Jensen's inequality in the form $\int_Bg\log g\ge8\pi\log8$. This gives
\[
 \Emin(8\pi\Theta)
 \ge 8\pi\Theta(1-\Theta)\log8+\Theta^2\Emin_{\mathrm c}+8\pi\Theta\log\Theta\longrightarrow \Emin_{\mathrm c}\qquad(\Theta\uparrow1).
\]
For the upper bound we choose for given $\eta>0$ a density $h\in\K$ with $J(h)\le \Emin_{\mathrm c}+\eta$. For this fixed density \eqref{eq:scaling} gives $J_{8\pi\Theta}(\Theta h)\to J(h)$ as $\Theta\uparrow1$. Thus we have $\limsup \Emin(8\pi\Theta)\le J(h)\le \Emin_{\mathrm c}+\eta$ for every $\eta>0$, and both estimates together show that $\Emin(\lambda)\to \Emin_{\mathrm c}$ as $\lambda\uparrow8\pi$.
\newpar
\emph{Near-minimizers.} Let $\Theta_k=\lambda_k/(8\pi)$ and $g_k=f_k/\Theta_k\in\K$. If we solve \eqref{eq:scaling} for $J(g_k)$ and use Jensen's inequality again, we get
\[
\Emin_{\mathrm c}\le J(g_k)\le\frac{J_{\lambda_k}(f_k)-8\pi\Theta_k(1-\Theta_k)\log8-\lambda_k\log\Theta_k}{\Theta_k^2}\ \longrightarrow\ \Emin_{\mathrm c} ,
\]
since $J_{\lambda_k}(f_k)=\Emin(\lambda_k)+o(1)\to \Emin_{\mathrm c}$ and $\Theta_k\to1$. This shows that $(g_k)$ is a minimizing sequence for $J$ on $\K$, and we can apply Theorem~\ref{thm:C}. Because of $\|f_k-g_k\|_1=8\pi(1-\Theta_k)\to0$ the densities $f_k$ and $g_k$ have the same limits, and this proves the assertion.
\end{proof}

The corresponding minimization problem for the potential can be described at the same time. Let $i(\lambda)$ be the infimum of $I(\lambda,\cdot)$ over even potentials in $H^1(B)$ with mean value zero. Repeating \eqref{eq:EJ} and \eqref{eq:I} with mass $\lambda$, we get
\begin{equation}\label{eq:potential-min}
 \Emin(\lambda)=i(\lambda)+\lambda\log(\lambda/\pi),\qquad 0<\lambda\le8\pi .
\end{equation}
Indeed, for each admissible density $f$ we have $J_\lambda(f)\ge\lambda\log(\lambda/\pi)+I(\lambda,Nf)$. For each admissible potential $V$ the choice $q_V=\lambda e^V/\int_B e^V$ gives the reverse comparison $J_\lambda(q_V)\le\lambda\log(\lambda/\pi)+I(\lambda,V)$. Equality in \eqref{eq:gibbs} and the equality case of \eqref{eq:EJ} show that for $0<\lambda<8\pi$ the maps $f\mapsto Nf$ and $V\mapsto q_V$ are inverse to each other on the sets of minimizers.
\newpar
Let us remark that the theorem concerns the variational problem. To get a similar conclusion for general solutions of the evolution equation, one would have to control the time dependent densities.

\section{The classical logarithmic HLS deficit}\label{sec:H0prime}
In \eqref{eq:Ddecomp} we have written $J(f)-\Ebd$ as the sum of the logarithmic HLS deficit $D(f)$ and a weighted integral of $f$. By Theorem~\ref{thm:H0} this sum is always positive, although the weighted integral can be negative. Now we want to determine all densities for which this deficit vanishes.

\begin{theorem}\label{thm:singOnofri}
For every even density $f\ge0$ on $B$ with $\int_B f=8\pi$ and $f\log f\in L^1$ we have
\[
J(f)-\Ebd=D(f)+2\int_B f\omega\dd x,\qquad D(f)\ge0,\qquad \omega(x)=\log|x|-|x|^2+1 .
\]
Furthermore, $D(f)=0$ if and only if $f$ is one of the densities $f_\sigma$ of \eqref{eq:rho} or a rotation of it. Thus we have $J(f)-\Ebd\ge2\int_B f\omega$. This is equivalent to the inequality $\Bc(\hat f)\ge80\pi\log2-16\pi$ for all even, inversion-invariant densities on $\R^2$ of mass $16\pi$ which satisfy the assumptions on the entropy and on the logarithmic moment in Lemma~\ref{lem:square}.
\end{theorem}

\begin{proof}
\emph{The identity and the inequality.} The identity and $D(f)\ge0$ are contained in \eqref{eq:Ddecomp}, where $\xi$ is the density with $\xi(\mathsf S(x))=\hat f(x)/(4|x|^2)$. Thus the inequality $J(f)-\Ebd\ge2\int_Bf\omega$ is equivalent to $D(f)\ge0$, i.e. to $\Bc(\xi)\ge8\pi(\log8-1)$. By Lemma~\ref{lem:square} we have $\Bc(\hat f)=2\Bc(\xi)+32\pi\log2$, and because of
\[
 16\pi(\log8-1)+32\pi\log2=80\pi\log2-16\pi
\]
this is equivalent to $\Bc(\hat f)\ge80\pi\log2-16\pi$. Every even, inversion-invariant density of mass $16\pi$ with the assumed properties is the extension $\hat f$ of its restriction $f$ to $B$, and therefore we get the inequality for all these densities.
\newpar
\emph{Which profiles are invariant under the inversion?} By the condition for equality in \eqref{eq:HLS} we have $D(f)=0$ if and only if $\xi=\xi_{b,s}$ with some $b\in\R^2$ and $s>0$, where $\xi_{b,s}$ is given by \eqref{eq:xibs}. By Lemma~\ref{lem:square} the density $\xi$ satisfies the condition $\xi(\zeta^*)|\zeta|^{-4}=\xi(\zeta)$. Now we have to find out for which parameters this is true for $\xi_{b,s}$. We put $\rho^2=|b|^2+s^2$ and $(b',s')=(b,s)/\rho^2$. Then we have $|b'|^2+s'^2=1/\rho^2$ and
\[
 s^2+|\zeta^*-b|^2=\rho^2-\frac{2b\cdot \zeta}{|\zeta|^2}+\frac1{|\zeta|^2}=\frac{\rho^2}{|\zeta|^2}\Big(|\zeta|^2-2b'\cdot \zeta+\frac1{\rho^2}\Big)=\frac{\rho^2}{|\zeta|^2}\big(s'^2+|\zeta-b'|^2\big) .
\]
If we insert this into \eqref{eq:xibs}, we get
\[
 \xi_{b,s}(\zeta^*)|\zeta|^{-4}=\frac{8s^2}{\rho^4\big(s'^2+|\zeta-b'|^2\big)^2}=\xi_{b',s'}(\zeta) .
\]
The parameters are uniquely determined by the density, since $b$ is its maximum point and $8/s^2$ its maximum. Thus $\xi_{b,s}$ is invariant under the inversion if and only if $(b',s')=(b,s)$, i.e. if and only if $|b|^2+s^2=1$.
\newpar
\emph{The corresponding densities on the disc.} Let $\mathsf R_\theta$ denote the rotation of the plane through the angle $\theta$. For $|b|^2+s^2=1$ and $s>0$ we have $0\le|b|<1$. Therefore we can write $|b|=a=(1-\sigma^2)/(1+\sigma^2)$ with a unique $\sigma\in(0,1]$. This gives $s=2\sigma/(1+\sigma^2)$, and we have $b=a\,\mathsf R_{2\theta}e_1$ with some $\theta\in[0,\pi)$. Since the map $\mathsf S$ doubles the angles, we have $\mathsf S(\mathsf R_\theta x)=\mathsf R_{2\theta}\mathsf S(x)$. Because of $|\mathsf S(x)-b|=|\mathsf R_{-2\theta}\mathsf S(x)-ae_1|=|\mathsf S(\mathsf R_{-\theta}x)-ae_1|$ the definition \eqref{eq:rho-square} gives us
\[
 \hat f(x)=4|x|^2\xi_{b,s}(\mathsf S(x))=f_\sigma(\mathsf R_{-\theta}x)\qquad(x\in B).
\]
Thus every density with $D(f)=0$ is a rotation of one of the densities $f_\sigma$ with $\sigma\in(0,1]$. Conversely, we have $D(f_\sigma)=0$ by Lemma~\ref{lem:liouville}(iii) for every $\sigma>0$, and $D$ is invariant under rotations. Let us remark that the parameters $\sigma>1$ give no new densities: If we replace $\sigma$ by $1/\sigma$, then $a$ is replaced by $-a$, and by the first formula in \eqref{eq:rho} this is a rotation of $f_\sigma$ by $\pi/2$.
\end{proof}

By the stability theorem of Carlen \cite[Theorem~1.3]{Carlen24} the deficit $D(f)$ can also be estimated from below by a multiple of the square of the $L^1$ distance between $\xi$ and the set of all profiles $\xi_{b,s}$. To decide the sign of $J(f)-\Ebd$, however, one also has to estimate the weighted integral $\int_B f\omega$. Since $\omega$ is not bounded from below at the center, this integral is not continuous with respect to convergence in $L^1(B)$. The estimate \eqref{eq:H0quant} relates the weighted integral to the deficit, i.e. we have
\[
 D(f)\ge \frac{\pi}{16}\int_0^1 F_f(s)^2\dd s-2\int_B f\omega\dd x .
\]

\section{Stationary concentration near the critical mass}\label{sec:formal}

Up to now we have mainly compared energies. However, every minimizer is an equilibrium, and equilibria satisfy an additional equation. Therefore we now ask at which masses equilibria can concentrate.
\newpar
Let us first consider even stationary solutions which concentrate at two opposite boundary points. We want to compute the difference between their mass and the critical mass up to first order. With help of the inversion in the unit circle we get an equation on both sides of the boundary, which has a positive Lipschitz continuous coefficient. Therefore we can use the pointwise estimate by Li \cite[Theorem~0.3]{Li} to control the rescaled density. After this we insert the resulting profile into an identity which holds for every even equilibrium.

\subsection{Setting and doubling}
Let $\varrho=0$ and let $V_k$ be even solutions of \eqref{eq:stationary} with mean value zero for the masses $\lambda_k\to\lambda_\infty>0$. We set $Z_k=\int_B e^{V_k}$ and $f_k=\lambda_k e^{V_k}/Z_k$. Furthermore, let $\hat V_k$ be equal to $V_k$ on $\overline B$ and equal to $V_k(x^*)$ for $|x|>1$. As we have seen in Section~\ref{sec:doubling}, the inversion changes the area element by the factor $|x|^{-4}$. Therefore we introduce the weight
\[
 \omega_{\mathrm{inv}}(x):=1\quad(|x|\le1),\qquad \omega_{\mathrm{inv}}(x):=|x|^{-4}\quad(|x|>1),
\]
where the index stands for the inversion. (This weight should not be confused with the function $\omega$ in \eqref{eq:Ddecomp}.) Since the inversion is conformal, we have $\Delta\hat V_k(x)=|x|^{-4}(\Delta V_k)(x^*)$ for $|x|>1$. On the unit circle no additional term occurs, since the normal derivative of $V_k$ vanishes there and $\hat V_k$ is therefore continuously differentiable across $\partial B$. Thus \eqref{eq:stationary} gives us
\begin{equation}\label{eq:doubled}
-\Delta\hat V_k=\hat f_k-\frac{\lambda_k}{\pi}\omega_{\mathrm{inv}}\quad\text{in }\R^2,\qquad \hat f_k=\frac{\lambda_k}{Z_k}\omega_{\mathrm{inv}}\,e^{\hat V_k} ,
\end{equation}
where $\hat f_k$ is the extension from Section~\ref{sec:doubling}. The weight $\omega_{\mathrm{inv}}$ is continuous across the unit circle, since both formulas give the value $1$ there, and it is Lipschitz continuous on $\R^2$. (Its gradient, however, has a jump on the unit circle.) If a sequence concentrates at a point of the unit circle, then the inversion doubles the mass at this point (compare \cite[(1.43)]{Suz09} for the rescaled parabolic--elliptic system).
\newpar
\emph{Masses at concentration points.} Let $g_0$ be the standard metric of the unit sphere, whose area density in stereographic coordinates is $j_0(x)=4/(1+|x|^2)^2$. We write $A=\omega_{\mathrm{inv}}/j_0$. Thus we have $A=(1+|x|^2)^2/4$ for $|x|\le1$ and $A=(1+|x|^{-2})^2/4$ for $|x|>1$. This shows that $1/4\le A\le1$ and that $A$ is Lipschitz continuous on the whole sphere. Since the integral of $\omega_{\mathrm{inv}}$ over $\R^2$ is equal to $2\pi$, the integral of $A/(2\pi)$ over the sphere is equal to one. For $\psi_k=\hat V_k-\log(2Z_k)$ we have $\int_{\Sph} A e^{\psi_k}\dd v_{g_0}=1$ and
\[
 -\Delta_{g_0}\psi_k=2\lambda_k\Big(Ae^{\psi_k}-\frac A{2\pi}\Big),\qquad
 2\lambda_k A e^{\psi_k}\dd v_{g_0}=\hat f_k\dd x .
\]
Thus the hypotheses (4)--(7) of \cite[Theorem~0.2]{Li} are satisfied. If $\|\psi_k\|_\infty$ is unbounded, then by this theorem there are finitely many points such that for a subsequence each of them carries exactly the mass $8\pi$ in the weak limit of $\hat f_k\dd x$ and $e^{\psi_k}$ tends to zero uniformly on compact sets away from these points. If $\|\psi_k\|_\infty$ is bounded, then the densities $f_k$ are uniformly bounded, too. For $\lambda_k\to8\pi$ the total mass on the sphere tends to $16\pi$. Since the limit is invariant under the inversion and under the half-turn, its support is either $\{0,\infty\}$ or it consists of two opposite points on the unit circle. (Every other orbit has four different points.) In the rest of this subsection we assume that $\lambda_k\to8\pi$ and
$f_k\rightharpoonup4\pi(\delta_p+\delta_{-p})$ for a fixed $p\in\partial B$. The following lemma shows that the peaks have the profile $Q$ from Section~\ref{sec:outline}, and it controls the density away from them.

\begin{lemma}[Profile and decay]\label{lem:decay}
Let the localization radius $0<\rho<1/4$ be fixed. Let $\varphi_k$ be the solution of $-\Delta\varphi_k=-\frac{\lambda_k}\pi\omega_{\mathrm{inv}}$ in $B_{3\rho}(p)$ with $\varphi_k=0$ on $\partial B_{3\rho}(p)$. We set $\Psi_k:=\hat V_k-\varphi_k+\log(\lambda_k/Z_k)$, so that
\[
-\Delta \Psi_k=\mathcal V_ke^{\Psi_k},\qquad \mathcal V_k:=\omega_{\mathrm{inv}}\,e^{\varphi_k},\qquad \mathcal V_ke^{\Psi_k}=\hat f_k\quad\text{in }B_{3\rho}(p).
\]
Let $\hat x_k$ be a maximum point of $\Psi_k$ on $\overline{B_{2\rho}(p)}$, $c_k:=\Psi_k(\hat x_k)$ and $\mu_k:=(8/\hat f_k(\hat x_k))^{1/2}$. Then $\mu_k\to0$, and there is a constant $C$ which does not depend on $k$ such that the following holds:
\begin{enumerate}[label=\textup{(\roman*)}]
\item $\mu_k^2\hat f_k(\hat x_k+\mu_k\zeta)\to8(1+|\zeta|^2)^{-2}$ locally uniformly in $\zeta\in\R^2$.
\item $\hat f_k(x)\le C\mu_k^2(\mu_k^2+|x-\hat x_k|^2)^{-2}$ for $x\in B_{\rho}(\hat x_k)$, and $f_k\le C\mu_k^2$ on $\overline B\setminus(B_{\rho/2}(p)\cup B_{\rho/2}(-p))$.
\item $|\hat x_k-p_k|\le C\mu_k$ for $p_k:=\hat x_k/|\hat x_k|\in\partial B$.
\end{enumerate}
\end{lemma}

\begin{proof}
\emph{Step 1: the assumptions of Li's theorem.} The right-hand sides $-\frac{\lambda_k}\pi\omega_{\mathrm{inv}}$ are bounded and uniformly Lipschitz continuous. Thus by the Schauder estimates the functions $\varphi_k$ are bounded in $C^{2,\beta}(\overline{B_{3\rho}(p)})$ for each $0<\beta<1$. For $x\in B_{3\rho}(p)$ we have $|x|<7/4$ and thus $\omega_{\mathrm{inv}}(x)\ge(4/7)^4$. Therefore $\mathcal V_k=\omega_{\mathrm{inv}}e^{\varphi_k}$ has a positive uniform lower bound and a uniform $W^{1,\infty}$ bound, also across $\partial B$. By the definitions of $\Psi_k$ and $\psi_k$ we have
\begin{equation}\label{eq:wpsi}
 \Psi_k=\psi_k+\log(2\lambda_k)-\varphi_k\qquad\text{in }B_{3\rho}(p) .
\end{equation}
If the maxima $c_k$ were bounded for a subsequence, then the densities $\hat f_k=\mathcal V_ke^{\Psi_k}$ would be bounded on $B_{2\rho}(p)$, which is not possible, since the mass $8\pi$ of $\hat f_k$ concentrates at $p$. Thus we have $c_k\to\infty$ and also $\mu_k\to0$. Since $e^{\psi_k}$ tends to zero uniformly on compact sets away from $\pm p$, the maximum points satisfy $\hat x_k\to p$. The Green representation on the sphere \cite[(8) and (58)]{Li} bounds the oscillation of $\psi_k$, and by \eqref{eq:wpsi} also the oscillation of $\Psi_k$, on the circles $\partial B_\rho(\hat x_k)$. Therefore the hypotheses (14)--(16) and (19)--(21) of \cite[Theorem~0.3]{Li} are satisfied on $B_\rho(\hat x_k)$. Because of $\mathcal V_k(\hat x_k)e^{c_k}=\hat f_k(\hat x_k)=8\mu_k^{-2}$ this theorem gives
\begin{equation}\label{eq:Lipointwise}
\Big|\Psi_k(x)-c_k+2\log\Big(1+\frac{|x-\hat x_k|^2}{\mu_k^2}\Big)\Big|\le C\qquad(x\in B_\rho(\hat x_k)).
\end{equation}
\newpar
\emph{Step 2: the estimates in} (ii). By \eqref{eq:Lipointwise} we have
\[
 \hat f_k(x)=\mathcal V_k(x)e^{\Psi_k(x)}\le Ce^{c_k}\Big(1+\frac{|x-\hat x_k|^2}{\mu_k^2}\Big)^{-2}\le\frac C{\mu_k^2}\cdot\frac{\mu_k^4}{(\mu_k^2+|x-\hat x_k|^2)^2} ,
\]
which is the first estimate in (ii). For the second one let $y$ be a point with $|y-p|=3\rho/4$. For large $k$ it lies in $B_\rho(\hat x_k)$, and $|y-\hat x_k|\ge\rho/2$. Thus the first estimate gives $\hat f_k(y)\le C\mu_k^2$, and by \eqref{eq:wpsi} we get $e^{\psi_k(y)}\le C\mu_k^2$. The oscillation of $\psi_k$ is also bounded on compact subsets of the sphere away from $\pm p$ \cite[(58)]{Li}. Therefore $e^{\psi_k}\le C\mu_k^2$ holds on the whole set $\overline B\setminus(B_{\rho/2}(p)\cup B_{\rho/2}(-p))$. Since $f_k=2\lambda_ke^{\psi_k}$ in $B$, this is the second estimate in (ii).
\newpar
\emph{Step 3: the profile in} (i). Let $U_k(\zeta)=\Psi_k(\hat x_k+\mu_k\zeta)-c_k$. If we insert $e^{c_k}=8\mu_k^{-2}/\mathcal V_k(\hat x_k)$ into the equation for $\Psi_k$, we get
\[
 -\Delta U_k
 =8\,\frac{\mathcal V_k(\hat x_k+\mu_k\zeta)}
              {\mathcal V_k(\hat x_k)}e^{U_k},\qquad
 U_k(0)=0,\qquad U_k\le0 .
\]
Because of the uniform Lipschitz bound for $\mathcal V_k$ the quotient tends to one locally uniformly. By \eqref{eq:Lipointwise} the functions $U_k$ are locally bounded, and by the elliptic estimates they are bounded in $C^{1,\beta}$ on compact sets. Thus a subsequence converges locally uniformly to a solution of $-\Delta U=8e^U$ in $\R^2$ with $U(0)=\max U=0$. Its mass $\int_{\R^2} e^U$ is finite, since $\int_{\R^2}\hat f_k$ is bounded. The classification in \cite{ChenLi91} gives $U=-2\log(1+|\zeta|^2)$. Since this limit does not depend on the subsequence, the whole sequence converges, and we get
\[
 \mu_k^2\hat f_k(\hat x_k+\mu_k\zeta)=8\,\frac{\mathcal V_k(\hat x_k+\mu_k\zeta)}{\mathcal V_k(\hat x_k)}\,e^{U_k(\zeta)}\longrightarrow\frac8{(1+|\zeta|^2)^2} .
\]
\newpar
\emph{Step 4: the distance to the unit circle.} By the definition of the extension we have $\hat f_k(x^*)=|x|^4\hat f_k(x)$ for all $x\ne0$. Since $|\hat x_k|\to1$, this gives $\hat f_k(\hat x_k^*)=|\hat x_k|^4\,8/\mu_k^2\ge4/\mu_k^2$ for large $k$. On the other hand, the first estimate in (ii) at the point $x=\hat x_k^*$ gives
\[
 \frac4{\mu_k^2}\le\frac{C\mu_k^2}{(\mu_k^2+|\hat x_k^*-\hat x_k|^2)^2} ,
\]
and thus $|\hat x_k^*-\hat x_k|\le C\mu_k$. The points $\hat x_k$, $\hat x_k^*$ and $p_k$ lie on the same ray, and $p_k$ lies between the other two points. Therefore we have $|\hat x_k-p_k|\le|\hat x_k-\hat x_k^*|\le C\mu_k$, which proves (iii).
\end{proof}

Now we can prove the main result of this section. It says that two opposite boundary peaks can only be in equilibrium if their mass is slightly smaller than the critical one. For the energy gap in Section~\ref{sec:H0} the most important consequence is that at the mass $8\pi$ itself such a concentration of equilibria is not possible.

\begin{theorem}[Mass deficit at two opposite boundary points]\label{thm:bubble}
Let us suppose that the even stationary densities $f_k=\lambda_k e^{V_k}/Z_k$ have the masses $\lambda_k\to8\pi$ and converge weakly to $4\pi(\delta_p+\delta_{-p})$ for some $p\in\partial B$. Then for the peak scale $\mu_k$ of Lemma~\ref{lem:decay} we have
\begin{equation}\label{eq:formal}
\lambda_k-8\pi=-8\pi\mu_k\,(1+o(1)).
\end{equation}
Therefore we have $\lambda_k<8\pi$ for large $k$, and there is no sequence of even steady states with $\lambda_k=8\pi$ which concentrates at an antipodal boundary pair.
\end{theorem}

\begin{proof}
Let us first explain the idea of the proof. We want to compare the mass deficit $8\pi-\lambda_k$ with the scale $\mu_k$ of the two peaks. For this we need an identity which holds for every even equilibrium and which contains the factor $8\pi-\lambda$ explicitly. To get such an identity we choose a suitable vector field $X$ and compute the integral $\int_BfX\cdot\nabla V$ in two different ways, namely by an integration by parts with help of $\nabla f=f\nabla V$ and with help of the Green function. After this we insert the densities $f_k$. Then one side of the identity is approximately equal to $4(8\pi-\lambda_k)$. On the other side there is a weight which vanishes on the unit circle. Thus this side measures the distance of the mass from the boundary, and this distance is of order $\mu_k$.
\newpar
\emph{Step 1: the vector field.} For densities without any symmetry we could use the field $Y_p$ from Lemma~\ref{lem:field}. However, for even densities both sides of the resulting identity are equal to zero, since all integrands contain the odd factor $p\cdot x$. Therefore we use the map $\mathsf S$ from \eqref{eq:squaremap} and lift the field $Y=Y_{e_1}$ to the disc, i.e. we look for the field $X$ on $\overline B\setminus\{0\}$ for which $\mathrm D\mathsf S(x)X(x)=Y(\mathsf S(x))$ holds. Let $x=r(\cos\theta,\sin\theta)$, and let $e_r=(\cos\theta,\sin\theta)$ and $e_\theta=(-\sin\theta,\cos\theta)$. In polar coordinates $\mathsf S$ is given by $(r,\theta)\mapsto(r^2,2\theta)$, and at the point with the polar coordinates $(\tilde r,\tilde\theta)$ the field $Y(\zeta)=(1+\tilde r^2)e_1-2\zeta_1\zeta$ has the radial component $(1+\tilde r^2)\cos\tilde\theta-2\tilde r^2\cos\tilde\theta=(1-\tilde r^2)\cos\tilde\theta$ and the angular component $-(1+\tilde r^2)\sin\tilde\theta$. If a point moves with the radial velocity $X_r$ and the angular velocity component $X_\theta$, then its image under $\mathsf S$ has the radial component $\frac{\dd}{\dd t}r^2=2rX_r$ and the angular component $r^2\,\frac{\dd}{\dd t}(2\theta)=2rX_\theta$. With $\tilde r=r^2$ and $\tilde\theta=2\theta$ this leads to
\[
 X(x)=\frac{1-r^4}{2r}\cos2\theta\;e_r-\frac{1+r^4}{2r}\sin2\theta\;e_\theta .
\]
Thus $X$ is tangential to the unit circle, and we have $|X(x)|\le C/r$. For the divergence we use the formula $\Div X=\frac1r\partial_r(rX_r)+\frac1r\partial_\theta X_\theta$. The first term is equal to $-2r^2\cos2\theta$ and the second one to $-(r^{-2}+r^2)\cos2\theta$. Therefore we have
\begin{equation}\label{eq:Xfield}
 X(x)\cdot x=\tfrac12(1-r^4)\cos2\theta,\qquad
 \Div X(x)=-(r^{-2}+3r^2)\cos2\theta .
\end{equation}
\newpar
\emph{Step 2: an identity for even equilibria.} Let $f$ be an even stationary density of mass $\lambda$ and let $V=Nf$. We show that
\begin{equation}\label{eq:KW}
 \int_B f(x)\cos2\theta\,\frac{(1-r^4)(2r^2-1)}{r^2}\dd x
 =\frac{8\pi-\lambda}{4\pi}\int_B f(x)\cos2\theta\,(1+2r^2-r^4)\dd x ,
\end{equation}
where the first integral is the limit of the integrals over $B\setminus B_\tau$ as $\tau\downarrow0$. (This limit exists, since $f(x)=f(0)+O(r)$ and since $\cos2\theta$ has the mean value zero on each circle.) This is an identity of Kazdan--Warner type (compare \cite[Theorem~8.8]{KW74}). To prove it we compute the integral of $fX\cdot\nabla V$ in two ways. This integral converges absolutely, since $\nabla V$ is bounded and $|X|\le C/r$.
\newpar
For the first computation we use $f=\lambda e^V/\int_Be^V$, i.e. $\nabla f=f\nabla V$, and integrate by parts on $B\setminus B_\tau$. On $\partial B$ there is no boundary term, since $X$ is tangential to the unit circle. Thus we have
\[
 \int_{B\setminus B_\tau}fX\cdot\nabla V=\int_{B\setminus B_\tau}X\cdot\nabla f=-\int_{B\setminus B_\tau}f\Div X-\int_0^{2\pi}f\,\frac{1-\tau^4}{2\tau}\cos2\theta\;\tau\dd\theta ,
\]
where $f$ in the last integral is taken on the circle $\partial B_\tau$. Since $\cos2\theta$ has the mean value zero, we can replace $f$ by $f-f(0)=O(\tau)$ in this integral, and thus it tends to zero as $\tau\downarrow0$. Together with \eqref{eq:Xfield} this gives
\begin{equation}\label{eq:KW1}
 \int_B fX\cdot\nabla V=-\int_B f\Div X=\int_B f(x)\cos2\theta\,(r^{-2}+3r^2)\dd x .
\end{equation}
\newpar
For the second computation we write $\nabla V(x)=\int_B\nabla_xN(x,y)f(y)\dd y$. Since $f$ is even, the substitution $y\mapsto-y$ shows that we can replace $N(x,y)$ by the mean value of $N(x,y)$ and $N(x,-y)$. By \eqref{eq:squaredist} we have $|x-y|\,|x+y|=|\mathsf S(x)-\mathsf S(y)|$, and in the same way we see with $\mathsf S(x)\cdot\mathsf S(y)=2(x\cdot y)^2-|x|^2|y|^2$ that
\[
 q(x,y)\,q(x,-y)=(1+|x|^2|y|^2)^2-4(x\cdot y)^2=1+|x|^4|y|^4-2\,\mathsf S(x)\cdot\mathsf S(y)=q(\mathsf S(x),\mathsf S(y)).
\]
If we insert this into \eqref{eq:N}, we get
\[
 \tfrac12\big(N(x,y)+N(x,-y)\big)=-\frac1{4\pi}\log|\mathsf S(x)-\mathsf S(y)|-\frac1{8\pi}\log q(\mathsf S(x),\mathsf S(y))+\frac{|x|^2+|y|^2}{4\pi}-\frac3{8\pi} .
\]
Now let us apply $X(x)\cdot\nabla_x+X(y)\cdot\nabla_y$ to this kernel. By the choice of $X$ the derivative of a function of $\mathsf S(x)$ in the direction $X(x)$ is the derivative of this function in the direction $Y$ at the point $\mathsf S(x)$. Therefore we can use Lemma~\ref{lem:field}(ii) with $p=e_1$ at the points $\mathsf S(x)$ and $\mathsf S(y)$. Since the first component of $\mathsf S(x)$ is $r^2\cos2\theta$, each of the two logarithmic terms gives $\frac1{4\pi}$ times the sum of $r^2\cos2\theta$ at $x$ and at $y$. Furthermore, by \eqref{eq:Xfield} we have $X(x)\cdot\nabla|x|^2=(1-r^4)\cos2\theta$. Altogether we get $\frac1{4\pi}(\tilde h(x)+\tilde h(y))$ with $\tilde h(x)=\cos2\theta\,(1+2r^2-r^4)$. Since the kernel is symmetric, we can interchange the names of $x$ and $y$ and take the mean value. As $f$ has the mass $\lambda$, this leads to
\[
 \int_B fX\cdot\nabla V=\frac12\iint_{B\times B}f(x)f(y)\,\frac{\tilde h(x)+\tilde h(y)}{4\pi}\dd x\dd y=\frac{\lambda}{4\pi}\int_B f(x)\cos2\theta\,(1+2r^2-r^4)\dd x ,
\]
where all integrals converge absolutely because of $|X(x)||\nabla_xN(x,y)|\le C|x|^{-1}(1+|x-y|^{-1})$. Now we compare this with \eqref{eq:KW1} and write $\lambda=8\pi-(8\pi-\lambda)$. This gives
\[
 \frac{8\pi-\lambda}{4\pi}\int_B f(x)\cos2\theta\,(1+2r^2-r^4)\dd x=\int_Bf(x)\cos2\theta\,\big[2(1+2r^2-r^4)-r^{-2}-3r^2\big]\dd x .
\]
The expression in brackets is equal to $-(r^{-2}-2-r^2+2r^4)=-r^{-2}(1-r^4)(1-2r^2)$, and this proves \eqref{eq:KW}.
\newpar
\emph{Step 3: the right-hand side for the sequence.} We rotate the disc for each $k$ such that the point $p_k$ of Lemma~\ref{lem:decay}(iii) becomes $e_1$. Since $p_k\to p$, the densities $f_k$ then converge weakly to $4\pi(\delta_{e_1}+\delta_{-e_1})$. The function $\cos2\theta\,(1+2r^2-r^4)$ is bounded and has the value $2$ at $\pm e_1$. It is only discontinuous at the origin, near which $f_k$ tends uniformly to zero. Therefore the integral on the right-hand side of \eqref{eq:KW} for $f=f_k$ tends to $2\cdot8\pi=16\pi$, and the right-hand side is equal to $(8\pi-\lambda_k)(4+o(1))$.
\newpar
\emph{Step 4: the left-hand side for the sequence.} Let $h(x)=\cos2\theta\,(1-r^4)(2r^2-1)/r^2$ be the weight on the left-hand side of \eqref{eq:KW}, and let $P=B\cap B_{3\rho/4}(e_1)$. First we show that the points outside of $P\cup(-P)$ do not contribute to the leading term. By Lemma~\ref{lem:decay}(ii) we have $f_k\le C\mu_k^2$ in this set for large $k$, since the rotated discs $B_{\rho/2}(\pm p)$ are contained in $B_{3\rho/4}(\pm e_1)$ for large $k$. For $r\ge1/2$ the weight $h$ is bounded, and this part of the integral is $O(\mu_k^2)$. For $r\le1/2$ the weight is only bounded by $C/r^2$, and we have to use that $\cos2\theta$ has the mean value zero. In the formula $\nabla V_k(x)=\int_B\nabla_xN(x,y)f_k(y)\dd y$ the kernel is at most $C/|x-y|$ for $|x|\le1/2$. The part with $|y|\le3/4$ is $O(\mu_k^2)$, and in the other part we have $|x-y|\ge1/4$. Thus $\nabla V_k$ is bounded on $B_{1/2}$. This gives $|\nabla f_k|=f_k|\nabla V_k|\le C\mu_k^2$ and thus $|f_k(x)-f_k(0)|\le C\mu_k^2r$ there. Therefore we have
\[
 \Big|\int_{B_{1/2}}f_kh\dd x\Big|=\Big|\int_{B_{1/2}}\big(f_k-f_k(0)\big)h\dd x\Big|\le C\mu_k^2\int_0^{1/2}r\cdot r^{-2}\cdot r\dd r=O(\mu_k^2) ,
\]
and the part of the integral over $B\setminus(P\cup(-P))$ is $O(\mu_k^2)$.
\newpar
Now let us consider the integral over $P$. The function $h$ vanishes on the unit circle, and near $e_1$ we have $1-r^4=4(1-r)+O((1-r)^2)$, whereas the other factors $\cos2\theta$ and $(2r^2-1)/r^2$ are equal to $1+O(|x-e_1|)$. Since $1-|e_1+\mu_k\zeta|=-\mu_k\zeta_1+O(\mu_k^2|\zeta|^2)$, we see for $x=e_1+\mu_k\zeta$ that $h(x)=-4\mu_k\zeta_1+O(\mu_k^2|\zeta|^2)$ and $|h(x)|\le C\mu_k|\zeta|$. Let $\hat x_k$ be the maximum point from Lemma~\ref{lem:decay}. After the rotation it is a positive multiple of $e_1$, and by Lemma~\ref{lem:decay}(iii) we have $(\hat x_k-e_1)/\mu_k\to a=(a_1,0)$ for a subsequence. By Lemma~\ref{lem:decay}(i) and (ii) the rescaled densities $\mu_k^2f_k(e_1+\mu_k\zeta)$ converge in the half-plane $\{\zeta_1<0\}$ to $8(1+|\zeta-a|^2)^{-2}$, and they are bounded by $C(1+|\zeta|^2)^{-2}$. The rescaled domains $(P-e_1)/\mu_k$ converge to this half-plane. Since the mass of $f_k$ in $P$ tends to $4\pi$, the limiting profile has by dominated convergence the mass $4\pi$ in the half-plane, i.e. half of its total mass $8\pi$. The profile is radially symmetric around $a=(a_1,0)$, and its mass in the half-plane is strictly decreasing in $a_1$. Thus we have $a_1=0$. For the integral of $f_kh$ we use dominated convergence once more, where the bound $C|\zeta|(1+|\zeta|^2)^{-2}$ is integrable, and we get
\[
 \frac1{\mu_k}\int_P f_kh\dd x\longrightarrow4\int_{\{\zeta_1<0\}}(-\zeta_1)\frac{8\dd\zeta}{(1+|\zeta|^2)^2}
 =32\int_{\pi/2}^{3\pi/2}(-\cos\theta)\dd\theta\int_0^\infty\frac{s^2\dd s}{(1+s^2)^2}=16\pi .
\]
Since $f_k$ and $h$ are even, the same is true for the integral over $-P$. Here we have used that $\int_0^\infty s^2(1+s^2)^{-2}\dd s=\pi/4$. Thus the left-hand side of \eqref{eq:KW} is equal to $32\pi\mu_k(1+o(1))$, and together with Step~3 we have $(8\pi-\lambda_k)(4+o(1))=32\pi\mu_k(1+o(1))$. This gives us $8\pi-\lambda_k=8\pi\mu_k(1+o(1))$ for this subsequence. Since each subsequence has a further subsequence with this property, \eqref{eq:formal} holds for the whole sequence. In particular, the right-hand side of \eqref{eq:formal} is negative for large $k$, i.e. $\lambda_k<8\pi$. For a sequence with $\lambda_k=8\pi$ the left-hand side would be equal to zero, which is not possible because of $\mu_k>0$.
\end{proof}

Let us compare this result with the general theory. For the unit disc with constant weight and two boundary points the relation of Ahmedou, Hu, Wang and Zhang \cite[Proposition~2.3]{AHWZ26} gives exactly \eqref{eq:formal}, where the scale $\lambda_1$ used there corresponds to $1/\mu_k$. For this relation the nondegeneracy which they assume in their classification is not needed. For other domains or weights its leading coefficient is determined by the geodesic curvature of the boundary and the normal derivative of the weight \cite[(1.4)]{AHWZ26}. The proof given above is independent of their result.

If we express the width of the peaks by their height, we get the following relation between the height and the missing mass. It also describes how fast the minimizers from Theorem~\ref{thm:limit} grow as $\lambda\uparrow8\pi$.

\begin{corollary}[Peak height and entropy of stationary boundary profiles]\label{cor:heightlaw}
For every stationary sequence as in Theorem~\ref{thm:bubble} we have
\[
(8\pi-\lambda_k)^2\,\|f_k\|_{L^\infty(B)}\longrightarrow512\pi^2,
\]
and with the peak scale $\mu_k$ of Lemma~\ref{lem:decay} the entropy satisfies
\begin{equation}\label{eq:entropy-peak}
\int_B f_k\log f_k=-2\lambda_k\log\mu_k+8\pi(\log8-2)+o(1).
\end{equation}
This is also true for every family of even minimizers of mass $\lambda<8\pi$ as $\lambda\uparrow8\pi$. In this case one can replace $\mu_k$ in \eqref{eq:entropy-peak} by $(8\pi-\lambda)/(8\pi)$.
\end{corollary}
\begin{proof}
Let us first recall what we know about the peak scale $\mu_k=(8/\hat f_k(\hat x_k))^{1/2}$ in the limit $k\to\infty$. These properties are used in the following steps.
\begin{enumerate}[label=\textup{(\alph*)}]
\item By Lemma~\ref{lem:decay} we have $\mu_k\to0$, and in Step~1 of its proof we have seen that $\hat x_k\to p$. Thus $|\hat x_k|\to1$. Furthermore, for each fixed $L>0$ the disc with radius $L\mu_k$ around $\hat x_k$ shrinks to the point $p$, and for large $k$ it is contained in $B_\rho(\hat x_k)$, where the estimates of Lemma~\ref{lem:decay} hold.
\item By Theorem~\ref{thm:bubble} the scale $\mu_k$ tends to zero with the same speed as the mass deficit, i.e. we have $(8\pi-\lambda_k)/\mu_k\to8\pi$. This also gives $\log(1/\mu_k)=\log\big(1/(8\pi-\lambda_k)\big)+\log(8\pi)+o(1)$.
\item Away from the two peaks we have $f_k\le C\mu_k^2$ by Lemma~\ref{lem:decay}(ii). Thus $f_k$ and even more $\mu_k^2f_k\le C\mu_k^4$ tend uniformly to zero there.
\end{enumerate}
\newpar
\emph{Step 1: the height of the peaks.} First we show that $\mu_k^2\|f_k\|_\infty\to8$. If $|\hat x_k|\le1$, then $f_k(\hat x_k)=8/\mu_k^2$. Otherwise we have $\hat x_k^*\in B$ and $f_k(\hat x_k^*)=|\hat x_k|^4\,8/\mu_k^2$, where $|\hat x_k|\to1$ by (a). In both cases the limit inferior of $\mu_k^2\|f_k\|_\infty$ is at least $8$. For the upper bound let $L>0$. For $|x-\hat x_k|\le L\mu_k$ Lemma~\ref{lem:decay}(i) gives $\mu_k^2\hat f_k(x)\le8+o(1)$, and for all other points of $B_\rho(\hat x_k)$ Lemma~\ref{lem:decay}(ii) gives $\mu_k^2\hat f_k(x)\le C(1+L^2)^{-2}$, which is smaller than $8$ if $L$ is large. By evenness the same is true near $-p$, and in the rest of $B$ the functions $\mu_k^2f_k$ tend uniformly to zero by (c). Thus the limit superior is at most $8$. By (b) we have $8\pi-\lambda_k=8\pi\mu_k(1+o(1))$, and therefore
\[
 (8\pi-\lambda_k)^2\,\|f_k\|_{L^\infty(B)}=64\pi^2(1+o(1))\,\mu_k^2\|f_k\|_{L^\infty(B)}\longrightarrow512\pi^2 .
\]
\newpar
\emph{Step 2: the profile at the boundary points.} For the entropy we compare the densities with the profile $Q$ from Section~\ref{sec:outline}. We rotate the disc as in Step~3 of the proof of Theorem~\ref{thm:bubble}. In Step~4 of that proof we have seen that every convergent subsequence of $(\hat x_k-e_1)/\mu_k$ has the limit zero. Since this sequence is bounded, we have $\hat x_k=e_1+o(\mu_k)$. Thus Lemma~\ref{lem:decay}(i) and the evenness give
\begin{equation}\label{eq:profileboundary}
 \mu_k^2\hat f_k(p+\mu_k z)\longrightarrow Q(z)=\frac8{(1+|z|^2)^2}
 \quad\text{locally uniformly in }\R^2,\qquad p=\pm e_1 .
\end{equation}
Let $B_p^+=\{x\in B:x\cdot p>0\}$. By Lemma~\ref{lem:decay}(ii) we also have
\begin{equation}\label{eq:profilehalfdisc}
 \mu_k^2 f_k(p+\mu_k z)\le\frac{C}{(1+|z|^2)^2}
 \qquad\text{if }p+\mu_k z\in B_p^+ .
\end{equation}
Here we can replace the center in the estimate of the lemma near $p$ by $p$ itself, since the distance of both points is $o(\mu_k)$. In the rest of the half-disc the left-hand side is at most $C\mu_k^4$ by (c), and we have $|z|\le2/\mu_k$ there.
\newpar
\emph{Step 3: the entropy.} Now we put $x=p+\mu_k z$ on $B_p^+$. The rescaled half-discs tend to the half-planes $\{z:z\cdot p<0\}$. By $|s\log s|\le C(s^{3/4}+s^{5/4})$ for $s\ge0$ and \eqref{eq:profilehalfdisc}, the integrands in the rescaled integrals for $\int_B f_k\log(\mu_k^2 f_k)$ are bounded by $C(1+|z|^2)^{-3/2}$. By dominated convergence we get
\[
 \int_B f_k\log(\mu_k^2 f_k)\longrightarrow
 \int_{\R^2}Q\log Q
 =8\pi\int_1^\infty\frac{\log8-2\log s}{s^2}\dd s
 =8\pi(\log8-2),
\]
where we have used $s=1+|z|^2$. This proves \eqref{eq:entropy-peak}. The explicit family \eqref{eq:rho} satisfies the bound \eqref{eq:profilehalfdisc} with $\sigma=\mu$, too. To see this we use the second formula in \eqref{eq:rho} together with $|\mathsf S(x)-e_1|\ge c|x\mp e_1|$ and $|\mathsf S(x)+e_1|\ge c$ near $\pm e_1$ and \eqref{eq:rho-away} for the rest of the disc. Therefore we have $\int_Bf_\mu\log f_\mu=16\pi\log(1/\mu)+O(1)$ as $\mu\downarrow0$.
\newpar
\emph{Step 4: the minimizers.} Let $\lambda_k\uparrow8\pi$ and let $f_k$ be even minimizers of mass $\lambda_k$. By Theorem~\ref{thm:limit} they are steady states, and every subsequence has a further subsequence which concentrates at an antipodal pair. For this subsequence we can use the previous steps, and by (b) we can replace $\log\mu_k$ in \eqref{eq:entropy-peak} by $\log((8\pi-\lambda_k)/(8\pi))$. Since the height and the entropy do not change under rotations and since the limits do not depend on the subsequence, the assertions hold for the whole family of minimizers.
\end{proof}

\subsection{Energy along the decreasing radial branch}
Let us now turn to the concentration at the center. In contrast to the boundary pair it is approached by equilibria with masses above $8\pi$. We show that their energies tend to the level $\Eint$, so that this level also has a meaning for equilibria.
\newpar
In this subsection let $\varrho=0$, and let $\delta=\lambda-8\pi>0$ denote the excess mass. A stationary pair $(f,V)$ for the centered system \eqref{eq:KS} satisfies
$-\Delta V=f-\lambda/\pi$ for every $\varepsilon\ge0$. Thus the parabolic--elliptic and parabolic--parabolic
systems have the same centered equilibria $(f,Nf)$ and the same stationary energy $J_\lambda(f)$. The constant density has the energy $\lambda\log(\lambda/\pi)$. If we test \eqref{eq:stationary} with $V$, we see that $J_\lambda(f)-\lambda\log(\lambda/\pi)=I(\lambda,V)$ holds for every stationary pair.

\begin{proposition}[The decreasing radial branch]\label{prop:supercriticalcentre}
Let $\lambda_{\mathrm r}=\pi j_{1,1}^2$, where $j_{1,1}$ is the first positive zero of the Bessel function $\mathrm J_1$, and for $8\pi<\lambda<\lambda_{\mathrm r}$ let $g_\lambda$ be the unique nonconstant radial equilibrium of mass $\lambda$. Then the difference
\[
 d_{\mathrm r}(\lambda)=J_\lambda(g_\lambda)-\lambda\log(\lambda/\pi)
\]
between its energy and the energy of the constant state is strictly decreasing in $\lambda$. It tends to $4\pi$ as $\lambda\downarrow8\pi$ and to zero as $\lambda\uparrow\lambda_{\mathrm r}$. Thus we have $0<d_{\mathrm r}(\lambda)<4\pi$ on the whole interval.
\end{proposition}

\begin{proof}
\emph{Step 1: known facts.} Mao and Wang \cite[Theorems~1.1 and~2.17]{MW26} proved that $g_\lambda$ depends smoothly on $\lambda$ and is decreasing in the radial variable. Furthermore, they showed that $g_\lambda$ converges to $8\pi\delta_0$ as a measure for $\lambda\downarrow8\pi$ and to the constant $\lambda_{\mathrm r}/\pi$ for $\lambda\uparrow\lambda_{\mathrm r}$. Here we compute the energy directly. We put $f=g_\lambda$ and $V=Nf$.
\newpar
\emph{Step 2: the difference is strictly decreasing.} Since $f$ is stationary, we have $f=\lambda e^V/\int_Be^V$. Thus $1+\log f-V=1+\log\lambda-\log\int_Be^V$ is constant in space. Because of the symmetry of $N$ and $\int_B\partial_\lambda g_\lambda=1$ we get
\[
 \frac{\dd}{\dd\lambda}J_\lambda(g_\lambda)=\int_B(1+\log f-V)\,\partial_\lambda g_\lambda=1+\log\lambda-\log\int_Be^V .
\]
On the other hand, the derivative of $\lambda\log(\lambda/\pi)$ is $1+\log\lambda-\log\pi$. If we subtract both derivatives, we get
\[
 d_{\mathrm r}'(\lambda)=-\log\Big(\frac1\pi\int_B e^V\Big)<0.
\]
The last inequality is strict by Jensen's inequality, since $V$ has the mean value zero and is not constant. The convergence to the constant density gives $d_{\mathrm r}(\lambda)\to0$ for $\lambda\uparrow\lambda_{\mathrm r}$.
\newpar
\emph{Step 3: the profile for $\lambda\downarrow8\pi$.} It remains to compute the limit for $\lambda\downarrow8\pi$. We set $\mu^2=8/f(0)$, $m(r)=\int_{B_r} f$ and $M_2=\int_B|x|^2 f$. Since $f$ is decreasing in $r$ and concentrates at the center, we have $f(0)\to\infty$ and thus $\mu\to0$ as $\lambda\downarrow8\pi$. Because of $-\Delta\log f=-\Delta V=f-\lambda/\pi$ and $\Delta r^2=4$ the function $\Phi=\log f-\lambda r^2/(4\pi)$ satisfies
\[
 -\Delta \Phi=f=e^{\lambda r^2/(4\pi)}e^\Phi,\qquad
 \Phi(0)=\max_{\overline B} \Phi,\qquad \Phi|_{\partial B}=\mathrm{const}.
\]
The coefficient $e^{\lambda r^2/(4\pi)}$ is Lipschitz continuous and has a positive lower bound, $\Phi$ is constant on the boundary, and the right-hand side converges to $8\pi\delta_0$ as a measure. Thus \cite[Theorem~0.3]{Li} gives as in \eqref{eq:Lipointwise}
\begin{equation}\label{eq:radialprofile}
 f(r)\le\frac{C\mu^2}{(\mu^2+r^2)^2},\qquad
 \mu^2 f(\mu z)\longrightarrow Q(z)=\frac8{(1+|z|^2)^2} ,
\end{equation}
where the convergence is locally uniform in $z$. To see the convergence we remark that $\Phi(\mu z)+2\log\mu$ solves the rescaled radial equation $-\Delta\tilde\Phi=e^{\lambda\mu^2|z|^2/(4\pi)}e^{\tilde\Phi}$ and that at the origin it has the value $\log 8$ and the radial derivative zero. The coefficient tends to one locally uniformly. If one integrates the radial equation twice, one sees that the solutions of this initial value problem converge to the unique solution of the limiting problem, and this is $\log Q$.
\newpar
\emph{Step 4: the excess mass.} If we integrate the equation $-\Delta V=f-\lambda/\pi$ over $B_r$, we get $-2\pi rV'(r)=m(r)-\lambda r^2$, i.e.
\[
 (\log f)'=V'=-\frac{m(r)}{2\pi r}+\frac{\lambda r}{2\pi} .
\]
Now we multiply this identity by $2\pi r^2f$ and integrate from zero to one. On the left-hand side we have $\int_0^12\pi r^2f'\dd r=2\pi f(1)-2\int_0^12\pi rf\dd r=2\pi f(1)-2\lambda$. On the right-hand side we use $m'=2\pi r f$, so that $\int_0^1rfm\dd r=\frac1{2\pi}\int_0^1mm'\dd r=\frac{\lambda^2}{4\pi}$. This gives
\[
 2\pi f(1)-2\lambda=-\frac{\lambda^2}{4\pi}+\frac{\lambda}{2\pi}M_2,
 \qquad\text{i.e.}\qquad \delta=\lambda-8\pi=2M_2-\frac{8\pi^2}{\lambda}f(1),
\]
where we have multiplied the first identity by $4\pi/\lambda$. By \eqref{eq:radialprofile} we have $f(1)\le C\mu^2$ and
\[
 M_2\le C\int_0^1\frac{\mu^2r^3}{(\mu^2+r^2)^2}\dd r=O(\mu^2\log(1/\mu)) ,
\]
and therefore also $\delta=O(\mu^2\log(1/\mu))$.
\newpar
\emph{Step 5: the energy.} For fixed $y$ with $|y|<1$ the function $x\mapsto\log q(x,y)$ is harmonic in $B$ and has the value zero at the origin, since $q(x,y)=|y|^2|x-y^*|^2$ and $q(0,y)=1$. Thus its mean value over each circle around the origin is equal to zero, and for a radial density the term with $\log q$ in \eqref{eq:N} does not contribute to $\langle f,Nf\rangle$. We put $Q_\mu(z)=\mu^2 f(\mu z)$ and extend this function by zero outside of $B_{1/\mu}$. With the substitution $x=\mu z$ we have
\begin{align*}
 \int_Bf\log f&=2\lambda\log\frac1\mu+\int_{\R^2} Q_\mu\log Q_\mu,\\
 \frac12\langle f,Nf\rangle&=\frac{\lambda^2}{4\pi}\log\frac1\mu+\frac1{4\pi}\iint_{\R^2\times\R^2} Q_\mu(z)\log\frac1{|z-z'|}\,Q_\mu(z')\dd z\dd z'+\frac{\lambda M_2}{4\pi}-\frac{3\lambda^2}{16\pi} .
\end{align*}
If we subtract the second line from the first one, we get
\[
 J_\lambda(f)=\Bc(Q_\mu)+
 \Big(2\lambda-\frac{\lambda^2}{4\pi}\Big)\log(1/\mu)
 -\frac{\lambda M_2}{4\pi}+\frac{3\lambda^2}{16\pi}.
\]
The coefficient of $\log(1/\mu)$ is equal to $-\lambda\delta/(4\pi)$. Thus this term tends to zero by Step~4, and the same is true for the term with $M_2$. Because of $Q_\mu\le C(1+|z|^2)^{-2}$ we can use dominated convergence for the entropy and for the logarithmic interaction as in Step~4 of the proof of Lemma~\ref{lem:int}, and we get $\Bc(Q_\mu)\to\Bc(Q)$. By Lemma~\ref{lem:self}(i) we have $\Bc(Q)=8\pi(\log8-1)$, and thus $J_\lambda(f)\to\Bc(Q)+12\pi=\Eint$. Since the energy $\lambda\log(\lambda/\pi)$ of the constant state tends to $8\pi\log8=\Econst$, this proves $d_{\mathrm r}(\lambda)\to\Eint-\Econst=4\pi$ for $\lambda\downarrow8\pi$. As $d_{\mathrm r}$ is strictly decreasing, its values lie strictly between both limits.
\end{proof}

For the parabolic--elliptic problem this equilibrium acts as a threshold: radial data which are more concentrated blow up in finite time, whereas less concentrated radial data lead to global bounded solutions \cite[Corollary~1.5]{MW26}. There the data are compared by their cumulative mass in the discs around the origin.
\newpar
By Theorem~\ref{thm:bubble} the boundary pair can only be approached by even equilibria of masses below $8\pi$. At a fixed mass $\lambda=8\pi\Theta>8\pi$ the scaling identity \eqref{eq:scaling} and the entropy of the family $f_\sigma$ give
\begin{equation}\label{eq:supercritical-unbounded}
 J_\lambda(\Theta f_\sigma)
 =-16\pi\Theta(\Theta-1)\log(1/\sigma)+O_\lambda(1)
 \qquad(\sigma\downarrow0),
\end{equation}
so that the infimum of the energy over all even densities is $-\infty$ for every such mass.

\subsection{Uniform profile and energy of the minimizers}
At the end of this section let us return to the minimizers for masses below $8\pi$. By Corollary~\ref{cor:heightlaw} we know the height and the scale of their two peaks. With help of the explicit family from Section~\ref{sec:liouville} we can also describe them on the whole disc. To distinguish the trial density $f_\sigma$ of \eqref{eq:rho} from a minimizer $f_\lambda$ of mass $\lambda$, we write $g_\sigma$ for the trial density in the following calculation. Thus
\begin{equation}\label{eq:Dprofile}
 D_\sigma(x)=|\mathsf S(x)-e_1|^2+\sigma^2|\mathsf S(x)+e_1|^2,\qquad
 g_\sigma(x)=\frac{128\sigma^2|x|^2}{D_\sigma(x)^2}.
\end{equation}
It is useful that we can compute the Neumann potential of this density explicitly. We have
\begin{equation}\label{eq:testpotentialprofile}
 G_\sigma(x)=2|x|^2-2\log D_\sigma(x),\qquad
 Ng_\sigma=G_\sigma-\frac1\pi\int_B G_\sigma .
\end{equation}
Indeed, by \eqref{eq:rho} the function $\log(\xi_\sigma/|x|^2)$ differs from $-2\log D_\sigma$ by a constant and extends smoothly across the origin. As we have seen after \eqref{eq:asigma}, its negative Laplacian is $\xi_\sigma$. Therefore $-\Delta G_\sigma=g_\sigma-8$ in $B$. Writing $x=r(\cos\theta,\sin\theta)$ we get
\[
 D_\sigma=(1+\sigma^2)(1+r^4)-2(1-\sigma^2)r^2\cos2\theta .
\]
At $r=1$ we have $\partial_r D_\sigma=2D_\sigma$, so that $\partial_\nu G_\sigma=0$. This gives \eqref{eq:testpotentialprofile}. The potential $Ng_\sigma$ cannot itself solve \eqref{eq:stationary} for $0<\lambda\le8\pi$. Its negative Laplacian at the origin is $-8$, whereas the right-hand side of \eqref{eq:stationary} is strictly larger than $-8$ there.

\begin{corollary}[Uniform profile and energy of the minimizers]\label{cor:profileHzero}
For $0<\lambda<8\pi$ let $f_\lambda$ be any even minimizer of $J_\lambda$ and let $V_\lambda=Nf_\lambda$. Put
\[
 \delta=8\pi-\lambda,\qquad \sigma=\frac{\delta}{8\pi}.
\]
After a rotation which may depend on the minimizer we have, as $\lambda\uparrow8\pi$,
\begin{equation}\label{eq:profilepotential}
 \|V_\lambda-Ng_\sigma\|_\infty+\|\nabla(V_\lambda-Ng_\sigma)\|_2\longrightarrow0 .
\end{equation}
With $D_\sigma$ from \eqref{eq:Dprofile} the following formulas hold uniformly on $\overline B$,
\begin{align}
 V_\lambda(x)&=2|x|^2-1-2\log D_\sigma(x)+o(1),\label{eq:profileVuniform}\\
 f_\lambda(x)&=\frac{128\sigma^2 e^{2(|x|^2-1)}}{D_\sigma(x)^2}\,(1+o(1)).\label{eq:profilefuniform}
\end{align}
In particular the error in \eqref{eq:profilefuniform} is relative, also away from the two peaks. For the minimum of the energy we get
\begin{equation}\label{eq:infimumexpansion}
 \Emin(\lambda)=\Ebd+2\delta\log\frac1\delta
              +\left(2+\log\frac{\pi^2}{2}\right)\delta+o(\delta).
\end{equation}
\end{corollary}

\begin{proof}
Let us first explain the idea of the proof. The minimizer $f_\lambda$ and the explicit density $g_\sigma$ have the same scale, and after rescaling both of them converge to the same profile at each of the two peaks. Since the Green function only has a logarithmic singularity, we can conclude from this that their potentials are uniformly close to each other. After this we get the density from the stationary equation. For the energy we do not have to compare $f_\lambda$ with $g_\sigma$ again. Instead we use that the infimum of the potential functional is a concave function of $\lambda$. Its derivative only contains the integral of $e^{V_\lambda}$, and this integral is known from the first part of the proof.
\newpar
\emph{Comparison of the densities.} Let $\lambda_k\uparrow8\pi$. By Theorem~\ref{thm:limit} we can pass to a subsequence concentrating at two opposite boundary points. We use the rotations in the proof of Corollary~\ref{cor:heightlaw} and omit the index $k$. Since $\sigma/\mu_k\to1$, we can replace $\mu_k$ by $\sigma$ in \eqref{eq:profileboundary} and \eqref{eq:profilehalfdisc}. The same profile and bound hold for $g_\sigma$ by Proposition~\ref{prop:pairenergy} and \eqref{eq:Dprofile}. In fact, for $p=\pm e_1$ and $x\in B_p^+$ we have
$|\mathsf S(x)-e_1|=|x-p|\,|x+p|\ge|x-p|$ by \eqref{eq:squaredist}, and $|\mathsf S(x)+e_1|\ge1$ near $p$. Thus $D_\sigma(x)\ge c(|x-p|^2+\sigma^2)$ on $B_p^+$ for small $\sigma$.
\newpar
For each of the two half-discs let
\[
 h_p(z)=\sigma^2(f_\lambda-g_\sigma)(p+\sigma z)
 \quad\text{if }p+\sigma z\in B_p^+,
\]
and let $h_p(z)=0$ otherwise. We have $h_p\to0$ almost everywhere in $\R^2$ and $|h_p(z)|\le C(1+|z|^2)^{-2}$. By dominated convergence and by evenness we get
\begin{equation}\label{eq:sourceprofile}
 \|h_p\|_{L^2(\R^2)}+\int_{\R^2}|h_p(z)|\log(2+|z|)\dd z=o(1),\qquad
 \int_{\R^2}h_p(z)\dd z=-\frac{\delta}{2}.
\end{equation}

\newpar
\emph{Comparison of the potentials.} In the Green function \eqref{eq:N} we have to estimate the logarithms of $L=|x-y|$ and of $L=\sqrt{q(x,y)}$. For $x\in\overline B$ and $y\in B_p^+$ both distances satisfy
\[
 |x-y|\le L\le |x-p|+|y-p|.
\]
For the second distance the lower bound follows from \eqref{eq:q}. For $x\ne0$ the upper bound follows from $\sqrt{q(x,y)}=|x|\,|x^*-y|$ and $|x|\,|x^*-p|=|x-p|$, and for $x=0$ it is immediate. We set
\[
 d=\sigma+|x-p|,\qquad X=\frac{x-p}{\sigma},\qquad y=p+\sigma z .
\]
We have $L\le d+\sigma|z|$, $d\le L+\sigma(1+|z|)$ and $L\ge\sigma|X-z|$. Therefore we have
\[
 \left|\log\frac Ld\right|
 \le\log(2+|z|)+\log^+\frac1{|X-z|},
\]
where $\log^+ a=\max\{0,\log a\}$. The last function of $z$ has a finite $L^2(\R^2)$ norm independent of $X$. Subtracting $\log d$ in the integral and using \eqref{eq:sourceprofile} we get
\[
 \left|\int_{B_p^+}(f_\lambda-g_\sigma)(y)\log L\dd y\right|
 \le\frac{\delta}{2}|\log d|
    +\int_{\R^2}|h_p(z)|\log(2+|z|)\dd z+C\|h_p\|_{L^2(\R^2)} .
\]
The right-hand side tends to zero uniformly in $x$, since the first term is $O(\sigma|\log\sigma|)$. Also the bounded part of \eqref{eq:N} contributes $o(1)$, as $\|f_\lambda-g_\sigma\|_1\to0$ by \eqref{eq:sourceprofile}. Thus $\|V_\lambda-Ng_\sigma\|_\infty\to0$. Testing the difference of the two Neumann equations with $V_\lambda-Ng_\sigma$, whose mean value is zero, gives
\[
 \|\nabla(V_\lambda-Ng_\sigma)\|_2^2
 =\int_B(f_\lambda-g_\sigma)(V_\lambda-Ng_\sigma)
 \le(\lambda+8\pi)\|V_\lambda-Ng_\sigma\|_\infty .
\]
This proves \eqref{eq:profilepotential} along the chosen subsequence.

\newpar
\emph{The constants in the two profiles.} For $r<1$, the angular mean of $\log(1-2r^2\cos2\theta+r^4)$ is zero, as one sees from the series $-2\sum_{n\ge1}r^{2n}\cos(2n\theta)/n$ for this logarithm. Since $(1-r^2)^2\le D_\sigma\le8$ for $0<\sigma\le1$, we get by dominated convergence
\[
 \frac1\pi\int_B G_\sigma\longrightarrow\frac1\pi\int_B 2|x|^2\dd x=1.
\]
Together with \eqref{eq:testpotentialprofile} and \eqref{eq:profilepotential} this proves \eqref{eq:profileVuniform}. Now $D_\sigma(e_1)=4\sigma^2$ and $\sigma^2 f_\lambda(e_1)\to8$ by \eqref{eq:profileboundary}. Since $f_\lambda$ is stationary, we have
\[
 f_\lambda(x)=f_\lambda(e_1)\exp\big(V_\lambda(x)-V_\lambda(e_1)\big).
\]
Inserting \eqref{eq:profileVuniform} gives \eqref{eq:profilefuniform}. In particular $f_\lambda(0)\sim128e^{-2}\sigma^2$, whereas $g_\sigma(0)=0$.
\newpar
These estimates hold for the whole family after suitable rotations. Indeed, otherwise there would be a sequence along which the sum of the errors in \eqref{eq:profilepotential}--\eqref{eq:profilefuniform}, minimized over all rotations, stays bounded away from zero. The subsequence just constructed excludes this possibility.

\newpar
\emph{The minimum of the energy.} By \eqref{eq:potential-min} it remains to expand the infimum $i(\lambda)=I(\lambda,V_\lambda)$ of the potential functional. We put $L_\lambda=\log(\pi^{-1}\int_B e^{V_\lambda})$. Evaluating the stationary density at $e_1$ after the above rotation gives
\[
 \begin{aligned}
 L_\lambda
 &=V_\lambda(e_1)+\log(\lambda/\pi)-\log f_\lambda(e_1)\\
 &=1-2\log(4\sigma^2)+\log(\lambda/\pi)-\log(8/\sigma^2)+o(1)\\
 &=2\log(1/\sigma)+1-\log16+o(1).
 \end{aligned}
\]
Since $I(\lambda,V)$ is affine in $\lambda$ for fixed $V$, its infimum $i$ is concave. For $0<t<8\pi$ we have
\[
 i(t)\le I(t,V_\lambda)=i(\lambda)-(t-\lambda)L_\lambda .
\]
Thus $i'(\lambda)=-L_\lambda$ at every point of differentiability of $i$, independently of the choice of the minimizer. The function $i$ is absolutely continuous on compact subintervals of $(0,8\pi)$ and continuous at $8\pi$ by Theorem~\ref{thm:limit}. Since the logarithmic singularity of $L_\lambda$ is integrable, we can integrate first on compact subintervals and then pass to the endpoint. This gives
\[
 \begin{aligned}
 i(8\pi-\delta)-i(8\pi)
 &=\int_0^\delta L_{8\pi-s}\dd s\\
 &=2\delta\log(8\pi/\delta)+(3-\log16)\delta+o(\delta).
 \end{aligned}
\]
Finally $\Emin(8\pi)=\Ebd$ by Theorem~\ref{thm:H0}, and
\[
 (8\pi-\delta)\log\frac{8\pi-\delta}{\pi}-8\pi\log8
 =-(1+\log8)\delta+O(\delta^2).
\]
Adding the last two expansions gives \eqref{eq:infimumexpansion}.
\end{proof}

\section{The stationary energy gap at the critical mass}\label{sec:H0}
In this section we want to show that there is a uniform energy gap between the stationary densities and the boundary level. This is the link between the variational problem and the evolution: The gap only concerns equilibria, and it is exactly what we need in Section~\ref{sec:dynamics} to exclude that a solution with low energy comes close to an equilibrium.

\subsection{Compactness of the equilibria}
At the fixed mass $8\pi$ the set of all stationary solutions on the disc is compact, without evenness and without an energy bound. This has been shown by Choi and Seo \cite[Proposition~6.2]{CS26} with help of \cite[Remark~2.1]{AHWZ26}. For the class needed here this also follows directly from Theorem~\ref{thm:bubble}. We need this compactness to get a gap which is the same for all equilibria.

\begin{proposition}[Compactness of low-energy critical equilibria]\label{prop:stationarycompact}
For every $E_0<\Eint$, the set $\mathcal S(E_0)$ of smooth even stationary densities at mass $8\pi$ with $J(f)\le E_0$ is compact in $C^n(\overline B)$ for every finite nonnegative integer $n$. Its elements have a common positive lower bound.
\end{proposition}
\begin{proof}
\emph{Step 1: a uniform bound.} Let us suppose that $\|f_k\|_\infty\to\infty$ for a sequence in $\mathcal S(E_0)$. Then the functions $\psi_k$ from Section~\ref{sec:formal} are unbounded, and by the results collected there a subsequence of $(f_k)$ concentrates either at the center or at an antipodal boundary pair. In the first case we would have $f_k\rightharpoonup8\pi\delta_0$, and Lemma~\ref{lem:int} would give $\liminf J(f_k)\ge\Eint>E_0$. In the second case we would have a concentration at a boundary pair at the fixed mass $8\pi$, which contradicts Theorem~\ref{thm:bubble}. Thus the densities in $\mathcal S(E_0)$ are uniformly bounded.
\newpar
\emph{Step 2: compactness and the lower bound.} For $f\in\mathcal S(E_0)$ the potential $V=Nf$ solves $-\Delta V=f-8$ with Neumann boundary conditions and mean value zero, and we have $f=8\pi e^V/\int_Be^V$. By Step~1 and the elliptic estimates the potentials are bounded in $W^{2,p}(B)$ for each finite $p$ and thus also in $C^{1,\beta}(\overline B)$ for each $0<\beta<1$. By the formula for $f$ the same is true for the densities. Now the Schauder estimates bound the potentials in $C^{3,\beta}(\overline B)$, and if we repeat this argument, we see that the potentials and the densities are bounded in $C^n(\overline B)$ for every $n$. In particular, $\|V\|_\infty\le C$ gives $f\ge8e^{-2C}$, which is the common positive lower bound. By the Arzel\`a--Ascoli theorem each sequence in $\mathcal S(E_0)$ has a subsequence which converges in $C^n(\overline B)$. Its limit is also even and stationary, and since $J$ is continuous with respect to uniform convergence, the energy of the limit is at most $E_0$. Therefore $\mathcal S(E_0)$ is compact.
\end{proof}

For the evolution we need a little bit more than Theorem~\ref{thm:H0}, namely that the energies of all even equilibria have a common positive distance to the level $\Ebd$.

\begin{theorem}[Stationary energy gap]\label{thm:gap}
There is a number $\eta>0$ such that
\[
 J(f)\ge\Ebd+\eta
 \quad\text{for every even stationary density $f$ of mass $8\pi$}.
\]
We may take $\eta=\min_{f\in\mathcal S(\Econst)}J(f)-\Ebd$. In particular,
$0<\eta\le\Econst-\Ebd<\Eint-\Ebd=16\pi(1-\log2)$.
\end{theorem}
\begin{proof}
The constant density $8$ belongs to $\mathcal S(\Econst)$, and $\Econst<\Eint$. Thus by Proposition~\ref{prop:stationarycompact} the set $\mathcal S(\Econst)$ is nonempty and compact. The minimum of the continuous functional $J$ on this set is attained. By Theorem~\ref{thm:H0} it is strictly larger than $\Ebd$. Every even equilibrium outside this set has an energy larger than $\Econst$. This proves the assertion.
\newpar
We can also see the role of the common lower bound in Proposition~\ref{prop:stationarycompact} directly from \eqref{eq:H0quant}. If $f\ge c_*>0$ for all $f\in\mathcal S(\Econst)$, then $F_f(s)\ge c_*s/8$ for $0\le s\le1$. Thus we have
\[
 \eta\ge\frac{\pi}{16}\int_0^1\left(\frac{c_*s}{8}\right)^2\dd s
       =\frac{\pi c_*^2}{3072}.
\]
The compactness argument does not give a numerical value for $c_*$.
\end{proof}

\begin{remark}[Symmetry of the minimizers]\label{rem:minsym}
The symmetry result in \cite[Theorem~2.4]{HL} gives us even more information. For the half-turn it says the following: Let $V\in C^2(\overline B)$ be an even solution of \eqref{eq:stationary} for which the second variation of $I(\lambda,\cdot)$ is nonnegative in the direction of every even function. Then $V$ is symmetric with respect to the line through the origin and any critical point of $V$ which is different from the origin. If $V$ is not constant, then its maximum and its minimum cannot both be attained only at the origin. Thus there is an extremal point $x\ne0$, and because of the Neumann condition it is a critical point of $V$ also in the case $x\in\partial B$. Since $V$ is even, it is then also symmetric with respect to the orthogonal line. This means that $V$ is $\mathsf D_2$-invariant after a rotation.
\newpar
Now let $f$ be one of the even minimizers of mass $\lambda<8\pi$ in Theorem~\ref{thm:limit}. As we have seen after \eqref{eq:potential-min}, the potential $V=Nf$ minimizes $I(\lambda,\cdot)$ among all even functions with mean value zero, so that its second variation is nonnegative. Therefore every even minimizer of mass $\lambda<8\pi$ is $\mathsf D_2$-symmetric after a rotation.
\newpar
Furthermore, the result can be applied to every even stationary density $f$ of mass $8\pi$ which is semistable in the full even class, i.e. for which the second variation of $J$ is nonnegative in the direction of every smooth even function $h$ with $\int_Bh=0$. To see this let $V=Nf$, let $\phi$ be a smooth even function with mean value zero, and let
\[
 c_\phi=\frac1{8\pi}\int_Bf\phi,\qquad h=f(\phi-c_\phi),\qquad A_\phi=\int_Bf(\phi-c_\phi)^2 .
\]
Then we have $\int_Bh=0$, $\int_Bh\phi=A_\phi$ and $\int_Bh^2/f=A_\phi$. The second variation of $J$ at $f$ in the direction $h$ is equal to $\int_Bh^2/f-\langle h,Nh\rangle$. Since it is nonnegative, we have $\|\nabla Nh\|_2^2=\langle h,Nh\rangle\le A_\phi$, and thus
\[
 A_\phi=\int_Bh\phi=\int_B\nabla Nh\cdot\nabla\phi\le A_\phi^{1/2}\,\|\nabla\phi\|_2 .
\]
This gives $\|\nabla\phi\|_2^2-A_\phi\ge0$, and the left-hand side is the second variation of $I(8\pi,\cdot)$ at $V$ in the direction $\phi$. Since $f$ is bounded, this is also true for all even $\phi\in H^1(B)$ with mean value zero. Therefore each of these steady states is $\mathsf D_2$-symmetric after a rotation, too.
\end{remark}

\section{Consequences for the Keller--Segel evolution}\label{sec:dynamics}
Let us now turn to the consequences for the time dependent problem. Along a smooth solution of \eqref{eq:KS}, the centered energy
decreases according to (compare \cite{Bi98,GZ,NSY})
\begin{equation}\label{eq:dissipation}
 \frac{\dd}{\dd t}\mathcal H_\varrho(u,w)
 =-\int_B u|\nabla(\log u-w)|^2-\varepsilon\int_B |w_t|^2 .
\end{equation}
The subtraction of the mean value of the signal does not change this identity because of $\int_Bw_t=0$, and it also holds in the elliptic case $\varepsilon=0$. For smooth nonnegative initial data we integrate it from positive times, where the density is positive, and use the continuity of $s\log s$ at zero. For $z=w-N_\varrho u$ we complete the square and get
\begin{equation}\label{eq:reduced-dynamic}
 \mathcal H_\varrho(u,w)
 =J_{\varrho,\lambda}(u)+\tfrac12\int_B(|\nabla z|^2+\varrho z^2)
 \ge J_{\varrho,\lambda}(u),
\end{equation}
where equality holds if and only if $w=N_\varrho u$. Thus we can compare the energy at the initial time with the energy which is needed for a concentration at a later time. In this way the two levels from Theorem~\ref{thm:sharp} become conditions on the initial data.
 
\begin{theorem}[Exclusion of complete interior concentration]\label{thm:B}
Let $(u_0,v_0)$ be smooth even initial data with $u_0\ge0$ and $\int_Bu_0=8\pi$. We set $w_0=v_0-\pi^{-1}\int_B v_0$ and denote by $[0,T_{\max})$ the maximal interval of existence of the classical solution. Here we consider the cases $\varepsilon>0$, $\varepsilon=0$ with $\varrho>0$, and for $\varepsilon=\varrho=0$ the elliptic equation for the centered signal. In the two elliptic cases the initial signal is determined by the initial density.
\begin{enumerate}[label=\textup{(\roman*)}]
\item If $\mathcal H_\varrho(u_0,w_0)<\Eint(\varrho)$, there is no sequence $t_k\uparrow T_{\max}$ with $u(t_k)\rightharpoonup 8\pi\delta_{x_0}$ for some $x_0\in B$.
\item If $u(t_k)\rightharpoonup4\pi(\delta_p+\delta_{-p})$ for some $p\in\partial B$ along some sequence $t_k\uparrow T_{\max}$, then we have $\mathcal H_\varrho(u_0,w_0)\ge \Ebd(\varrho)$.
\end{enumerate}
\end{theorem}

\begin{proof}
The system and the disc are invariant under the half-turn. Thus by the uniqueness of the classical solution $u(t)$ and $w(t)$ are even for all $t\in[0,T_{\max})$, and $u(t)$ has the mass $8\pi$. If the whole mass concentrates at a single point $x_0\in B$, then it also concentrates at $-x_0$, and therefore only $x_0=0$ is possible in (i).
\newpar
Now let $t_k\uparrow T_{\max}$ be a sequence as in (i) or (ii). By \eqref{eq:dissipation} the energy is nonincreasing in time, and by \eqref{eq:reduced-dynamic} it is not smaller than the reduced energy of the density. Therefore we have $\mathcal H_\varrho(u_0,w_0)\ge\mathcal H_\varrho(u(t_k),w(t_k))\ge J_{\varrho,8\pi}(u(t_k))$ for all $k$, and thus
\[
 \mathcal H_\varrho(u_0,w_0)\ge\liminf_{k\to\infty}
 J_{\varrho,8\pi}(u(t_k)).
\]
The densities $u(t_k)$ are even, have finite entropy and converge to $8\pi\delta_0$ resp. to $4\pi(\delta_p+\delta_{-p})$. By Theorem~\ref{thm:sharp} and Proposition~\ref{prop:screened} the right-hand side is at least $\Eint(\varrho)$ in case (i) and at least $\Ebd(\varrho)$ in case (ii). The first estimate contradicts the assumption in (i), and the second one is the assertion in (ii).
\end{proof}

\paragraph{Times with small dissipation.}
Before we study the behaviour for large times, we give two observations which we will also use for the mass $4\pi$. They do not need any symmetry. The ideas behind them are known: Gajewski and Zacharias \cite[Theorem~5.2]{GZ} proved for sufficiently small masses that the solution converges to a stationary pair along a sequence of times with small dissipation, and in \cite[Section~3]{Hor01Nonsym} the solution at such a time is compared with the solution at a neighbouring time. Here we have to repeat these arguments, since for the masses considered in this section we only know that the energy is bounded from below and that the entropies are bounded along a subsequence. Let $\varepsilon>0$ and $\varrho\ge0$, and let $(u,w)$ be a global solution of mass $\lambda>0$ whose centered energy is bounded from below. We write $\mathcal D(t)\ge0$ for the sum of the two integrals (with their coefficients) in $-\frac{\dd}{\dd t}\mathcal H_\varrho$ in \eqref{eq:dissipation}. For a sequence $t_j\to\infty$ we choose $s_j\in[t_j,t_j+1]$ with $\mathcal D(s_j)\le\int_{t_j}^{t_j+1}\mathcal D(s)\dd s$. This integral tends to zero, since the energy is bounded from below. The cell equation can be written as $u_t=\nabla\cdot(u\nabla(\log u-w))$. If we test it with $\phi\in C^1(\overline B)$, integrate over the time between $t_j$ and $s_j$ and use the Cauchy--Schwarz inequality together with $\int_Bu=\lambda$ and $|s_j-t_j|\le1$, we get
\begin{equation}\label{eq:time-bridge}
 \Big|\int_B\phi\,[u(s_j)-u(t_j)]\Big|
 \le\sqrt{\lambda}\|\nabla\phi\|_\infty
 \Big(\int_{t_j}^{t_j+1}\mathcal D(s)\dd s\Big)^{1/2}\to0 .
\end{equation}
Since the mass is conserved and every continuous function can be approximated by functions in $C^1(\overline B)$, this shows the following: If $u(s_j)\dd x$ converges weakly to a measure along a subsequence, then $u(t_j)\dd x$ converges to the same measure along this subsequence.
\newpar
Now let us suppose that along a subsequence the entropies of $u_j=u(s_j)$ are bounded from above. We show that a further subsequence converges to a stationary density and that the centered energies converge, too. Let $w_j=w(s_j)$. The definition of the centered energy gives
\[
 \tfrac12\int_B(|\nabla w_j|^2+\varrho w_j^2)
 =\mathcal H_\varrho(u_j,w_j)-\int_B u_j\log u_j+\int_B u_jw_j.
\]
We estimate the last term with help of the signal equation. For functions with mean value zero (which can change their sign) we also write $N_\varrho$ for the inverse of $-\Delta+\varrho$. Then we have
\[
 w_j=N_\varrho u_j-\varepsilon N_\varrho w_t(s_j),
 \qquad \|\varepsilon N_\varrho w_t(s_j)\|_{H^2}\to0 .
\]
The second relation holds because of $\varepsilon\|w_t(s_j)\|_2^2\le\mathcal D(s_j)\to0$ and the $H^2$ estimate for the Neumann problem. Since $N(x,y)$ is bounded from below, the correction kernel in Proposition~\ref{prop:screened} is bounded and $H^2(B)\hookrightarrow C(\overline B)$, this gives $w_j\ge-C$. If $\nabla w_j=0$, then we have $w_j=0$, since $w_j$ has the mean value zero. Otherwise we apply \eqref{eq:entropyineq} (with the mass $\lambda$ instead of $8\pi$) to $w_j/\|\nabla w_j\|_2$ and use the upper bound for the entropies. In both cases we get $\int_B u_j|w_j|\le C\|\nabla w_j\|_2$. The energy is nonincreasing, and by Jensen's inequality the entropies are bounded from below. Therefore the identity above gives $\frac12\|\nabla w_j\|_2^2\le C+C\|\nabla w_j\|_2$, and thus $\|w_j\|_{H^1}\le C$.
\newpar
As in the proof of \cite[Theorem~5.2]{GZ} we now consider the functions $z_j=\sqrt{u_j}\,e^{-w_j/2}$. They satisfy
\[
 \|z_j\|_2^2\le C\lambda,\qquad
 4\|\nabla z_j\|_2^2
 =\int_B e^{-w_j}u_j|\nabla(\log u_j-w_j)|^2
 \le C\mathcal D(s_j)\to0 .
\]
By Poincar\'e's inequality we get $z_j\to c$ in $H^1(B)$ for a subsequence and a constant $c\ge0$, and we may assume that $w_j\to w$ almost everywhere. For every finite $q\ge1$ the Moser--Trudinger inequality bounds $e^{w_j}$ in $L^{2q}$, and thus $e^{w_j}\to e^w$ in $L^q$. Together with the Sobolev embeddings in two dimensions this gives $u_j=z_j^2e^{w_j}\to f=c^2e^w$ in $L^2$. Since the mass is conserved, we have $c>0$. The formula for $w_j$ now gives $w_j\to N_\varrho f=w$ in $H^2$. By elliptic regularity $f$ and $w$ are smooth, and because of $\nabla f=f\nabla w$ the pair $(f,w)$ is stationary. Since $|s\log s|\le C(1+s^{3/2})$ for $s\ge0$, the entropies converge, too. The other terms of the energy converge, since $u_j\to f$ in $L^2$ and $w_j\to w$ in $H^2$. As the energy is nonincreasing in time, its limit for $t\to\infty$ exists and is equal to the limit along the times $s_j$. Therefore we have
\begin{equation}\label{eq:stationary-limit}
 J_{\varrho,\lambda}(f)=\mathcal H_\varrho(f,w)
 =\lim_{t\to\infty}\mathcal H_\varrho(u(t),w(t)).
\end{equation}
If both initial functions have a common symmetry, then the stationary pair has the same symmetry.
\newpar
Now let us consider even solutions of mass $8\pi$. For $\varepsilon>0$ they exist globally in time. This has been proved in \cite[Corollary~1.6(iii)]{PRM26}, where the mean-free system is treated in Remark~5.1. (The reason is that a positive amount of mass remains outside of the singular set at a finite blow-up time, whereas for an even solution the singular set would need at least the whole mass $8\pi$.) Therefore only the behaviour as $t\to\infty$ is of interest here, and for this we use the three cases of Lemma~\ref{lem:compact}. Because of the energy gap in Theorem~\ref{thm:gap} there is no equilibrium with a sufficiently small energy. Thus for these initial energies only the concentration at two opposite boundary points remains.

\begin{theorem}[Boundary concentration in infinite time]\label{thm:E}
Let $\varrho=0$ and $\varepsilon>0$, so that by \cite[Corollary~1.6(iii) and Remark~5.1]{PRM26} the solution of \eqref{eq:KS} exists globally in time for every smooth even initial pair on $B$ with $u_0\ge0$ and $\int_Bu_0=8\pi$. Let $\eta$ be the energy gap from Theorem~\ref{thm:gap}. Then there are explicit smooth even data of this mass with
\[
 \E(u_0,w_0)<\Ebd+\eta.
\]
For all smooth even initial data of this mass with $\E(u_0,w_0)<\Ebd+\eta$ and for every sequence $t_j\to\infty$ there are a subsequence and a point $p\in\partial B$ such that
\[
 u(t_j)\dd x\rightharpoonup4\pi(\delta_p+\delta_{-p}).
\]
Thus we have $\|u(t)\|_q\to\infty$ as $t\to\infty$ for every $1<q\le\infty$. If both initial functions are invariant under the reflections across the two coordinate axes, then $u(t)\dd x$ converges to one such measure as $t\to\infty$.
\end{theorem}

\begin{proof}
As in the proof of Theorem~\ref{thm:B} the functions $u(t)$ and $w(t)$ are even for all $t\ge0$.
\newpar
\emph{Initial data.} We take $u_0=f_\sigma$ and $w_0=N f_\sigma$. These functions are even and smooth up to the boundary, and by \eqref{eq:EJ} and Lemma~\ref{lem:liouville}(iv) we have $\E(u_0,w_0)=J(f_\sigma)\to \Ebd$ as $\sigma\to0$. Thus the energy is smaller than $\Ebd+\eta$ if $\sigma$ is small. If one wants to have strictly positive data which satisfy the boundary condition, one can replace $f_\sigma$ by $e^{t_0\Delta_N}f_\sigma$ with a small time $t_0>0$, where $\Delta_N$ denotes the Neumann Laplacian. This preserves the mass and the evenness, and since $e^{t_0\Delta_N}f_\sigma\to f_\sigma$ uniformly as $t_0\to0$, the energy depends continuously on $t_0$.
\newpar
\emph{Concentration.} Now let $\E(u_0,w_0)<\Ebd+\eta$ and let $t_j\to\infty$. By \eqref{eq:reduced-dynamic} and \eqref{eq:even-lower} the energy is bounded from below, so that we can choose the times $s_j\in[t_j,t_j+1]$ as in \eqref{eq:time-bridge}. The densities $u(s_j)$ belong to $\K$ and satisfy $J(u(s_j))\le\E(u_0,w_0)<\Ebd+\eta$. Thus we can apply Lemma~\ref{lem:compact}, and for a subsequence one of the three cases occurs.
\newpar
In case (i) the entropies of $u(s_j)$ are bounded. Then \eqref{eq:stationary-limit} would give a smooth even stationary density $f$ of mass $8\pi$ with $J(f)=\lim\E(u(t),w(t))\le\E(u_0,w_0)<\Ebd+\eta$, which contradicts Theorem~\ref{thm:gap}. In case (ii) we would have $\Eint\le\liminf J(u(s_j))\le\E(u_0,w_0)<\Ebd+\eta$. This is not possible because of $\eta<16\pi(1-\log2)=\Eint-\Ebd$. Therefore case (iii) holds, i.e. $u(s_j)\dd x\rightharpoonup4\pi(\delta_p+\delta_{-p})$ for some $p\in\partial B$, and by \eqref{eq:time-bridge} the densities $u(t_j)$ have the same limit.
\newpar
\emph{Unbounded norms.} Let us suppose that for some $1<q\le\infty$ the norms $\|u(t_j)\|_q$ are bounded for a sequence $t_j\to\infty$. By H\"older's inequality the mass of $u(t_j)$ in every disc of radius $r$ is at most $C(\pi r^2)^{1-1/q}$, where $1/q=0$ for $q=\infty$. This bound does not depend on $j$ and tends to zero as $r\downarrow0$. Therefore no weak limit of $u(t_j)\dd x$ can have a point mass, which contradicts the result that we have just proved. Thus we have $\|u(t)\|_q\to\infty$ as $t\to\infty$.
\newpar
\emph{Symmetric data.} Let both initial functions be $\mathsf D_2$-invariant. Then the solution is $\mathsf D_2$-invariant for all times, and so are all limiting measures. A pair $\pm p$ is only invariant under both reflections if it lies on one of the coordinate axes. Thus only the two pairs $\pm e_1$ and $\pm e_2$ with $e_2=(0,1)$ are possible as limits. We distinguish them by the function
\[
 h(t)=\int_B (x_1^2-x_2^2)\,u(x,t)\dd x .
\]
It is continuous, and along a sequence of times for which $u(t_j)\dd x$ converges to the first resp. the second pair it tends to $8\pi$ resp. to $-8\pi$. If both pairs occurred as limits for sequences of times tending to infinity, then by the intermediate value theorem there would be a sequence of times tending to infinity with $h(t)=0$. A subsequence of the corresponding densities would converge to one of the two pairs, and this is a contradiction. Thus only one pair occurs. Since the set of positive measures with a fixed mass on $\overline B$ is weakly compact and every convergent sequence has the same limit, $u(t)\dd x$ converges to this pair as $t\to\infty$.
\end{proof}

Let us add three remarks on this result. First, the theorem of Horstmann and Wang \cite{HW01} assumes that the normalized mass lies in $(4\pi,\infty)\setminus 4\pi\N$. At the critical mass, which we consider here, Theorem~\ref{thm:gap} gives the lower bound for the stationary energies which is needed in their argument, and by \eqref{eq:pairexp} the pairs $(f_\sigma,Nf_\sigma)$ have energies strictly between $\Ebd$ and $\Ebd+\eta$ for all sufficiently small $\sigma>0$. Second, by \eqref{eq:reduced-dynamic} and Theorem~\ref{thm:H0} there are no even initial data of mass $8\pi$ with $\E(u_0,w_0)\le\Ebd$. Third, let $f_\delta=g_{8\pi+\delta}$ be the radial density from Proposition~\ref{prop:supercriticalcentre}. If a solution of mass $8\pi+\delta$ has an initial energy strictly below $J_{8\pi+\delta}(f_\delta)$, then by \eqref{eq:dissipation} and \eqref{eq:reduced-dynamic} its density cannot converge uniformly to $f_\delta$ along any sequence of times.
\newpar
Let us compare the second remark with the results in \cite{Hor02,HW01}. For the masses in $(4\pi,\infty)\setminus4\pi\N$ which are considered in \cite{HW01} the energies of the stationary solutions are bounded from below. On the other hand, without a symmetry assumption the energy is not bounded from below for these masses, since more than the mass $4\pi$ can concentrate at one boundary point. Horstmann and Wang explicitly construct initial data for which the Lyapunov functional is strictly smaller than its values at all stationary solutions. This is also true for the result in \cite{Hor02} on radially symmetric solutions in a disc: There the masses in $(8\pi,\infty)\setminus8\pi\N$ are considered, for which the energies of the radially symmetric stationary solutions are bounded from below \cite[Lemma~3]{Hor02}, and radially symmetric initial data with a smaller energy are given explicitly, too. In the same way we find even data with an energy below all even stationary energies for each mass above $8\pi$ (see Corollary~\ref{cor:supercritical-parabolic}). For even data of a mass $\lambda<8\pi$ such data do not exist, since the infimum of the energy is attained at a stationary density by Theorem~\ref{thm:limit}. At the critical mass the infimum $\Emin_{\mathrm c}$ is finite, too, but it is not attained. Therefore we find such data in this case, too, although their energies are always larger than $\Ebd$.
\newpar
Let us also compare Theorem~\ref{thm:E} with the known results on blow-up in infinite time. According to \cite[Remark~1.2]{Mi20} Mizoguchi and Winkler excluded it in \cite{MWb} for radial solutions in their proof of the energy criterion mentioned in Section~\ref{sec:previous}. On the other hand, Winkler \cite[p.~8037]{Wi19} remarks that for this type of system blow-up in infinite time seems to be restricted to solutions at precisely critical mass levels. This is no contradiction to Theorem~\ref{thm:E}. The solutions considered there have the critical mass $8\pi$, and data with an energy below $\Ebd+\eta$ cannot be radial: By \cite[Corollary~4.7]{MLL26} each continuous radial density of mass $8\pi$ has at least the energy $\Econst$ of the constant density, and Theorem~\ref{thm:gap} gives $\Econst\ge\Ebd+\eta$.

\paragraph{The mean-subtracted elliptic problem.}
For $\varepsilon=\varrho=0$ the global existence for smooth even densities of
mass $8\pi$ follows from \cite[Theorem~4]{OSS07}. By this theorem the blow-up
set $S$ at a finite maximal time satisfies
$2\,\#(S\cap B)+\#(S\cap\partial B)<2$. Thus $S$ would consist of a single
boundary point, which contradicts the evenness (compare also
\cite[Remark~5.1]{PRM26}). The
unboundedness conclusion of
Theorem~\ref{thm:E} holds for the elliptic signal as well. In this case a
uniform bound for $u$ gives a uniform $W^{2,p}$ bound for $w=Nu$ for
each finite $p>1$, and the rest of the argument remains the same.
\newpar
For the elliptic signal known results also describe how these solutions
concentrate. If a global solution of mass in $4\pi\N$ is unbounded and
its energy is bounded from below, then there is a sequence $t_k\to\infty$ such
that $u(t_k)\dd x$ converges weakly to a sum of point masses $8\pi$ in $B$ and
$4\pi$ on $\partial B$, without a residual density \cite[Theorem~2 and
p.~608]{Suz15b} (compare the proof of \cite[Theorem~12]{OSS07}). For even
solutions of mass $8\pi$ the energy is bounded from below by
\eqref{eq:even-lower}. Thus for data with an initial energy below $\Ebd+\eta$
the evenness and Theorem~\ref{thm:B}(i) give
$u(t_k)\rightharpoonup4\pi(\delta_p+\delta_{-p})$ for some $p\in\partial B$.
\newpar
Now let us come to the masses above $8\pi$. Here we follow the arguments of Horstmann and Wang \cite{HW01}, of \cite{Hor02} and of \cite{Hor01Nonsym} (see Lemma~2 and Remark~6 there): If the density stays bounded, then the solution comes close to a stationary solution whose energy is not larger than the initial energy. Thus initial data with an energy below the energies of all stationary solutions lead to an unbounded density. The following corollary differs from the result in \cite{HW01} in two points. First, we stay in the class of even data. Therefore we need a concentration at two opposite boundary points to get a low energy, and the threshold is $8\pi$ instead of $4\pi$. Second, the masses in $4\pi\N$ are also admitted, since by a result of Choi and Seo \cite[Proposition~6.2]{CS26} the stationary densities of a fixed mass on the disc form a compact set. By \eqref{eq:supercritical-unbounded} the infimum of the energy over all even densities is $-\infty$ for these masses. Thus we can always find such initial data. Let us remark that for masses in $(8\pi,\infty)\setminus8\pi\N$ the existence of even data with an unbounded density is already known from \cite{Hor02}, since radially symmetric data are even. There the initial energy is compared with the energies of the radially symmetric stationary solutions, and the explicit data concentrate at the center. Here we compare with all even stationary solutions, and the data in the proof below concentrate at two opposite boundary points.

\begin{corollary}[Low-energy data above the critical mass]\label{cor:supercritical-parabolic}
Let $\varrho=0$ and $\lambda>8\pi$, and let $\Emin_{\mathrm{st}}(\lambda)$ be
the infimum of $J_\lambda$ over smooth even stationary densities of mass
$\lambda$ on $B$. This infimum is finite and attained. For every
$\varepsilon>0$ there are smooth positive even data with
$\E(u_0,w_0)<\Emin_{\mathrm{st}}(\lambda)$. For every smooth even pair which satisfies this strict inequality the density becomes unbounded along a sequence of times which tends to the maximal time of existence. This time may be finite or infinite.
\end{corollary}

\begin{proof}
\emph{Step 1: the number $\Emin_{\mathrm{st}}(\lambda)$.} Of course the constant density is a stationary density, so that the infimum is taken over a nonempty set. By \cite[Proposition~6.2]{CS26} the set of all stationary densities of mass $\lambda$ is compact for each fixed $\lambda>0$, since the curvature of the boundary of the disc is strictly positive. (There the densities are normalized such that they have the mass one, so that $f/\lambda$ is the density and $\lambda$ is the parameter.) This is also true for $\lambda\in4\pi\N$. The even stationary densities form a closed subset, and the energy $J_\lambda$ is continuous on it with respect to uniform convergence. Therefore the infimum is finite and attained. Let us remark that this argument only gives compactness for a fixed mass.
\newpar
\emph{Step 2: initial data with low energy.} We put $\Theta=\lambda/(8\pi)>1$. By \eqref{eq:supercritical-unbounded} we have $J_\lambda(\Theta f_\sigma)\to-\infty$ as $\sigma\downarrow0$. Thus the pair $(\Theta f_\sigma,N(\Theta f_\sigma))$, whose centered energy is $J_\lambda(\Theta f_\sigma)$, has an energy below $\Emin_{\mathrm{st}}(\lambda)$ if $\sigma$ is small. (In \cite[Lemma~2]{Hor01Nonsym} the same is done with explicit functions which concentrate at one single boundary point, and in \cite[Lemma~2]{Hor02} with radially symmetric functions which concentrate at the center.) If we apply the Neumann heat semigroup to this density for a short time and then take its potential, we get smooth positive even data with the same property as in the proof of Theorem~\ref{thm:E}.
\newpar
\emph{Step 3: the density is unbounded.} Now let $(u_0,w_0)$ be a smooth even pair with $\E(u_0,w_0)<\Emin_{\mathrm{st}}(\lambda)$, and let us suppose that the density stays uniformly bounded up to the maximal time. Then the solution is global by the continuation criterion, and the entropies of $u(t)$ are bounded. By \eqref{eq:Nbounds} the integrals $\int_B|N(x,y)|\dd y$ are bounded uniformly in $x$. Thus $J_\lambda(u(t))$ is bounded, too, and \eqref{eq:reduced-dynamic} gives a lower bound for the centered energy. Therefore we can use \eqref{eq:stationary-limit}, and as in \cite{HW01} we get a smooth even stationary density $f$ of mass $\lambda$ with $J_\lambda(f)\le\E(u_0,w_0)<\Emin_{\mathrm{st}}(\lambda)$.
This contradicts the definition of $\Emin_{\mathrm{st}}(\lambda)$. Thus the density is unbounded on $[0,T_{\max})$. Since it is bounded on each compact time interval in $[0,T_{\max})$, there is a sequence of times which tends to $T_{\max}$ and along which $\|u(t)\|_\infty$ tends to infinity.
\end{proof}

This also answers a question from \cite{Hor02} for the system without degradation on the disc. In \cite[Theorem~2]{Hor02} the masses in $8\pi\N$ had to be excluded for technical reasons, although it was expected there (see \cite[p.~464]{Hor02}) that the condition $\lambda>8\pi$ is already sufficient. By \cite[Lemma~2]{Hor02} there are radially symmetric functions with arbitrarily low energy for each mass $\lambda>8\pi$. If we regularize the corresponding densities as in Step~2 of the proof, we get smooth radially symmetric data with $\E(u_0,w_0)<\Emin_{\mathrm{st}}(\lambda)$. Since these data are even, Corollary~\ref{cor:supercritical-parabolic} shows that the density becomes unbounded in finite or infinite time, and this also holds for the masses in $8\pi\N$.
\newpar
Let us remark that for $\varepsilon>0$ the density cannot become unbounded without the signal: If $u$ is unbounded up to the maximal time $T_{\max}\le\infty$, then $u$ and the positive part of the centered signal $w$ have at least one common blow-up point \cite[Proposition~2]{Hor01Nonsym}. This applies to all solutions with an unbounded density in this section.

\subsection{One boundary point at mass \texorpdfstring{$4\pi$}{4 pi}}
Finally, we apply the same ideas to one single boundary peak. By Section~\ref{sec:outline} it needs the mass $4\pi$, and we do not assume any symmetry. For this mass the identity \eqref{eq:dblJ} gives a strict lower bound for the energy of each density. Therefore we can compare with the stationary energies without any further assumption. For the parabolic--elliptic mean-free system on the disc Choi and Seo \cite[Theorem~8.2]{CS26} proved that at this mass the solutions for generic initial data concentrate at the boundary as $t\to\infty$. For the parabolic signal they showed that all equilibria on the disc are linearly unstable at this mass \cite[Proposition~A.1(i)]{CS26}, whereas the behaviour of the solutions for large times is left open there. In the following theorem we construct solutions for the parabolic signal which concentrate at a prescribed boundary point.

\begin{theorem}[Concentration in infinite time at one boundary point]\label{thm:single}
There is $\varrho_*>0$ such that for all $0\le\varrho<\varrho_*$, $\varepsilon>0$ and $p\in\partial B$ there are smooth positive initial data with $\int_Bu_0=4\pi$ and homogeneous Neumann conditions, for which the solution exists globally and satisfies
\[
 u(t)\dd x\rightharpoonup4\pi\delta_p\quad(t\to\infty),
 \qquad \|u(t)\|_q\longrightarrow\infty\quad(1<q\le\infty).
\]
\end{theorem}

\begin{proof}
Let us first explain the idea of the proof. For the mass $4\pi$ the energy of every density is larger than the level $\mathsf B_4$ of a concentration at one boundary point. First we prove this and give explicit densities whose energies tend to $\mathsf B_4$. Then we show that the energies of all stationary densities have a common positive distance to $\mathsf B_4$, also for small degradation rates. If we start with an energy which is close enough to $\mathsf B_4$, the solution therefore cannot approach an equilibrium, and only the concentration at a boundary point remains.
\newpar
\emph{A lower bound for the energy.}
Let $f$ be a density of mass $4\pi$ and finite entropy. Its extension $\hat f$ has the mass $8\pi$, and the coefficient of the logarithmic moment in \eqref{eq:dblJ} is equal to zero. By \eqref{eq:HLS} for the mass $8\pi$ we have $\frac12\Bc(\hat f)\ge4\pi(\log8-1)$. Because of $-\int_B|x|^2f=-4\pi+\int_B(1-|x|^2)f$ this gives
\begin{equation}\label{eq:single-lower}
 J_{4\pi}(f)=\tfrac12\Bc(\hat f)-\int_B |x|^2f+3\pi
 \ \ge\ \mathsf B_4+\int_B(1-|x|^2)f,\qquad
 \mathsf B_4=4\pi\log8-5\pi .
\end{equation}
For $p_0\in\partial B$, $0<a<1$ and $s^2=1-a^2$ we put
\[
 F_a(x)=\frac{8s^2}{(s^2+|x-ap_0|^2)^2}.
\]
Because of $s^2+|x-ap_0|^2=1+|x|^2-2a x\cdot p_0$ we have $F_a(x^*)|x|^{-4}=F_a(x)$. Since $F_a$ has the mass $8\pi$ on $\R^2$, its restriction to $B$ has the mass $4\pi$, and $F_a$ is the extension of this restriction. By the condition for equality in \eqref{eq:HLS} we therefore have equality in \eqref{eq:single-lower} for this density, i.e. $J_{4\pi}(F_a)=\mathsf B_4+\int_B(1-|x|^2)F_a$. As $a\uparrow1$, the mass outside of every neighbourhood of $p_0$ tends to zero, and the weight $1-|x|^2$ vanishes at $p_0$. Thus we have $J_{4\pi}(F_a)\to \mathsf B_4$.
\newpar
\emph{The energies of the stationary densities.}
For $\varrho=0$ the equilibria of this fixed mass form a compact set by \cite[Proposition~6.2]{CS26}. By \eqref{eq:single-lower} the energy of each of them is strictly larger than $\mathsf B_4$, since $\int_B(1-|x|^2)f$ is positive. Thus the minimum of their energies is strictly larger than $\mathsf B_4$, too. Now we have to show that such a gap also exists uniformly as $\varrho\downarrow0$. For this we need a uniform bound for the stationary densities.
\newpar
Let us suppose that there are $\varrho_j\downarrow0$ and stationary densities $f_j$ of mass $4\pi$ for these degradation rates with $\|f_j\|_\infty\to\infty$. We write $V_j=Nf_j$, $w_j=N_{\varrho_j}f_j$ and $b_j=V_j-w_j$. If we subtract the equations $-\Delta V_j=f_j-4$ and $-\Delta w_j+\varrho_jw_j=f_j-4$, we get $-\Delta b_j=\varrho_jw_j$, i.e. $b_j=\varrho_jNw_j$. Since the kernel $N(x,y)$ only has a logarithmic singularity and $f_j$ has a fixed mass, we have $\|V_j\|_q\le C_q$ for every finite $q$. Because of $w_j=(\Id+\varrho_jN)^{-1}V_j$ we have $\|w_j\|_2\le\|V_j\|_2$, and thus $\|b_j\|_{H^2}\le C\varrho_j$. Therefore $w_j=V_j-b_j$ is bounded in each finite $L^q$, and the $W^{2,q}$ estimate with $q>2$ gives
\[
 \|b_j\|_{C^1}\le C\varrho_j,\qquad
 f_j=4\pi e^{V_j-b_j}/Z_j,\qquad Z_j=\int_B e^{V_j-b_j}.
\]
As in Section~\ref{sec:formal} we extend the potentials by inversion in the unit circle and denote the extended functions by hats. With $A$ and $g_0$ from that section the function $\psi_j=\hat V_j-\log(2Z_j)$ satisfies
\[
 -\Delta_{g_0}\psi_j=8\pi\Big(Ae^{-\hat b_j}e^{\psi_j}-\frac A{2\pi}\Big),
 \qquad \int_{\Sph}Ae^{-\hat b_j}e^{\psi_j}\dd v_{g_0}=1 .
\]
To see this we use that the source of $V_j$ is $f_j-4$ and that because of the Neumann conditions the unit circle gives no additional term in the equation. The weights $Ae^{-\hat b_j}$ have a uniform positive lower bound, and they are uniformly bounded and uniformly Lipschitz continuous. Since $\|f_j\|_\infty\to\infty$, we have $\max\psi_j\to\infty$. By \cite[Theorem~0.2]{Li} there are finitely many concentration points for a subsequence, and each of them carries the mass $8\pi$ of $\hat f_j$. As the total mass of $\hat f_j$ is $8\pi$, there is exactly one concentration point. The functions $\psi_j$ are invariant under the inversion, and thus the inversion maps this point onto itself, i.e. it lies on the unit circle.
\newpar
Because of $\psi_j(x^*)=\psi_j(x)$ there is a maximum point $\hat x_j\in\overline B$ of $\psi_j$, and it tends to the concentration point. We put $\mu_j=\exp(-\psi_j(\hat x_j)/2)$ and $p_j=\hat x_j/|\hat x_j|\in\partial B$. The pointwise estimate in \cite[Theorem~0.2]{Li} gives $|\psi_j(x)-\psi_j(\hat x_j)+2\log(1+|x-\hat x_j|^2/\mu_j^2)|\le C$ near the concentration point. Since $\psi_j(\hat x_j^*)=\psi_j(\hat x_j)$, this estimate for $x=\hat x_j^*$ gives $|\hat x_j-\hat x_j^*|\le C\mu_j$, and thus $|\hat x_j-p_j|\le C\mu_j$ (compare Lemma~\ref{lem:decay}(iii)). Therefore we can replace $\hat x_j$ by $p_j$ in this estimate. Since $f_j$ is equal to $e^{\psi_j}$ times a factor which is bounded from above and from below by positive constants, for some fixed small $r>0$ we have
\[
 C^{-1}\frac{\mu_j^2}{(\mu_j^2+|x-p_j|^2)^2}
 \le f_j(x)\le C\frac{\mu_j^2}{(\mu_j^2+|x-p_j|^2)^2}
 \quad (x\in B\cap B_r(p_j)).
\]
In the rest of $B$ we have $f_j\le C\mu_j^2$, since by the same theorem $\psi_j=-\psi_j(\hat x_j)+O(1)$ holds away from the concentration point. This gives
\[
 \int_B|x-p_j|f_j\le C\mu_j,\qquad
 \int_B (1-|x|^2)(p_j\cdot x) f_j\ge c\mu_j .
\]
The first estimate follows with the substitution $x=p_j+\mu_j\zeta$ from the upper bound for $f_j$, since $|\zeta|(1+|\zeta|^2)^{-2}$ is integrable. For the second one we first consider the disc $B_{\mu_j/2}((1-2\mu_j)p_j)$. There we have $f_j\ge c\mu_j^{-2}$ by the lower bound, $1-|x|^2\ge c\mu_j$ and $p_j\cdot x\ge1/2$, and the area of this disc is $\pi\mu_j^2/4$. Thus it contributes at least $c\mu_j$. In the rest of the half-disc $\{p_j\cdot x>0\}$ the integrand is nonnegative, and the half-disc in which $p_j\cdot x$ is negative only contributes $O(\mu_j^2)$.
\newpar
Now let us consider the field $Y_{p_j}$ from Lemma~\ref{lem:field}. It is tangential to the unit circle and vanishes at $p_j$. As in the proof of Theorem~\ref{thm:bubble} we compute the integral of $f_jY_{p_j}\cdot\nabla V_j$ in two ways. Because of $\nabla f_j=f_j\nabla(V_j-b_j)$ an integration by parts and Lemma~\ref{lem:field}(i) give us
\[
 \int_Bf_jY_{p_j}\cdot\nabla V_j=-\int_Bf_j\Div Y_{p_j}+\int_Bf_jY_{p_j}\cdot\nabla b_j
 =4\int_B(p_j\cdot x)f_j+\int_Bf_jY_{p_j}\cdot\nabla b_j .
\]
Here there is no boundary term, since $Y_{p_j}$ is tangential to the unit circle. On the other hand, $f_j$ has the mass $4\pi$, and the formula after Lemma~\ref{lem:field} with $\lambda=4\pi$ gives
\[
 \int_Bf_jY_{p_j}\cdot\nabla V_j=4\int_B(p_j\cdot x)f_j+2\int_B(1-|x|^2)(p_j\cdot x)f_j .
\]
For the mass $4\pi$ the first terms on the right-hand sides of both identities are equal, and thus we have
\[
 2\int_B(1-|x|^2)(p_j\cdot x)f_j=\int_Bf_jY_{p_j}\cdot\nabla b_j .
\]
Because of $Y_{p_j}(p_j)=0$ we have $|Y_{p_j}(x)|\le C|x-p_j|$. Thus the right-hand side is at most $C\varrho_j\int_B|x-p_j|f_j\le C\varrho_j\mu_j$, whereas the left-hand side is at least $2c\mu_j$. Since $\varrho_j\to0$, this is a contradiction for large $j$.
\newpar
This shows that there are $\varrho_0>0$ and $K>0$ such that all stationary densities of mass $4\pi$ with degradation rates $0\le\varrho\le\varrho_0$ are bounded by $K$. We may assume that $K>1$. The strip $\{1-1/K<|x|<1\}$ has at most the area $2\pi/K$, and therefore it contains at most the mass $2\pi$ of each of these densities. In the rest of the disc we have $1-|x|^2\ge1/K$. Thus \eqref{eq:single-lower} gives $J_{4\pi}(f)\ge \mathsf B_4+2\pi/K$, and with $d=\pi/K>0$ we have $J_{4\pi}(f)\ge \mathsf B_4+2d$ for every such equilibrium. The computation with the resolvent in the proof of Proposition~\ref{prop:screened} is also valid for this mass and gives for every density of mass $4\pi$
\[
 0\le J_{\varrho,4\pi}(f)-J_{4\pi}(f)
 \le \tfrac12(4\pi)^2 K_N\varrho .
\]
Here the lower bound holds, since the quadratic form is nonnegative. Thus we have $J_{\varrho,4\pi}(f)\ge \mathsf B_4+2d$ for every equilibrium with degradation rate $\varrho$. We choose $\varrho_*\le\varrho_0$ so small that the correction $\tfrac12(4\pi)^2K_N\varrho$ is less than $d/2$ for all $0\le\varrho<\varrho_*$.
\newpar
\emph{The initial data.}
We choose $a$ so close to one and after this the time $t_0>0$ so small that $u_0=e^{t_0\Delta_N}F_a$ satisfies $J_{4\pi}(u_0)<\mathsf B_4+d/2$. This is possible, since for a fixed smooth density the energy is continuous along the Neumann heat flow. The density $u_0$ is smooth and positive, has the mass $4\pi$ and satisfies the Neumann condition. We set $w_0=N_\varrho u_0$ and add a constant to get a positive initial signal. By \eqref{eq:reduced-dynamic} the centered energy at the initial time is equal to $J_{\varrho,4\pi}(u_0)<J_{4\pi}(u_0)+d/2<\mathsf B_4+d$. Furthermore, it always stays above $\mathsf B_4$, since \eqref{eq:reduced-dynamic} and \eqref{eq:single-lower} give $\mathcal H_\varrho(u,w)\ge J_{\varrho,4\pi}(u)\ge J_{4\pi}(u)>\mathsf B_4$. By \cite[Corollary~1.6 and Remark~5.1]{PRM26} the solution exists globally.
\newpar
\emph{Bounded entropy or a point mass.} Let $t_j\to\infty$, and let $s_j$ be chosen as in \eqref{eq:time-bridge}. The energies $J_{4\pi}(u(s_j))$ are bounded from above by $\mathsf B_4+d$. We claim that for a subsequence either $u(s_j)\dd x$ converges to a point mass $4\pi$ at a boundary point, or the entropies of $u(s_j)$ are bounded. To see this we modify the proof of Lemma~\ref{lem:compact}. Let us consider a weak limit which is not a point mass $4\pi$ at a boundary point. Since the total mass is $4\pi$, all of its point masses are less than $8\pi$ in $B$ and less than $4\pi$ on $\partial B$. Let us suppose that there is a point $x_0$ with a positive mass. We cut the densities around this point with help of Lemma~\ref{lem:cut}. The remaining density has a mass $m=4\pi\Theta$ with $0\le\Theta\le1$. For $\Theta>0$ we write it as $\Theta g$ with a density $g$ of mass $4\pi$. As in \eqref{eq:scaling} we have
\[
 J_{4\pi\Theta}(\Theta g)=\Theta(1-\Theta)\int_Bg\log g+\Theta^2J_{4\pi}(g)+4\pi\Theta\log\Theta ,
\]
and by \eqref{eq:single-lower} and Jensen's inequality this is bounded from below uniformly in $\Theta$, where no symmetry is needed. By \eqref{eq:cut} the interaction of both parts is bounded from above. Thus Lemma~\ref{lem:self}(ii) bounds the entropy on a small disc around $x_0$ as in \eqref{eq:atom-entropy}, and as in Step~1 of the proof of Lemma~\ref{lem:compact} this contradicts the positive mass at $x_0$. If the limit has no point masses, then the covering and the estimate \eqref{eq:neardiag} in Step~2 of the proof of Lemma~\ref{lem:compact} can be used without any change, and the entropies are bounded.
\newpar
\emph{The limiting measure.} If the entropies of $u(s_j)$ were bounded for a subsequence, then \eqref{eq:stationary-limit} would give a stationary density $f$ of mass $4\pi$ with $J_{\varrho,4\pi}(f)\le\mathcal H_\varrho(u_0,w_0)<\mathsf B_4+d$. This is not possible, since we have shown that $J_{\varrho,4\pi}(f)\ge \mathsf B_4+2d$ holds for all these densities. Thus every limit is a point mass $4\pi$ at a boundary point, and by \eqref{eq:time-bridge} this is also true for the densities $u(t_j)$. Both initial functions are invariant under the reflection across the line through $p_0$ and $-p_0$, and by the uniqueness of the solution this is true for all times. Therefore the limiting points have to lie on this line, and only the two measures $4\pi\delta_{p_0}$ and $4\pi\delta_{-p_0}$ are possible. The set of all limiting measures is connected, since it is the intersection of the decreasing sequence of the compact connected closures of $\{u(t)\dd x:t\ge k\}$, $k\in\N$, in the weak topology on the positive measures of mass $4\pi$ on $\overline B$. Thus exactly one of the two measures occurs, and $u(t)\dd x$ converges to it. By a rotation we get every prescribed point $p$. Finally, if for some $1<q\le\infty$ the $L^q$ norm stayed bounded along a sequence of times which tends to infinity, then H\"older's inequality would exclude this point mass as in the proof of Theorem~\ref{thm:E}. Thus we have $\|u(t)\|_q\to\infty$ as $t\to\infty$.
\end{proof}

\section{Further questions}\label{sec:open}
Of course the results of the present paper leave some questions open. The first one concerns the remainder in \eqref{eq:H0quant}. If $c_{\rm opt}$ denotes the largest constant for which $J(f)-\Ebd\ge c_{\rm opt}\int_0^1 F_f^2$ for all $f\in\K$, then
\[
 \frac{\pi}{16}\le c_{\rm opt}\le 3(\Econst-\Ebd).
\]
The lower bound follows from the theorem and the upper bound from the constant density $8$, for which $F_f(s)=s$. Is the optimal coefficient attained by a density? Let us mention that also for a related problem on the sphere there is no minimizer: Gui, Hu and Xie \cite[Theorem~1.2]{GHX26} proved a sharp inequality of Moser--Trudinger type which involves second moments and for which the infimum of the corresponding functional is only approached at infinity. For the subcritical problem on the disc one can also ask whether the minimizer is unique up to rotation for $\lambda$ sufficiently close to $8\pi$. Corollary~\ref{cor:profileHzero} gives the same asymptotic profile for all these minimizers.
\newpar
A second question concerns Theorem~\ref{thm:E}: For general even initial data the limiting diameter could depend on the sequence of times. Does $u(t)\dd x$ also converge without the two additional reflection symmetries? Furthermore, one may ask for which degradation rates the assertion of Theorem~\ref{thm:single} remains true, since our proof gives no explicit value for $\varrho_*$. These questions might be worth further study.

\section{Transfer to general coefficients}\label{sec:coefficients}
In this final section we transfer the results to general coefficients. Let $(U,V)$ denote the solution of
\begin{equation}\label{eq:general-system}
 U_s=\nabla\cdot(D_1\nabla U-\chi U\nabla V),\qquad
 \tau V_s=D_2\Delta V-\gamma V+\alpha U
\end{equation}
with homogeneous Neumann conditions, where $D_1,D_2,\chi,\alpha>0$
and $\gamma,\tau\ge0$. If $\gamma=\tau=0$, the elliptic signal equation is understood in centered form. As in \cite[Section~6]{PRM26} the change of variables
\[
 K=\frac{D_1D_2}{\chi\alpha},\qquad t=D_1s,\qquad
 U(x,s)=K u(x,t),\qquad V(x,s)=\frac{D_1}{\chi}v(x,t)
\]
gives the equations studied here with $\varepsilon=\tau D_1/D_2$, $\varrho=\gamma/D_2$ and the mass $M=\int_BU=K\lambda$, and the full centered energy with the reference density $K$ is equal to $D_1K\mathcal H_\varrho(u,w)$. Thus the critical mass in the even class is $M_c=8\pi K$, and all energies in the preceding sections are multiplied by $D_1K$. This concerns the levels in \eqref{eq:thresholds} and in Proposition~\ref{prop:screened} and the energies in Section~\ref{sec:dynamics}, where in each case we need the assumptions on $\varrho$ which are made there.
\newpar
For the stationary results we assume $\gamma=0$, i.e. $\varrho=0$, and we consider the signal after subtraction of its mean value. Then the energy gap in Theorem~\ref{thm:gap} is also multiplied by $D_1K$, and the two nonconstant equilibria from Corollary~\ref{cor:three} exist for $K\lambda_*<M<M_c$. For the stationary sequences in Theorem~\ref{thm:bubble} with masses $M_k=K\lambda_k$ and densities $U_k=Kf_k$ we get
\[
 M_c-M_k=8\pi K\mu_k(1+o(1)),\qquad
 (M_c-M_k)^2\|U_k\|_{L^\infty(B)}\longrightarrow512\pi^2K^3.
\]
In the mean-free case $\gamma=0$, let $U$ be an even nonnegative density of mass $M_c$ and finite entropy. Theorem~\ref{thm:H0} gives
\[
 D_1K J(U/K)-D_1K\Ebd
 \ge \frac{\pi D_1K}{16}\int_0^1
 \left(\frac1{M_c}\int_{\{x\in B:\,|x|^2\le s\}}U(x)\dd x\right)^2\dd s>0 .
\]
The infimum is $D_1K\Ebd$ and is not attained. The minimum $\Emin_{\mathrm g}(M)=D_1K\,\Emin(M/K)$ satisfies for $\Delta M=M_c-M\downarrow0$
\[
 \Emin_{\mathrm g}(M)=D_1K\Ebd+2D_1\,\Delta M\log\frac{K}{\Delta M}
 +D_1\left(2+\log\frac{\pi^2}{2}\right)\Delta M+o(\Delta M).
\]
When $\gamma=0$ and $\tau>0$, the solutions for all smooth even initial pairs of mass $M_c$ exist globally in time by \cite[Corollary~1.6(iii) and Remark~5.1]{PRM26}. If the initial energy is below the corresponding threshold $D_1K(\Ebd+\eta)$, then by Theorem~\ref{thm:E} each of the two limiting points has the mass $4\pi K$. Corollary~\ref{cor:supercritical-parabolic} holds for $M>M_c$, if $\gamma=0$ and $\tau>0$. Theorem~\ref{thm:single} holds for the mass $4\pi K$, if $\tau>0$ and $0\le\gamma<D_2\varrho_*$.

\section*{Statements and Declarations}
\paragraph{Data availability.} The proofs require no numerical dataset. The script for the numerical observation in Section~\ref{sec:HL} is available from the author on request. The finite-time results used in Theorems~\ref{thm:E} and~\ref{thm:single} are proved in \cite{PRM26}.
\paragraph{Use of generative AI\@.} The research problem was posed by the author. The main results, including their statements and proofs, were developed in a continuing dialogue between the author and the AI tools ChatGPT and Codex (OpenAI, GPT-6, GPT-6 Astra, GPT-6.2 Astra and GPT-6.3 Astra) and Claude (Anthropic, Claude Opus 5.5 and 5.6). The author chose the questions to be studied, proposed the main directions of the proofs, and decided which results were included in the paper. In particular, he proposed to continue the variational approach of Horstmann and Lucia and to compare the energy levels of the different concentrations. Furthermore, he named many known results from the literature which should be followed up. With these references to other papers and authors he also guided some steps of the proofs and strongly influenced the choice of the approach. The tools also contributed ideas of their own. They suggested statements and intermediate steps and worked out drafts of the proofs. The author examined these drafts, asked for further explanations where an argument was not clear, and identified gaps, which were then closed. The tools were used, among other things, to work out the proofs of the mass deficit, the radial energy and the long-time concentration results, and they assisted in finding the counterexample to the positivity conjecture of Horstmann and Lucia. ChatGPT and Codex also helped develop the real-variable proof of Theorem~\ref{thm:H0} and the subcritical asymptotics in Corollary~\ref{cor:profileHzero}. The tools were also used to check arguments and the literature, to draft and revise the manuscript and the LaTeX sources, and to write the code for the numerical observation in Section~\ref{sec:HL}. Claude Opus 5.6 generated the TikZ code for Figures~\ref{fig:levels}--\ref{fig:branch} and computed the data for Figures~\ref{fig:liouville} and~\ref{fig:branch}. After the completion of the manuscript, Claude and ChatGPT were also used to check parts of the proofs with the proof assistant Lean 4. This check is only partial. It still assumes several cited theorems and analytic properties of the solutions, and it is not a complete formal verification of the paper. The author verified every step of the proofs and takes full responsibility for the statements, proofs, references and all other content.
\paragraph{Funding.} The author received no funding for this work.
\paragraph{Competing interests.} The author declares no competing interests.

\end{document}